\documentclass[12pt]{amsart}
\usepackage[a4paper,text={150.4mm,245.5mm},centering,
  headheight=12pt,headsep=6mm,footskip=12mm]{geometry}
\usepackage{amsmath}
\usepackage{amssymb}
\usepackage{amscd}
\usepackage{amsthm}
\usepackage{enumerate}
\usepackage{xcolor}
\definecolor{linkgold}{HTML}{966e09}
\usepackage[all]{xy}
\usepackage{url}
\usepackage[colorlinks=true,allcolors=linkgold,breaklinks,pagebackref]{hyperref}
\usepackage[lite,abbrev,alphabetic]{amsrefs}
\usepackage{ragged2e}
\AddToHook{env/biblist/begin}{\RaggedRight}
\usepackage{cleveref}
\usepackage{tikz-cd}
\usepackage{enumitem}

\makeatletter
\renewcommand{\subsection}{\@startsection{subsection}{2}%
  \z@{.7\linespacing\@plus.5\linespacing}{.35\linespacing}%
  {\normalfont\bfseries\raggedright}}
\makeatother

\theoremstyle{definition}
\newtheorem{definition}{Definition}[section]

\theoremstyle{plain}
\newtheorem{theorem}[definition]{Theorem}
\newtheorem{maintheorem}{Theorem}

\newtheorem{proposition}[definition]{Proposition}
\newtheorem{lemma}[definition]{Lemma}
\newtheorem{corollary}[definition]{Corollary}
\newtheorem{conjecture}[definition]{Conjecture}

\newtheorem*{theorem*}{Theorem}

\theoremstyle{remark}

\newtheorem*{remark*}{Remark}
\newtheorem*{Ac}{Acknowledgement}

\crefname{theorem}{Theorem}{Theorems}
\crefname{proposition}{Proposition}{Propositions}
\crefname{lemma}{Lemma}{Lemmas}
\crefname{claim}{Claim}{Claims}
\crefname{corollary}{Corollary}{Corollaries}
\crefname{conjecture}{Conjecture}{Conjectures}
\crefname{remark}{Remark}{Remarks}
\crefname{condition}{Condition}{Conditions}
\crefname{example}{Example}{Examples}

\def\C{\mathbb{C}}
\def\R{\mathbb{R}}
\def\Q{\mathbb{Q}}
\def\Z{\mathbb{Z}}
\def\A{\mathbb{A}}
\def\F{\mathbb{F}}

\def\GL{\mathrm{GL}}
\def\PGL{\mathrm{PGL}}
\def\SL{\mathrm{SL}}

\def\O{\textnormal{O}}
\def\SO{\mathrm{SO}}
\def\GSO{\mathrm{GSO}}

\def\Sp{\mathrm{Sp}}
\def\GSp{\mathrm{GSp}}
\def\Spin{\mathrm{Spin}}
\def\PGSO{\mathrm{PGSO}}

\def\PGO{\mathrm{PGO}}

\def\sl{\mathfrak{sl}}

\DeclareMathOperator{\diag}{diag} 

\DeclareMathOperator{\Gal}{Gal}
\DeclareMathOperator{\Res}{Res}
\DeclareMathOperator{\Hom}{Hom}
\DeclareMathOperator{\End}{End}
\DeclareMathOperator{\Lie}{Lie}

\DeclareMathOperator{\Ad}{Ad}
\DeclareMathOperator{\Std}{Std}
\DeclareMathOperator{\Ker}{Ker}
\DeclareMathOperator{\tr}{tr}
\DeclareMathOperator{\Sym}{Sym}

\DeclareMathOperator{\Out}{Out}

\newcommand{\fe}{\mathfrak{e}}

\newcommand{\fw}{\mathfrak{w}}

\newcommand{\fz}{\mathfrak{z}}

\newcommand{\cH}{\mathcal{H}}
\newcommand{\cI}{\mathcal{I}}

\newcommand{\cL}{\mathcal{L}}
\newcommand{\cM}{\mathcal{M}}

\newcommand{\cO}{\mathcal{O}}

\numberwithin{equation}{section}
\newcommand{\disc}{\mathrm{disc}}

\newcommand{\elliptic}{\mathrm{ell}}

\newcommand{\cusp}{\mathrm{cusp}}

\newcommand{\reg}{\mathrm{reg}}

\newcommand{\abs}[1]{\lvert #1 \rvert}

\newcommand{\Pin}{\mathrm{Pin}}

\newcommand{\Trans}{\mathrm{Trans}}

\newcommand{\rG}{\mathrm{G}}

\DefineSimpleKey{bib}{arxiv}
\newcommand\myurl[1]{\url{#1}}
\newcommand\arxiv[1]{available at \href{https://arxiv.org/abs/#1}{arXiv:#1}}

\BibSpec{article}{%
  +{}  {\PrintAuthors}                {author}
  +{,} { \textit}                     {title}
  +{.} { }                            {part}
  +{:} {\textit}                     {subtitle}
  +{,} {\PrintContributions}         {contribution}
  +{,} {\PrintConference}            {conference}
  +{}  {\PrintBook}                   {book}
  +{,} { }                            {booktitle}
  +{,} { }                            {journal}
  +{,} { \textbf}                     {volume}
  +{,} { \issuetext}                  {number}
  +{,} { \PrintDateB}                 {date}
  +{,} { pp. ~}                       {pages}
  +{,} { available at \eprint}        {eprint}
  +{;} { \arxiv}               {arxiv}
  +{.\!\!}  {\SentenceSpace \PrintReviews} {review}
  +{,} { \PrintDOI}                   {doi}
}

\title[Twisted endoscopy for triality and adjoint lifting]{Twisted endoscopy for triality and adjoint lifting from $\GL_3$}
\author{Yugo Takanashi}
\address{Department of Mathematics, Graduate School of Science, Kyoto University,\newline Kitashirakawa Oiwake-cho, Sakyo-ku, Kyoto 606-8502, Japan}
\email{takanashi.yugo.7s@kyoto-u.ac.jp}
\date{}

\begin{document}

\begin{abstract}
  We prove that the largest cuspidal multiplicity for $\SL_3$ over any number field is $2$ and that the global multiplicity of each $L$-packet is at most $2$.
  The latter bound establishes Lapid's conjecture for $\SL_3$.
  The main step is to show that two unitary cuspidal representations of $\GL_3$ have the same image under Gan's weak adjoint lift to $\GL_8$ if and only if one is a Hecke twist of the other or of its contragredient.
  We also prove that the lift satisfies local-global compatibility at every place.
  Our proof uses twisted endoscopy for the triality automorphism of $\PGSO_8$.
\end{abstract}

\maketitle
\setcounter{tocdepth}{1}
\tableofcontents

\section{Introduction}

Let $F$ be a number field and let $\A_F$ be its ring of adeles.
In this paper, we study the weak adjoint lift from $\GL_3(\A_F)$ to $\GL_8(\A_F)$ by means of twisted endoscopy for the triality automorphism of $\PGSO_8$.

Ramakrishnan proved that the adjoint lift determines a unitary cuspidal representation of $\GL_2(\A_F)$ up to Hecke twist and deduced multiplicity one for $\SL_2(\A_F)$ \cite{Ramakrishnan2000-ModularityRankinSelbergSeriesMultiplicityOne}*{Theorems 4.1.1 and 4.1.2}.
We prove that the weak adjoint lift determines a unitary cuspidal representation of $\GL_3(\A_F)$ up to Hecke twist and passage to the contragredient.
As an application, we prove that the largest cuspidal multiplicity for $\SL_3(\A_F)$ is $2$.

\subsection{The weak adjoint lift}

Let $\sigma'$ be a unitary cuspidal representation of $\GL_3(\A_F)$.
Let $\Ad$ be the adjoint representation of $\GL_3(\C)$ on $\sl_3(\C)$.
Gan proved the existence of the weak adjoint lift $\Pi = \Ad(\sigma')$ to $\GL_8(\A_F)$ when $\sigma'$ has a discrete series component \cite{Gan2026-TrialityAdjointLiftingGL3}*{Theorem 7.2}.
For the general case, see \cite{Gan2026-TrialityAdjointLiftingGL3}*{Section 7.4} and \cite{GanShinTakanashi2026-TwistedEndoscopyForTriality}*{Corollary 3.11}.
The Satake parameters of $\Pi$ at almost all places and its infinitesimal character at infinity are the images of those of $\sigma'$ under $\Ad$.
We write $[\sigma']$ for the class of $\sigma'$ modulo twists by $\chi \circ \det$, where $\chi$ is a Hecke character of $F$.
Since $\Ad$ factors through $\PGL_3(\C)$ and is self-dual, the weak adjoint lift is unchanged by Hecke twists and by passage to the contragredient.
The following theorem describes the fiber over $\Pi$ and determines the local Langlands parameter of $\Pi_v$ at every place $v$.

\begin{maintheorem}[Corollaries \ref{cor:global-adjoint-fibers-multiplicity} and \ref{cor:local-global-adjoint}]\label{T:main2}
  Let $\Pi$ be the weak adjoint lift of a unitary cuspidal representation $\sigma'$ of $\GL_3(\A_F)$.
  \begin{enumerate}
    \item The fiber of the weak adjoint lift over $\Pi$ is $\{[\sigma'], [(\sigma')^\vee]\}$.
    \item At every place $v$ of $F$, including the archimedean places, the local Langlands parameters of $\Pi_v$ and $\sigma'_v$ satisfy
      \begin{align*}
        \phi_{\Pi_v} \simeq \Ad \circ \phi_{\sigma'_v}.
      \end{align*}
  \end{enumerate}
\end{maintheorem}

\subsection{Cuspidal multiplicities for \texorpdfstring{$\SL_3$}{SL3}}

Let $H$ be a connected reductive group over $F$.
For a unitary cuspidal representation $\sigma$ of $H(\A_F)$, let $m_{\cusp}(\sigma)$ denote its multiplicity in the cuspidal spectrum with the same central character as $\sigma$.
The fundamental question is whether, for fixed $F$ and $H$, the multiplicities $m_{\cusp}(\sigma)$ are bounded.
For the split group $\rG_2$, Gan, Gurevich and Jiang constructed representations with unbounded cuspidal multiplicities \cite{GanGurevichJiang2002-CubicUnipotentArthurParameters}*{(1.1) and Theorem 8.2(i)--(ii)}.
Gan determined the multiplicities of these representations in the discrete spectrum \cite{Gan2005-MultiplicityFormulaCubicUnipotentArthurPackets}*{Main Theorem (i)}.

For $H = \SL_n$, Lapid conjectured that the global multiplicity of an $L$-packet is bounded by a constant depending only on $n$ \cite{Lapid1999-SomeResultsMultiplicitiesSLn}*{Section 2.1(9) and Conjecture 1}.
If $\sigma$ belongs to the packet, then $m_{\cusp}(\sigma)$ is at most the global multiplicity of the packet \cite{Lapid1999-SomeResultsMultiplicitiesSLn}*{Section 2.1(8)--(9)}.

Let $\sigma'$ be as in Theorem~\ref{T:main2}.
The irreducible constituents of the restriction of $\sigma'$ to $\SL_3(\A_F)$ form its global $L$-packet.
Every cuspidal representation $\sigma$ of $\SL_3(\A_F)$ belongs to such a packet \cite{Lapid1999-SomeResultsMultiplicitiesSLn}*{Section 2, Definition 1 and Section 2.1(6)}.
At a place $v$ of $F$, we write $[\sigma'_v]$ for the class of $\sigma'_v$ modulo twists by characters of $F_v^\times$.
Suppose that the cuspidal representation $\sigma$ belongs to the packet of $\sigma'$.
Then, $m_{\cusp}(\sigma)$ is the number of classes $[\tau']$ of cuspidal representations of $\GL_3(\A_F)$ satisfying $[\tau'_v] = [\sigma'_v]$ at every place $v$.
Requiring this equality at almost every place gives Lapid's global multiplicity $\cM(\sigma')$ of the packet \cite{Lapid1999-SomeResultsMultiplicitiesSLn}*{Section 2.1(8)--(9)}.

For each class $[\tau']$ counted by $\cM(\sigma')$, we have $\Ad(\tau') = \Ad(\sigma')$ by Jacquet--Shalika's theorem \cite{JacquetShalika1981-EulerProductsII}*{Theorem 4.4}.
Thus, by Theorem~\ref{T:main2}(1), the only possible second class is $[(\sigma')^\vee]$.

\begin{corollary}[Corollary~\ref{cor:stable-multiplicity-bound}]\label{cor:intro-multiplicities}
  Let $\sigma$ be a member of the global $L$-packet of $\sigma'$ occurring in the cuspidal spectrum.
  Then,
  \begin{align*}
    1 \leq m_{\cusp}(\sigma) \leq \cM(\sigma') \leq 2.
  \end{align*}
  If $[(\sigma')^\vee] = [\sigma']$, both multiplicities are $1$.
  Otherwise, $m_{\cusp}(\sigma) = 2$ if and only if $[(\sigma'_v)^\vee] = [\sigma'_v]$ at every place $v$, and $\cM(\sigma') = 2$ if and only if this equality holds at almost every place.
\end{corollary}

This proves Lapid's conjecture for $\SL_3$.
The bound is optimal since Blasius proved that $m_{\cusp}(\sigma) > 1$ for infinitely many cuspidal representations $\sigma$ of $\SL_3(\A_F)$ \cite{Blasius1994-OnMultiplicitiesSLn}*{Theorem A(a)}.

When $\sigma'$ has a nontrivial self-twist, the bound follows from \cite{Lapid1999-SomeResultsMultiplicitiesSLn}*{Theorem 5}, as we recall in Section~\ref{sec:multiplicity-examples}.

\subsection{Twisted endoscopy for triality}

To prove Theorem~\ref{T:main2}, we use the fact that $\SL_3$ is an elliptic endoscopic group of the twisted space $\widetilde{G} = G \rtimes \theta$ in the sense of \cite{KottwitzShelstad1999-FoundationsTwistedEndoscopy}*{Section 2.1}, where $G = \PGSO_8$ is split and $\theta$ is the triality automorphism preserving the pinning and cycling the three outer roots.
Here, $G \rtimes \theta$ denotes the coset $G\theta$ in $G \rtimes \langle\theta\rangle$.
The endoscopic embedding $\iota_{\SL_3}^{\PGSO_8} \colon \PGL_3(\C) \to \Spin_8(\C)$ is the lift $\Ad'$ of Section~\ref{subsec:adjoint-embedding-triality}.
Thus, $\Std_{\PGSO_8} \circ \iota_{\SL_3}^{\PGSO_8} = \Ad$, where $\Std_{\PGSO_8}$ is the standard representation of $\Spin_8(\C)$.

If $\Pi = \Ad(\sigma')$ has a character as an isobaric summand, we prove Theorem~\ref{T:main2}(1) by cyclic automorphic induction (Lemma~\ref{prop:cyclic-cubic-adjoint-fiber}).
Otherwise, $\Pi$ is a generic elliptic standard parameter by Theorem~\ref{theorem:weak-lift} and \eqref{eq:adjoint-character-self-twist}.
The difficulty is to separate the contributions of $\SL_3$ and $\rG_2$ to the twisted trace formula for $\widetilde{G}$.
For a sufficiently large finite set $S$ of places of $F$, we apply the twisted Whittaker functional to the factor at each place $v \in S$ in \eqref{eq:semilocal-separation}.
By Proposition~\ref{prop:Whittaker-transfer} and Lemma~\ref{lem:stable-packet-summands}, each twist class in the $\SL_3$ term contributes $1$.
We apply Proposition~\ref{prop:triality-bound} to determine the fiber over $\Pi$ (Corollary~\ref{prop:adjoint-fiber}).
We then compare the standard parameters in the transfers from $\SL_3$ and $\rG_2$ to prove the vanishing of the $\rG_2$ term (Theorem~\ref{thm:adjoint-family-exhaustion}).

For Theorem~\ref{T:main2}(2), we fix a place $v \in S$ and omit the Whittaker functional at this place in the above argument.
We then compare the resulting characters at the place $v$.
For a stable discrete parameter of $\SL_3$ in the sense of Section~\ref{sec:elliptic-transfer-sl3}, we prove the following endoscopic character identity.

\begin{maintheorem}[Theorem~\ref{theorem:weak-ECR-discrete}]\label{T:main1}
  Let $F$ be a $p$-adic field and let $\phi^{\SL_3}$ be a stable discrete $L$-parameter of $\SL_3(F)$.
  Suppose that $\Ad \circ \phi^{\SL_3}$ is as in one of Cases 1--6 of Section~\ref{sec:local-triality-classification}.
  There is a triality-invariant generic discrete series representation $\pi$ of $\PGSO_8(F)$ with a Kret--Shin parameter $\phi_\pi^{KS}$ as in Section~\ref{sec:kret-shin-parameters} satisfying $\Std_{\PGSO_8} \circ \phi_\pi^{KS} \simeq \Ad \circ \phi^{\SL_3}$.
  Let $\widetilde{\pi}$ be the extension of $\pi$ to $G(F) \rtimes \langle\theta\rangle$ for which $\widetilde{\pi}(\theta)$ fixes a nonzero Whittaker functional for $\fw_G$ as in Section~\ref{subsec:whittaker-data}.
  For a test function $f^{\PGSO_8 \rtimes \theta}$ and its transfer $f^{\PGSO_8 \rtimes \theta}_{\SL_3}$ to $\SL_3(F)$, we have
  \begin{align*}
    \tr\widetilde\pi(f^{\PGSO_8 \rtimes \theta})
    = S^{\SL_3}_{\phi^{\SL_3}}(f^{\PGSO_8 \rtimes \theta}_{\SL_3}),
  \end{align*}
  where $S^{\SL_3}_{\phi^{\SL_3}}$ is the sum of the characters of the members of the $L$-packet of $\phi^{\SL_3}$.
  Every triality-invariant representation with standard parameter $\Ad \circ \phi^{\SL_3}$ arises from $\phi^{\SL_3}$ or $(\phi^{\SL_3})^\vee$.
\end{maintheorem}

For elliptic triplets from a proper Levi subgroup as in Section~\ref{sec:local-adjoint-identities}, Theorem~\ref{theorem:weak-intertwining-relation} gives the intertwining relation up to duality when the standard parameter does not contain the trivial representation $\mathbf1$.

\subsection*{Outline of contents}

In Sections~\ref{sec:notations}--\ref{sec:explicit-global-parameters}, we use triality to determine the possible degrees of the cuspidal isobaric summands of the global standard parameters.
In the noncuspidal cases, we construct cuspidal representations of $\GL_3$ whose weak adjoint lifts are these parameters.
In Section~\ref{sec:weak-lifting}, we recall the weak lift from $\SL_3$ to $\GL_8$.
In Section~\ref{sec:adjoint-compatibility}, we prove local-global compatibility for the weak adjoint lift in certain cases needed for Theorem~\ref{T:main1}.

In Sections~\ref{sec:kret-shin-parameters}--\ref{sec:Xu-packets-triality-stable}, we use Kret--Shin parameters to classify the standard parameters of triality-invariant discrete series representations of $p$-adic $\PGSO_8$ and prove the genericity assertion needed for Theorem~\ref{T:main1}.
In Sections~\ref{sec:normalization-transfer-factor}--\ref{sec:whittaker-transfer}, we study archimedean spectral transfer and elliptic transfer from $p$-adic $\SL_3$ and use descent of transfer factors to prove Proposition~\ref{prop:Whittaker-transfer}.

In Sections~\ref{sec:global-comparison}--\ref{sec:adjoint-family-vanishing}, we use restriction to $\SO_8$ to bound the trace of triality on the multiplicity spaces.
We use this bound to determine the fiber of the weak adjoint lift and prove Theorem~\ref{thm:adjoint-family-exhaustion}.
In Section~\ref{sec:local-adjoint-identities}, we prove the weak intertwining relation and Theorem~\ref{T:main1} by a globalization argument and deduce Theorem~\ref{T:main2}(2).
In Section~\ref{sec:adjoint-fibers-multiplicities}, we prove Theorem~\ref{T:main2}(1) and deduce Corollary~\ref{cor:intro-multiplicities}.
In Section~\ref{sec:multiplicity-examples}, we realize all possible pairs of multiplicities in Corollary~\ref{cor:intro-multiplicities} and recall Lapid's example of $28$ twist classes for $\GL_4$ \cite{Lapid1999-SomeResultsMultiplicitiesSLn}*{Theorem 2 and Section 4, Example 1}.

\begin{Ac}
  The author is grateful to Yoichi Mieda, who in 2023 introduced him to the paper of Blasius \cite{Blasius1994-OnMultiplicitiesSLn}*{Theorem A} on cuspidal multiplicities of $\SL_n$.
  The author thanks Wee Teck Gan, who in 2024 pointed out the relation between twisted endoscopy for triality and the adjoint lift from $\SL_3$ to $\PGSO_8$.
  The author also thanks Sug Woo Shin, who in 2025 asked him how to define the action of triality on the lifts from $\SL_3$ to $\PGSO_8$.
  They inspired him to study the adjoint lift from $\SL_3$ to $\PGSO_8$ from the point of view of twisted endoscopy.
  Furthermore, the author is especially grateful to Wee Teck Gan for his careful reading of the manuscript.
  This work is supported by JSPS KAKENHI Grant Number 26KJ0167.
\end{Ac}

\subsection*{On the twisted weighted fundamental lemma}

We apply the twisted weighted fundamental lemma, which is established in sufficiently large residue characteristic \cite{HalleckDube2026-WeightedFundamentalLemmaNonSplitGroups}*{Section 1.14, Theorems 16.6 and 17.9}.

\subsection*{AI disclosure}\label{sec:AI-disclosure}

The author used GPT-6 Astra to find references for his argument in Section~\ref{sec:descent-transfer-factor-triality} on the normalization of transfer factors (cf.~\cite{AtobeGanEtAl2024-LocalIntertwiningRelationsCoTemperedPackets}*{Theorem D.1.2}).
In an earlier draft, GPT-6 Astra gave a uniform proof of Corollary~\ref{cor:global-adjoint-fibers-multiplicity} in place of the author's proposed case-by-case argument.
The author later simplified the proof of Proposition~\ref{prop:triality-bound} using Whittaker functionals and deduced Corollary~\ref{cor:global-adjoint-fibers-multiplicity} from the resulting multiplicity bound.
The author used Codex to revise the abstract and introduction.
He takes full responsibility for the content of this paper, including the accuracy of the citations.

\section{Notation and assumptions}\label{sec:notations}

\subsection{Local parameters and induction}

We consider representations up to isomorphism and write $\tr\pi$ for the distribution character of $\pi$.
For a local field $F$ of characteristic $0$, let $L_F = W_F$ if $F$ is archimedean and $L_F = W_F \times \SL_2(\C)$ otherwise, where $W_F$ is the Weil group.
For an irreducible representation $\pi$ of $\GL_n(F)$, we write $\phi_\pi$ for its local Langlands parameter.
For a finite extension $E/F$ of local or global fields, we write $I_E^F$ for induction from $W_E$ to $W_F$, or from $L_E$ to $L_F$ in the local case, and $\mathrm{AI}_{E/F}$ for automorphic induction when it exists.
For an $S_3$-extension $L/F$, let $\rho_L$ be the irreducible $2$-dimensional representation of $\Gal(L/F)$.

\subsection{Twists of representations of general linear groups}

For any number field $F$, let $C_F$ denote the idele class group $\A_F^{\times}/F^{\times}$, and for a finite cyclic extension $E/F$, let $\omega_{E/F}$ denote an associated character of $C_F$.
On general linear groups, $\pi \otimes \chi$ denotes $\pi \otimes (\chi \circ \det)$.
We call a cuspidal representation $\sigma'$ of $\GL_3(\A_F)$ essentially self-dual if $(\sigma')^\vee \simeq \sigma' \otimes \chi$ for some Hecke character $\chi \colon C_F \to \C^{\times}$.
At a place $v$ of $F$, we call the local component $\sigma'_v$ essentially self-dual if $(\sigma'_v)^\vee \simeq \sigma'_v \otimes \nu_v$ for some character $\nu_v \colon F_v^{\times} \to \C^{\times}$.

\subsection{The adjoint embedding and triality}\label{subsec:adjoint-embedding-triality}

The Killing form on $\sl_3$ gives the adjoint embedding $\Ad \colon \PGL_3(\C) \to \SO_8(\C)$.
Its lift from $\SL_3(\C)$ to $\Spin_8(\C)$ kills the center, since the covering kernel has order $2$.
We denote the resulting map on $\PGL_3(\C)$ by $\Ad'$.
We write $\Std = \Std_{\PGSO_8}$ for the standard representation of $\Spin_8(\C)$ and $\iota_{\rG_2}^{\PGSO_8}$ for the inclusion $\rG_2(\C) = \Spin_8(\C)^\theta \hookrightarrow \Spin_8(\C)$.
We denote the representation of $\Spin_8(\C)$ of highest weight $\varpi_i$ by $\Spin_{\varpi_i}$ for $i = 1, 3, 4$.
Thus, $\Spin_{\varpi_1} = \Std$ and $\Spin_{\varpi_3}, \Spin_{\varpi_4}$ are the two half-spin representations.

Let $\iota^{\SL_3}$ be the involution of $\SL_3$ preserving the pinning.
On the Lie algebra $\sl_3$, this involution acts by $X \mapsto -JX^tJ^{-1}$, where $J$ is antidiagonal with entries $(1, -1, 1)$.
This orthogonal transformation has determinant $-1$ and induces the outer involution $\iota = \iota^{\PGSO_8}$ preserving the standard representation.

We identify the automorphisms of $\PGSO_8$ and of $\Spin_8(\C)$ preserving the respective pinnings with the group $S_3$ of automorphisms of the Dynkin diagram of type $D_4$.
The involution $\iota$ fixes $\varpi_1$ and interchanges $\varpi_3$ and $\varpi_4$.
For $a \in S_3$, we put $a\pi = \pi \circ a^{-1}$ and use the same convention for characters.
We write $[\pi]_\iota = \{\pi,\iota\pi\}$ for the $\iota$-orbit of the isomorphism class of $\pi$.
Over a local field $F$, this is the $\PGO_8(F)$-orbit.

For a local field $F$, let $\mu_i$ be the homomorphism $\PGSO_8(F) \to F^{\times}/F^{\times 2}$ defined by the $i$-th fundamental coweight $\varpi^{\vee}_i$ for $i = 1, 3, 4$.
On the dual side, this gives the embedding $\mu_2 \hookrightarrow Z(\Spin_8)$ with image $\ker \Spin_{\varpi_i}$.
For a number field $F$, we write $\mu_i \colon \PGSO_8(\A_F) \to \A_F^\times/\A_F^{\times 2}$ for the product of the local maps.
Triality permutes the three maps, and $\mu_1\mu_3\mu_4 = 1$ since the three nontrivial characters of $Z(\Spin_8)$ have trivial product.

We apply Xu's results for $\GSO_8$ to $\PGSO_8$ by identifying representations of $\PGSO_8$ with those of $\GSO_8$ with trivial central character.
Indeed, the kernel of $\GSO_8 \to \PGSO_8$ is the split scalar torus.
By Hilbert's Theorem 90 \cite{Serre1979-LocalFields}*{Chap. X, Section 1, Proposition 2}, the map is surjective on local, rational and adelic points, and pullback identifies the automorphic multiplicity spaces.

We write $\pi|_{\SO_8}$ for restriction along $\SO_8 \to \PGSO_8$.
The map $\mu_1$ is induced by the similitude character $\mu$ modulo squares and has kernel equal to the image of $\SO_8$.
Since $\mu(z) = z^2$ on scalars, the similitude twists preserving the central character are precisely the twists by $\omega \circ \mu_1$, where $\omega$ is a local character or a Hecke character satisfying $\omega^2 = 1$.

\subsection{Whittaker data}\label{subsec:whittaker-data}

Let $F$ be a local field of characteristic $0$ and let $\psi_F$ be a nontrivial unitary additive character of $F$.
For $G = \PGSO_8$ and $H = \SL_3$ or $\rG_2$, we write $\fw_G$ and $\fw_H$ for the Whittaker data determined by the respective pinnings and $\psi_F$.
For the group $G$, we take the representative $(B,\psi)$ given by the pinning, where $\psi$ is a character of the unipotent radical $U(F)$ of $B(F)$.
Since $\theta$ and $\iota$ preserve the pinning, they fix $(B,\psi)$.
Thus, $\fw_G$ is $A$-admissible for $A = \langle \theta \rangle$ in the sense of \cite{Kaletha2026-LocalLanglandsDisconnectedGroups}*{Definition 3.4.1 and Corollary 3.4.5}.
Over a number field, we write $\fw_{G,v}$ and $\fw_{H,v}$ for the local data at the place $v$ and $\psi_v$ for the corresponding character of $U(F_v)$.

\section{Triality-invariant conjugacy classes of semisimple elements}

Let $G$ be a simply connected semisimple algebraic group over an algebraically closed field $F$ of characteristic $0$.

\begin{theorem}[Steinberg, \cite{Steinberg1965-RegularElements}*{Corollary 6.6}]\label{theorem:steinberg}
  We have
  \begin{align*}
    G//G \cong T//W \cong \A^r,
  \end{align*}
  where $T$ is a maximal torus of $G$, $W$ is the Weyl group of $(G, T)$, and $r$ is the rank of $G$.
  The last isomorphism is given by the fundamental characters of $G$.
\end{theorem}

We now take $G = \Spin_8$ and let $\theta$ be the triality automorphism of order $3$ preserving the pinning.

\begin{lemma}\label{lemma:semisimple-invariant}
  Let $\cO$ be a triality-invariant semisimple conjugacy class of $\Spin_8(F)$.
  Then, there exists an element $g' \in \cO$ such that $g'$ is fixed by $\theta$.
  In this case, the class $\cO$ contains an element of $\Spin_8^{\theta} = \rG_2$ and also an element of $\Ad'(\PGL_3)$.
\end{lemma}

\begin{proof}
  For $i = 1, 2, 3, 4$, let $\varpi_i$ be the fundamental weight corresponding to the simple root $\alpha_i$ and $f_{\varpi_i}$ the corresponding character of $\Spin_8$.
  We fix an element $g \in \cO$.
  Since $\cO$ is triality-invariant, we have $f_{\varpi_1}(g) = f_{\varpi_3}(g) = f_{\varpi_4}(g)$.

  Let $\chi_1$ and $\chi_2$ be the fundamental characters of $\rG_2$ given by the standard and adjoint representations, respectively.
  On $\rG_2$, we have $f_{\varpi_1} = 1 + \chi_1$ and $f_{\varpi_2} = 2\chi_1 + \chi_2$.
  By~Theorem~\ref{theorem:steinberg} for the group $\rG_2$, we can choose a semisimple element $g' \in G^\theta$ such that $f_{\varpi_i}(g') = f_{\varpi_i}(g)$ for $i = 1, 2$.
  Since $\theta(g') = g'$, the same equality holds for $i = 3, 4$.
  Thus, by Theorem~\ref{theorem:steinberg} for the group $\Spin_8$, we have $g' \in \cO$.
  The second assertion follows from the classification of elliptic endoscopic groups of the twisted space $\PGSO_8 \rtimes \theta$, see \cite{Gan2026-TrialityAdjointLiftingGL3}*{Section 3.2}.
\end{proof}

\section{Standard parameters and triality-invariant Satake classes}\label{sec:global-classification-parameter}

Let $F$ be a number field and $\A_F$ be the ring of adeles of $F$.
Let $\pi$ be a discrete automorphic representation of $\PGSO_8(\A_F)$.
We assume that the Satake class $c(\pi_v)$ is triality-invariant at almost every place $v$.
We write the standard Arthur parameter of $\pi$, assumed to be generic, as
\begin{align*}
  \Pi = \Pi_1 \boxplus \dots \boxplus \Pi_r, \quad n_i = \deg \Pi_i, \quad n_1 \leq \dots \leq n_r.
\end{align*}
Here, the $\Pi_i$ are pairwise distinct cuspidal automorphic representations of $\GL_{n_i}(\A_F)$ of orthogonal type.
We write $\omega_{\Pi_i}$ for their central characters, so $\prod_{i = 1}^r \omega_{\Pi_i} = 1$.
We call such a parameter $\Pi$ a generic elliptic standard parameter, where ellipticity refers to $\Pi \in \widetilde{\Psi}_{\elliptic}(8)$ in the notation of \cite{Arthur2013-EndoscopicClassificationRepresentations}*{Section 1.4, pp.~32--33}.
We write $\Pi_i \prec \Pi$ if $\Pi_i$ occurs as an isobaric summand of $\Pi$.

\begin{lemma}\label{lemma:quadratic-implies-trivial}
  Let $\eta$ be a quadratic character of $\A_F^{\times}/F^{\times}$.
  Suppose that for almost every finite place $v$ with $\eta_v \neq 1$, the Satake parameter $c(\Pi_v)$ has eigenvalue $-1$.
  Then, we have $\Pi \cong \Pi \otimes \eta$.
\end{lemma}

\begin{proof}
  Let $v$ be a place where $\pi$, $\Pi$ and $\eta$ are unramified and the hypothesis holds.
  If $\eta_v = 1$, then $\Pi_v \simeq \Pi_v \otimes \eta_v$.
  Suppose that $\eta_v \neq 1$.
  By Lemma~\ref{lemma:semisimple-invariant}, the class $c(\pi_v)$ has a representative in $\Ad'(\PGL_3(\C))$.
  Since $c(\Pi_v)$ has eigenvalue $-1$, two eigenvalues of a lift of the corresponding element of $\PGL_3(\C)$ to $\GL_3(\C)$ have ratio $-1$.
  We write the three eigenvalues as $a, -a, b$.
  Then, the eigenvalues of $c(\Pi_v)$ are $1, 1, -1, -1, \pm a/b, \pm b/a$, so that $\Pi_v \simeq \Pi_v \otimes \eta_v$.
  By Jacquet--Shalika's theorem \cite{JacquetShalika1981-EulerProductsII}*{Theorem 4.4}, we have $\Pi \cong \Pi \otimes \eta$.
\end{proof}

In particular, if $\omega_{\Pi_i} \neq 1$, then $\Pi \simeq \Pi \otimes \omega_{\Pi_i}$ by Lemma~\ref{lemma:quadratic-implies-trivial}.
Indeed, the eigenvalues of $c(\Pi_{i,v})$ other than $\pm 1$ occur in inverse pairs.
Thus, if the determinant is $-1$, one of the eigenvalues is $-1$.

\subsection{The case of $n_1 = 1$}

\begin{corollary}\label{corollary:trivial-contained}
  We have $\mathbf{1} \prec \Pi$.
\end{corollary}

\begin{proof}
  If $\Pi_1 \neq \mathbf{1}$, then $\Pi \simeq \Pi \otimes \Pi_1$ by Lemma~\ref{lemma:quadratic-implies-trivial}.
  Thus, $\Pi_1 \otimes \Pi_1 = \mathbf{1}$ occurs as an isobaric summand of $\Pi$.
\end{proof}

\subsection{The case of $n_1 \geq 2$}

Suppose henceforth that the trivial character $\mathbf{1}$ does not occur as an isobaric summand of $\Pi$.
Then, we have $n_1 \geq 2$.
The possible partitions of $8$ are
\begin{align*}
  (2, 2, 2, 2), \quad (2, 2, 4), \quad (2, 3, 3), \quad (2, 6), \quad (3, 5), \quad (4, 4), \quad (8).
\end{align*}
If $n_i = 2$, let $E/F$ be the quadratic extension corresponding to $\omega_{\Pi_i}$.
By \cite{GeeTaibi2019-ArthurSMultiplicityFormulaGSp4Restriction}*{Theorem 2.7.1(2)}, we have $\Pi_i = \mathrm{AI}_{E/F}(\chi)$ for a Hecke character $\chi$ of $E$.
For the nontrivial element $s$ of $\Gal(E/F)$, we have $\chi^s = \chi^{-1} \neq \chi$.

\begin{lemma}\label{lem:triality-global-cube}
  Let $S$ be a sufficiently large finite set of places of $F$ containing the archimedean places and the places where $\pi$ or $\Pi$ is ramified.
  Then, we have
  \begin{align}
    L^S(s, \Pi \times \Pi) = L^S(s, \Pi, \wedge^3) L^S(s, \Pi). \label{eq:triality-global-cube}
  \end{align}
  In particular, $L^S(s, \Pi, \wedge^3)$ has a pole of order $r$ at $s = 1$.
  If the transfers $\Pi \boxtimes \Pi$ and $\wedge^3 \Pi$ exist as isobaric representations, then
  \begin{align*}
    \Pi \boxtimes \Pi = \wedge^3 \Pi \boxplus \Pi.
  \end{align*}
\end{lemma}

\begin{proof}
  As representations of $\Spin_8(\C)$, we have
  \begin{align*}
    \Spin_{\varpi_3} \otimes \Spin_{\varpi_4} \simeq \wedge^3 \Std \oplus \Std.
  \end{align*}
  By triality, the standard representation $\Std$ and both half-spin representations send $c(\pi_v)$ to $c(\Pi_v)$ at every place $v \notin S$.
  This gives \eqref{eq:triality-global-cube} and, when the transfers exist, the isobaric decomposition by Jacquet--Shalika's theorem \cite{JacquetShalika1981-EulerProductsII}*{Theorem 4.4}.

  Since the representations $\Pi_i$ are distinct and self-dual, $L^S(s, \Pi \times \Pi)$ has a pole of order $r$ at $s = 1$.
  Since $n_i \geq 2$ for every $i$, the standard $L$-function $L^S(s, \Pi)$ is holomorphic and nonzero there, see \cite{ArthurClozel1989-SimpleAlgebrasBaseChangeAdvancedTheory}*{Chap. III, (2.2)--(2.3), p.~200}.
  Thus, the assertion on the order of the pole follows from \eqref{eq:triality-global-cube}.
\end{proof}

We compute this order by decomposing the exterior cube at the unramified places.
For a place $v \notin S$, let $V_i$ be the space on which $c(\Pi_{i,v})$ acts.
We use the decomposition
\begin{align*}
  \wedge^3\Bigl(\bigoplus_i V_i\Bigr)
    \simeq \bigoplus_i \wedge^3 V_i
    \oplus \bigoplus_{i \neq j} (\wedge^2 V_i \otimes V_j)
    \oplus \bigoplus_{i < j < k} (V_i \otimes V_j \otimes V_k).
\end{align*}

\begin{lemma}
  The case $(2, 2, 4)$ does not occur.
\end{lemma}

\begin{proof}
  We write $\Pi = \Pi_1 \boxplus \Pi_2 \boxplus \Pi_3$ and $\omega_i = \omega_{\Pi_i}$ with $n_1 = n_2 = 2$ and $n_3 = 4$.
  By \cite{Kim2003-FunctorialityExteriorSquareGL4SymmetricFourth}*{Theorem 5.3.1} and \cite{Ramakrishnan2000-ModularityRankinSelbergSeriesMultiplicityOne}*{Lemma 3.1.1(II)}, the exterior square $\wedge^2 \Pi_3$ and the tensor product $\Pi_1 \boxtimes \Pi_2$ are isobaric transfers.
  Let $m_i$ be the multiplicity of $\Pi_i$ in $\wedge^2 \Pi_3$ and $t$ that of $\Pi_3$ in $\Pi_1 \boxtimes \Pi_2$.
  For $S$ sufficiently large, $L^S(s, \Pi, \wedge^3)$ has a pole of order $3$ at $s = 1$ by Lemma~\ref{lem:triality-global-cube}.
  Comparing the poles of the Rankin--Selberg $L$-functions at $s = 1$, we obtain $m_1 + m_2 + t = 3$ \cite{JacquetShalika1981-EulerProductsII}*{Sections 3.3, 3.6 and 3.7}.
  All remaining factors are standard $L$-functions of character twists of cuspidal representations of degree greater than $1$.

  If $t = 0$, the $\Pi_i$ exhaust $\wedge^2 \Pi_3$.
  Taking determinants yields $\omega_1^{m_1}\omega_2^{m_2} = \omega_{\Pi_3}^3 = \omega_1\omega_2$.
  If $\omega_1 \neq \omega_2$, both $m_i$ must be odd, contrary to $m_1 + m_2 = 3$.
  If $\omega_1 = \omega_2$, the same equation gives $\omega_1^3 = 1$, again impossible.

  If $t = 1$, then $\Pi_3 = \Pi_1 \boxtimes \Pi_2$ has trivial central character, so $\omega_1 = \omega_2$.
  Let $E/F$ be the quadratic extension corresponding to $\omega_1$.
  For $i = 1, 2$, we choose a Hecke character $\chi_i$ of $E$ such that $\Pi_i = \mathrm{AI}_{E/F}(\chi_i)$.
  The tensor product $\Pi_1 \boxtimes \Pi_2$ is the isobaric sum of the automorphic inductions of $\chi_1\chi_2$ and $\chi_1\chi_2^s$, contrary to the cuspidality of $\Pi_3$.
\end{proof}

Thus, the remaining possibilities are
\begin{align}
  (2, 2, 2, 2), \quad (2, 3, 3), \quad (2, 6), \quad (3, 5), \quad (4, 4), \quad (8). \label{eq:remaining-possibilities}
\end{align}

\section{Explicit descriptions of the global standard parameters}\label{sec:explicit-global-parameters}

For each of the first five partitions in \eqref{eq:remaining-possibilities}, we describe a cuspidal representation of $\GL_3(\A_F)$ whose weak adjoint lift is $\Pi$.
For the partition $(8)$, we state Conjecture~\ref{conj:GL8-SL3-descent} and recall some examples.

\subsection{Case 1: The partition $(2, 2, 2, 2)$}\label{subsec:2-2-2-2}

We write the parameter as $\Pi = \Pi_1 \boxplus \Pi_2 \boxplus \Pi_3 \boxplus \Pi_4$ with $n_i = 2$.
For pairwise distinct $i, j, k$, let $t_{ijk}$ be the multiplicity of $\Pi_k$ in $\Pi_i \boxtimes \Pi_j$.
By Lemma~\ref{lem:triality-global-cube}, the pole of $L^S(s, \Pi, \wedge^3)$ at $s = 1$ has order $4$.
Only the triple products contribute to this pole, so that $t_{123} + t_{124} + t_{134} + t_{234} = 4$.
Furthermore, we have
\begin{align*}
  t_{ijk} + t_{ijl} \leq 2 \qquad (i, j, k, l\ \text{pairwise distinct}),
\end{align*}
because of the degree of the tensor product $\Pi_i \boxtimes \Pi_j$.
Thus, we have $t_{ijk} = 1$ for all pairwise distinct $i, j, k$.

By taking the central character, we have $\omega_{\Pi_i} = \omega_{\Pi_j}$ for all $i, j$.
This implies that all $\Pi_i$ are automorphically induced from the same quadratic extension $E/F$.
For each $i$, we choose a Hecke character $\chi_i$ of $E$ such that $\Pi_i = \mathrm{AI}_{E/F}(\chi_i)$.
Then, from the equation $\Pi_1 \boxtimes \Pi_2 = \Pi_3 \boxplus \Pi_4$, we may assume that $\chi_3 = \chi_1 \chi_2$ and $\chi_4 = \chi_1 \chi_2^{-1}$.
The remaining equations give $\chi_1^3 = \chi_2^3 = 1$.
Since $\Pi_1 \not\simeq \Pi_2$, the two cubic characters are independent.

Let $L/E$ be the extension defined by $\chi_1$ and $\chi_2$.
The nontrivial element of $\Gal(E/F)$ acts on both characters by inversion.
Thus, $L/F$ is Galois, each representation $I_E^F(\chi_i)$ factors through $\Gal(L/F)$, and $\Gal(L/F) \cong \F_3^2 \rtimes \Z/2\Z$, where the action of $\Z/2\Z$ on $\F_3^2$ is given by $x \mapsto -x$.

\begin{lemma}\label{lem:2-2-2-2-adjoint}
  There exists a non-Galois cubic extension $M/F$ and a Hecke character $\chi$ of $M$ such that $\Pi = \Ad(\mathrm{AI}_{M/F}(\chi))$.
\end{lemma}

\begin{proof}
  We consider the vector space $V$ over $\C$ with the basis $\{ e_j \}_{j \in \Z/3\Z}$.
  We choose generators $X, Y$ of $\F_3^2$ and a generator $s$ of $\Z/2\Z$.
  We define a projective action of $\Gal(L/F)$ on this vector space by
  \begin{align*}
    X e_j = \zeta_3^j e_j, \quad Y e_j = e_{j+1}, \quad s e_j = e_{-j},
  \end{align*}
  where $\zeta_3$ is a primitive cubic root of unity.
  The induced action on $\sl(V)$ corresponds to $\Pi$.

  By Tate's theorem \cite{CalegariMazur2009-NearlyOrdinary}*{Theorem 5.4}, the pullback to $\Gal(\overline{F}/F)$ has a linear lift.
  Let $M = L^{\langle X, s\rangle}$.
  The stabilizer of the line $\C e_0$ is $\Gal(\overline{F}/M)$, and $Y$ cycles the three lines $\C e_j$.
  Thus, the lift is induced from the character on $\C e_0$.
  For the corresponding Hecke character $\chi$ of $M$, we have $\Pi = \Ad(\mathrm{AI}_{M/F}(\chi))$.
\end{proof}

The automorphic induction $\mathrm{AI}_{M/F}(\chi)$ is cuspidal by \cite{JacquetPiatetskiShapiroShalika1981-RelvementCubiqueNonNormal}*{Section 2}.
This is case (c) of \cite{Gan2026-TrialityAdjointLiftingGL3}*{Theorem 8.4}.

\subsection{Case 2: The partition $(2, 3, 3)$}

We write $\Pi_1 = \mathrm{AI}_{E/F}(\chi)$ with $\omega_{\Pi_1} = \omega_{E/F}$.
Since $\omega_{\Pi_2} \omega_{\Pi_3} = \omega_{E/F}$, we may assume that $\omega_{\Pi_3} \neq 1$.
By Lemma~\ref{lemma:quadratic-implies-trivial}, we have $\Pi \simeq \Pi \otimes \omega_{\Pi_3}$.
The twist of $\Pi_3$ by $\omega_{\Pi_3}$ has trivial central character since $\Pi_3$ has degree $3$.
Thus, it is $\Pi_2$ and we have $\omega_{\Pi_2} = 1$ and $\Pi_3 \simeq \Pi_2 \otimes \omega_{E/F}$.

By Lemma~\ref{lem:triality-global-cube}, the pole of $L^S(z, \Pi, \wedge^3)$ at $z = 1$ has order $3$.
We compute the factors of this $L$-function using $\wedge^2 \Pi_i \simeq \Pi_i \otimes \omega_{\Pi_i}$ for $i = 2, 3$.
Let $S_E$ be the set of places of $E$ above $S$ and let $\Pi_{i,E}$ denote the base change of $\Pi_i$ to $E$.
Since $\Pi_1$ is automorphically induced from $\chi$, the triple product gives a Rankin--Selberg $L$-function over $E$.
Thus, we have
\begin{align*}
  L^S(z, \Pi, \wedge^3)
    &= \prod_{i = 2}^3 \Bigl(L^S(z, \omega_{\Pi_i}) L^S(z, \Pi_i \otimes \omega_{E/F})\Bigr) \\
    &\quad \times \prod_{i = 2}^3 \prod_{\substack{1 \leq j \leq 3 \\ j \neq i}}
      L^S\bigl(z, (\Pi_i \otimes \omega_{\Pi_i}) \times \Pi_j\bigr) \\
    &\quad \times L^{S_E}\bigl(z, (\Pi_{2,E} \otimes \chi) \times \Pi_{3,E}\bigr).
\end{align*}
In the first two lines, only the factors for $\omega_{\Pi_2}$ and for $(i, j) = (3, 2)$ have poles at $z = 1$, both simple.
The base changes $\Pi_{2,E}$ and $\Pi_{3,E}$ are cuspidal since $E/F$ is quadratic and both representations have degree $3$ \cite{ArthurClozel1989-SimpleAlgebrasBaseChangeAdvancedTheory}*{Chap. III, Theorem 4.2(a)}.
Thus, the last factor has a simple pole.
Since $\Pi_{3,E} \simeq \Pi_{2,E}$, we have $\Pi_{2,E} \simeq \Pi_{2,E} \otimes \chi$.
Taking central characters, we obtain $\chi^3 = 1$.
Since $\chi^s = \chi^{-1} \neq \chi$, the cyclic cubic extension $L/E$ corresponding to $\chi$ satisfies $\Gal(L/F) \simeq S_3$.
By \cite{ArthurClozel1989-SimpleAlgebrasBaseChangeAdvancedTheory}*{Chap. III, Theorem 4.2(b), (e) and Section 6}, we have $\Pi_{2,E} = \mathrm{AI}_{L/E}(\lambda')$ for a Hecke character $\lambda'$ of $L$.

Since $\Pi_{2,E}$ is cuspidal and self-dual, the three conjugates of $\lambda'$ under $\Gal(L/E)$ are distinct and inversion permutes them.
Inversion commutes with a $3$-cycle, so it fixes all three characters.
Since $\Pi_{2,E}$ is invariant under $\Gal(E/F)$, some involution in $\Gal(L/F)$ fixes $\lambda'$.
Let $M$ be its fixed field.

By cyclic base change for $\GL_1$, we choose a Hecke character $\lambda$ of $M$ whose base change to $L$ is $\lambda'$.
The base change of $\mathrm{AI}_{M/F}(\lambda)$ to $E$ is $\Pi_{2,E}$.
After twisting $\lambda$ by the pullback of $\omega_{E/F}$ if necessary, we have $\Pi_2 = \mathrm{AI}_{M/F}(\lambda)$ and $\Pi_3 \simeq \Pi_2 \otimes \omega_{E/F}$.
By \cite{Gan2026-TrialityAdjointLiftingGL3}*{Theorem 8.4(b)}, the weak adjoint lift of $\mathrm{AI}_{M/F}(\lambda)$ is $\Pi$.

\begin{lemma}\label{lem:2-3-3-adjoint}
  There exists a non-Galois cubic extension $M/F$ and a Hecke character $\lambda$ of $M$ such that $\Pi = \Ad(\mathrm{AI}_{M/F}(\lambda))$.
\end{lemma}

The automorphic induction $\mathrm{AI}_{M/F}(\lambda)$ is cuspidal by \cite{JacquetPiatetskiShapiroShalika1981-RelvementCubiqueNonNormal}*{Section 2}.

\subsection{Case 3: The partition $(2, 6)$}

We write $\Pi_1 = \mathrm{AI}_{E/F}(\chi)$ with $\omega_{\Pi_1} = \omega_{E/F}$.
By Lemma~\ref{lemma:quadratic-implies-trivial}, we have $\Pi \simeq \Pi \otimes \omega_{E/F}$, since $c(\Pi_{1,v})$ has eigenvalues $1, -1$ at each unramified inert place $v$.
Thus, $\Pi_2 \simeq \Pi_2 \otimes \omega_{E/F}$.
By \cite{ArthurClozel1989-SimpleAlgebrasBaseChangeAdvancedTheory}*{Chap. III, Theorem 4.2(b), (e) and Section 6}, we have $\Pi_2 = \mathrm{AI}_{E/F}(A)$ for a cuspidal representation $A$ of $\GL_3(\A_E)$ with $A^s \not\simeq A$.
We put $\alpha = \omega_A$.
Since $\omega_{\Pi_2} = \omega_{E/F}$, we have $\alpha|_{C_F} = 1$ and $\alpha^s = \alpha^{-1}$.

By Lemma~\ref{lem:triality-global-cube}, $L^S(z, \Pi, \wedge^3)$ has a pole of order $2$ at $z = 1$.
We first compute $L^S(z, \Pi_2, \wedge^3)$ at the unramified places.
The base change of $\Pi_2$ to $E$ is $A \boxplus A^s$.
In the exterior cube, $s$ interchanges the two determinants and also the two terms obtained by tensoring the exterior square of one summand with the other.
Since $\wedge^2 A \simeq A^\vee \otimes \alpha$, comparison of the unramified factors gives
\begin{align*}
  L^S(z, \Pi_2, \wedge^3)
    &= L^{S_E}(z, \alpha)
       L^{S_E}\bigl(z, (A^\vee \otimes \alpha) \times A^s\bigr).
\end{align*}
If the second factor had a pole at $z = 1$, we would have $A^s \simeq A \otimes \alpha^{-1}$.
Comparing central characters, we would obtain $\alpha^{-1} = \alpha^{-2}$, so that $\alpha = 1$ and $A^s \simeq A$, a contradiction.

For the terms involving $\Pi_1$, we use $\wedge^2 \Pi_1 = \omega_{E/F}$ and $\Pi_1 = \mathrm{AI}_{E/F}(\chi)$.
Thus, we have
\begin{align*}
  L^S(z, \Pi, \wedge^3)
    &= L^S(z, \Pi_2, \wedge^3) L^S(z, \Pi_2 \otimes \omega_{E/F}) \\
    &\quad \times L^{S_E}(z, A^\vee \otimes \alpha \chi)
      L^{S_E}\bigl(z, (A^s)^\vee \otimes \alpha^s \chi\bigr) \\
    &\quad \times L^{S_E}\bigl(z, (A \otimes \chi) \times A^s\bigr).
\end{align*}
Only $L^{S_E}(z, \alpha)$ and the last Rankin--Selberg factor can have poles at $z = 1$, each of order at most $1$.
Thus, both poles are simple, so $\alpha = 1$ and $A^s \simeq A^\vee \otimes \chi^{-1}$.

Taking central characters, we obtain $\chi^3 = 1$.
Applying $s$ and using $\chi^s = \chi^{-1}$, we have $A \simeq A \otimes \chi^2$.
Thus, $A \simeq A \otimes \chi$ and $A^s \simeq A^\vee$.
Let $L/E$ be the cyclic cubic extension corresponding to $\chi$.
As in Case 2, we have $\Gal(L/F) \simeq S_3$ and $A = \mathrm{AI}_{L/E}(\lambda)$ for a Hecke character $\lambda$ of $L$ \cite{ArthurClozel1989-SimpleAlgebrasBaseChangeAdvancedTheory}*{Chap. III, Theorem 4.2(b), (e) and Section 6}.

Since $[L:E] = 3$, we have $\lambda|_{C_E} = \omega_A = 1$.
We choose a generator $t$ of $\Gal(L/E)$.
The map $x \mapsto x / t^{-1}x$ identifies the compact group $C_L/C_E$ with a closed subgroup of $C_L$.
By Pontryagin duality, we extend the character induced by $\lambda$ on this subgroup to a character $\beta$ of $C_L$, as in \cite{Takanashi2025-NoteSauvageotDensityPrinciple}*{proof of Corollary 8.3}.
Thus, we have $\lambda = \beta / (t \beta)$.
Since $A^s \simeq A^\vee$, the conjugates of $\lambda$ under $\Gal(L/E)$ are sent by any lift of $s$ to their inverses up to permutation.
Thus, we may choose a lift $u$ such that $u \lambda = (t^{-1} \lambda)^{-1}$.
We set $\delta = u \beta / \beta$.
Then, we have $t \delta = \delta$ and $u \delta = \delta^{-1}$.
This implies that $\nu = \beta (t \beta) (t^2 \beta) \delta$ is $t$-invariant and $u \nu = \nu \delta$.
Thus, replacing $\beta$ by $\beta \nu^{-1}$, we may assume that $\beta$ is $u$-invariant.

Let $M = L^{\langle u \rangle}$.
Then, $\beta$ is the base change of a Hecke character $\beta'$ of $M$.
On the diagonal matrices of trace zero, the adjoint action of $I_M^F(\beta')$ gives $\rho_L$, corresponding to $\Pi_1$.
On the off-diagonal matrices, it gives $I_L^F(\beta / (t \beta)) = I_L^F(\lambda)$, corresponding to $\Pi_2$.
Thus, the weak adjoint lift of $\mathrm{AI}_{M/F}(\beta')$ is $\Pi$.

\begin{lemma}\label{lem:2-6-adjoint}
  There exists a non-Galois cubic extension $M/F$ and a Hecke character $\beta'$ of $M$ such that $\Pi = \Ad(\mathrm{AI}_{M/F}(\beta'))$.
\end{lemma}

The automorphic induction $\mathrm{AI}_{M/F}(\beta')$ is cuspidal by \cite{JacquetPiatetskiShapiroShalika1981-RelvementCubiqueNonNormal}*{Section 2}.
This is case (a) of \cite{Gan2026-TrialityAdjointLiftingGL3}*{Theorem 8.4}.

\subsection{Case 4: The partition $(3, 5)$}

We write $\Pi = \Pi_1 \boxplus \Pi_2$ with $n_1 = 3$ and $n_2 = 5$.

\begin{lemma}
  The central character of $\Pi_1$ is trivial.
\end{lemma}

\begin{proof}
  Otherwise, $\Pi \simeq \Pi \otimes \omega_{\Pi_1}$ by Lemma~\ref{lemma:quadratic-implies-trivial}.
  Thus, $\Pi_1 \simeq \Pi_1 \otimes \omega_{\Pi_1}$, contrary to $n_1 = 3$.
\end{proof}

We can write $\Pi_1 = \Sym^2 \tau \otimes \omega_{\tau}^{-1}$ for a cuspidal automorphic representation $\tau$ of $\GL_2(\A_F)$ \cite{Ramakrishnan2014-ExerciseConcerningSelfdualCuspFormsGL3}*{Theorem A}.
As in \cite{ChenevierGan2025-TrialityFunctoriality}*{proof of Theorem 6.9}, we use triality.
By \cite{HiragaSaito2012-OnLpacketsInnerFormsSLn}*{Theorem 4.14 and Remark 4.23}, we choose a discrete automorphic representation of $\GSp_4(\A_F)$ whose restriction contains a member of the packet of $\Sp_4(\A_F)$ with parameter $\Pi_2$.
Since $\Pi_2$ is cuspidal of degree $5$, the spin transfer $\Pi'$ to $\GL_4$ is cuspidal as in \cite{GeeTaibi2019-ArthurSMultiplicityFormulaGSp4Restriction}*{proof of Theorem 8.1.2, p.~517}.

We restrict the product of the packets of $\tau$ and the representation of $\GSp_4(\A_F)$ to the twisted endoscopic group $\GSp_2 \times_{\GL_1} \GSp_4$ of $\GSO_8$ \cite{Xu2018-LPacketsQuasisplitGSp2nGO2n}*{Section 2.1.3, p.~88}.
Neither $\Pi_1$ nor $\Pi_2$ is of $\GL$-type since both degrees are odd.
Thus, we apply \cite{Xu2025-GlobalLPacketsQuasisplitGSp2nGO2n}*{Definition 4.4, Theorem 4.6 and Section 9.1.2} to $\Pi_1 \boxplus \Pi_2$ and $\operatorname{diag}(I_3, -I_5)$.
Up to local outer conjugacy, the transferred packet differs from that of the pullback of $\pi$ by a similitude twist \cite{Xu2025-GlobalLPacketsQuasisplitGSp2nGO2n}*{Theorem 4.1(1)}.

Both half-spin representations restrict to the tensor product of the two spin representations \cite{ChenevierGan2025-TrialityFunctoriality}*{Section 2.1}.
Thus, by triality and \cite{Xu2025-GlobalLPacketsQuasisplitGSp2nGO2n}*{proof of Proposition 8.7, p.~444}, after twisting $\Pi'$ by a Hecke character, we have $c(\Pi_v) = c(\tau_v) \otimes c(\Pi'_v)$ at almost every place $v$.
Since $\Pi_1 = \Ad(\tau)$ occurs once in $\Pi$, the partial Rankin--Selberg $L$-function $L^S(s, \Pi_1 \times \Pi^\vee)$ has a simple pole at $s = 1$.

At each unramified place $v$, we apply the Clebsch--Gordan formula to $\Ad(c(\tau_v)) \otimes c(\tau_v)^\vee$ and obtain
\begin{align*}
  L^S(s, \Pi_1 \times \Pi^\vee)
  &= L^S\bigl(s, (\Sym^3\tau \otimes \omega_\tau^{-2}) \times (\Pi')^\vee\bigr)
     L^S\bigl(s, \tau^\vee \times (\Pi')^\vee\bigr).
\end{align*}
The second factor is holomorphic at $s = 1$ since $\tau$ and $\Pi'$ are cuspidal of different degrees.
By \cite{KimShahidi2002-FunctorialProductsSymmetricCube}*{Theorem 6.1}, $\Sym^3\tau$ is automorphic.
The pole of the first factor and the cuspidality of $\Pi'$ of degree $4$ therefore give $\Pi' \simeq \Sym^3\tau \otimes \omega_\tau^{-2}$.
Applying the Clebsch--Gordan formula to $c(\tau_v) \otimes \Sym^3 c(\tau_v)$ and using Jacquet--Shalika's theorem \cite{JacquetShalika1981-EulerProductsII}*{Theorem 4.4}, we obtain
\begin{align*}
  \Pi = \Ad(\tau) \boxplus (\Sym^4\tau \otimes \omega_\tau^{-2}).
\end{align*}

\begin{lemma}\label{lem:3-5-adjoint}
  There exists a cuspidal representation $\tau$ of $\GL_2(\A_F)$ such that, for $\sigma' = \Ad(\tau)$, we have
  \begin{align*}
    \Pi = \Ad(\sigma') = \Ad(\tau) \boxplus (\Sym^4 \tau \otimes \omega_\tau^{-2}).
  \end{align*}
\end{lemma}

This is the decomposition in \cite{Gan2026-TrialityAdjointLiftingGL3}*{Theorem 9.2}.
The automorphy of $\Sym^4 \tau \otimes \omega_{\tau}^{-2}$ follows from \cite{Kim2003-FunctorialityExteriorSquareGL4SymmetricFourth}*{Theorem B}.

\begin{lemma}\label{lem:3-5-essentially-self-dual}
  Let $\sigma'$ be an essentially self-dual cuspidal representation of $\GL_3(\A_F)$.
  Then, $\Ad(\sigma')$ has a cuspidal isobaric summand of degree $3$.
\end{lemma}

\begin{proof}
  We choose a Hecke character $\chi$ of $F$ such that $(\sigma')^\vee \simeq \sigma' \otimes \chi$.
  Comparing central characters, we obtain $\chi^3 = \omega_{\sigma'}^{-2}$.
  Thus, $\sigma' \otimes \omega_{\sigma'} \chi^2$ is self-dual with trivial central character.
  By \cite{Ramakrishnan2014-ExerciseConcerningSelfdualCuspFormsGL3}*{Theorem A}, this twist is $\Ad(\tau)$ for a cuspidal automorphic representation $\tau$ of $\GL_2(\A_F)$.
  By \cite{Gan2026-TrialityAdjointLiftingGL3}*{(9.1)}, $\Ad(\tau)$ occurs as an isobaric summand of $\Ad(\Ad(\tau)) = \Ad(\sigma')$.
\end{proof}

\subsection{Case 5: The partition $(4, 4)$}

We write $\Pi = \Pi_1 \boxplus \Pi_2$ with $n_1 = n_2 = 4$.
By Lemma~\ref{lem:triality-global-cube}, the pole of $L^S(s, \Pi, \wedge^3)$ at $s = 1$ has order $2$.
The exterior cubes of the individual summands give the standard $L$-functions of $\Pi_i^\vee \otimes \omega_{\Pi_i}$.
Each exterior square is an isobaric transfer of degree $6$ and can contain the other summand at most once.
Thus, both Rankin--Selberg factors have simple poles, so $\Pi_2 \prec \wedge^2 \Pi_1$ and $\Pi_1 \prec \wedge^2 \Pi_2$.

\begin{lemma}
  We have $\omega_{\Pi_1} \neq \mathbf{1}$.
\end{lemma}

\begin{proof}
  Suppose that $\omega_{\Pi_1} = \mathbf{1}$.
  Since $\Pi_1$ is of orthogonal type, it is the standard lift of a discrete automorphic representation of split $\SO_4$ by \cite{GeeTaibi2019-ArthurSMultiplicityFormulaGSp4Restriction}*{Theorem 2.6.1}.
  By \cite{takanashi2026endoscopicdescriptionlocallanglands}*{Theorems A.14--A.15 and Remark A.17}, $\wedge^2 \Pi_1$ is an isobaric sum of two representations of degree $3$.
  This contradicts $\Pi_2 \prec \wedge^2 \Pi_1$ since $\Pi_2$ is cuspidal of degree $4$.
\end{proof}

We set $\omega = \omega_{\Pi_1} = \omega_{\Pi_2}$.
Since we have
\begin{align*}
  \wedge^2 \Pi_1 = \wedge^2 \Pi_1^{\vee} \otimes \omega = \wedge^2 \Pi_1 \otimes \omega,
\end{align*}
we have $\Pi_2 = \Pi_2 \otimes \omega$.
Similarly, we have $\Pi_1 = \Pi_1 \otimes \omega$.
Let $E/F$ be the quadratic extension corresponding to $\omega$ and let $s$ be the nontrivial element of $\Gal(E/F)$.
Then, we can write $\Pi_i = \mathrm{AI}_{E/F}(\delta_i)$ for a cuspidal automorphic representation $\delta_i$ of $\GL_2(\A_E)$ such that $\delta_i \neq \delta_i^s$ \cite{ArthurClozel1989-SimpleAlgebrasBaseChangeAdvancedTheory}*{Chap. III, Theorem 4.2(b), (e) and Section 6}.
By considering the decompositions of $\wedge^2 \Pi_1$ and $\wedge^2 \Pi_2$ over $E$, we have
\begin{align*}
  \delta_1 \boxtimes \delta_1^s = \delta_2 \boxplus \delta_2^s, \quad \delta_2 \boxtimes \delta_2^s = \delta_1 \boxplus \delta_1^s.
\end{align*}

\begin{lemma}
  The representations $\delta_i$ are self-dual and of orthogonal type.
\end{lemma}

\begin{proof}
  We first claim that $\delta_i^s \neq \delta_i^{\vee}$.
  If not, then $\delta_i \boxtimes \delta_i^s$ contains the trivial character, contradicting its decomposition above into two cuspidal summands of degree $2$.
  Thus, we have $\delta_i = \delta_i^{\vee}$ by the self-duality of $\Pi_i$.
  Since $\omega_{\Pi_i} = \omega_{\delta_i}|_{C_F}$ is nontrivial, so is $\omega_{\delta_i}$.
  Thus, both representations $\delta_i$ are of orthogonal type.
\end{proof}

We apply the argument of Section~\ref{subsec:2-2-2-2} over $E$.
We obtain a Galois extension $K/E$ with $\Gal(K/E) \simeq \F_3^2 \rtimes \Z/2\Z$.
The four pairs of nontrivial characters of $\F_3^2$ give the four induced Galois representations corresponding to $\delta_1, \delta_2, \delta_1^s, \delta_2^s$.
Since $s$ permutes these representations, the intersection of their kernels in $\Gal(\overline{F}/E)$ is normal in $\Gal(\overline{F}/F)$.
Thus, $K/F$ is Galois.

\begin{lemma}
  The Galois group $\Gal(K/F)$ is isomorphic to $\F_3^2 \rtimes \Z/4\Z$.
\end{lemma}

\begin{proof}
  We choose a lift $u$ of $s$ in a Sylow $2$-subgroup of $\Gal(K/F)$.
  The action of $u$ on the four pairs of characters interchanges $\delta_i$ and $\delta_i^s$ for $i = 1, 2$.
  Thus, $u$ fixes no line in the dual of $\F_3^2$.
  If $u$ had order $2$, its eigenvalues would lie in $\{1, -1\}$ and it would fix a line.
  Hence, $u$ has order $4$ and generates the Sylow $2$-subgroup.
\end{proof}

We use the Heisenberg--Weil representation of the Jacobi group $J(W) = H(W) \rtimes \Sp(W)$ as in \cite{Gan2026-TrialityAdjointLiftingGL3}*{Sections 11.1--11.2 and 11.5}.
Here $W$ is a $2$-dimensional symplectic vector space over $\F_3$ and $H(W)$ is its Heisenberg group.
The center of $H(W)$ acts by scalars, so we obtain a projective representation of $W \rtimes \Sp(W)$.

\begin{lemma}\label{lem:4-4-adjoint}
  There exists a projective Heisenberg--Weil representation $\rho$ of $\Gal(K/F)$ of dimension $3$ such that $\Ad(\rho)$ corresponds to $\Pi$ at almost every place.
  Furthermore, there exists a cuspidal automorphic representation $\sigma'$ of $\GL_3(\A_F)$ such that $\Pi = \Ad(\sigma')$.
\end{lemma}

\begin{proof}
  Again, by Tate's theorem \cite{CalegariMazur2009-NearlyOrdinary}*{Theorem 5.4}, the pullback to $\Gal(\overline{F}/F)$ has a linear lift.
  The automorphy of this representation follows from a similar argument as in \cite{Gan2026-TrialityAdjointLiftingGL3}*{Section 11.5}.
\end{proof}

\subsection{Case 6: The partition $(8)$}

\begin{conjecture}\label{conj:GL8-SL3-descent}
  Let $\Pi$ be a cuspidal automorphic representation of $\GL_8(\A_F)$.
  Suppose that at almost every place $v$ of $F$, the Satake parameter $c(\Pi_v)$ has a representative in the image of $\Ad \colon \PGL_3(\C) \to \GL_8(\C)$.
  Then, there exists a cuspidal automorphic representation $\tau$ of $\SL_3(\A_F)$ such that $c(\Pi_v) = \Ad(c(\tau_v))$ for almost every place $v$ of $F$.
\end{conjecture}

The adjoint action of $\PGL_3(\C)$ on $\sl_3$ preserves the nonzero $3$-form $(X, Y, Z) \mapsto \tr(X[Y, Z])$.
We therefore consider the exterior cube $L$-function of $\Pi$.

\begin{lemma}\label{lem:GL8-exterior-cube-pole}
  Let $\Pi$ be a cuspidal automorphic representation of $\GL_8(\A_F)$ satisfying the condition on the Satake parameters in Conjecture~\ref{conj:GL8-SL3-descent}.
  Then, for a sufficiently large finite set $S$ of places of $F$, the $L$-function $L^S(s, \Pi, \wedge^3)$ has a simple pole at $s = 1$.
\end{lemma}

\begin{proof}
  We take $S$ so that for each place $v \notin S$, the representation $\Pi_v$ is unramified and $\Ad(g_v)$ represents $c(\Pi_v)$ for some $g_v \in \PGL_3(\C)$.
  By \cite{Gan2026-TrialityAdjointLiftingGL3}*{Corollary 2.3}, we have
  \begin{align*}
    \Ad \otimes \Ad \simeq \Ad \oplus \wedge^3 \Ad.
  \end{align*}
  Evaluating both sides at $g_v$ and comparing the unramified factors, we obtain \eqref{eq:triality-global-cube}.

  Since $\Ad$ is self-dual, we have $\Pi_v^\vee \simeq \Pi_v$ for each place $v \notin S$.
  Thus, $\Pi$ is self-dual by Jacquet--Shalika's theorem \cite{JacquetShalika1981-EulerProductsII}*{Theorem 4.4}.
  Since $\Pi$ is cuspidal, $L^S(s, \Pi \times \Pi)$ has a simple pole at $s = 1$ and $L^S(s, \Pi)$ is holomorphic and nonzero there, as in the proof of Lemma~\ref{lem:triality-global-cube}.
  Hence, the assertion follows from \eqref{eq:triality-global-cube}.
\end{proof}

\begin{remark*}
  Similarly, in \cite{HundleyLiu2023-AutomorphicDescentGL7G2}*{Theorem 1.0.2}, condition (2) on the Satake parameters implies (1).
  Indeed, the $7$-dimensional standard representation $V$ of $\rG_2(\C)$ is self-dual and satisfies $\wedge^3 V \simeq \Sym^2 V \oplus V$.
  Thus, for a cuspidal representation $\Sigma$ of $\GL_7(\A_F)$ satisfying (2), the same argument gives $\Sigma^\vee \simeq \Sigma$ and
  \begin{align*}
    L^S(s, \Sigma, \wedge^3) = L^S(s, \Sigma, \Sym^2) L^S(s, \Sigma).
  \end{align*}
  Since $\Sigma$ is self-dual of odd degree, it is of orthogonal type.
  Thus, the first factor on the right has a simple pole at $s = 1$ and the second is holomorphic and nonzero there, see the proofs of \cite{HundleyLiu2023-AutomorphicDescentGL7G2}*{Lemmas 4.2.15 and 4.2.16}.
\end{remark*}

As noted in \cite{Gan2026-TrialityAdjointLiftingGL3}*{proof of Theorem 9.2 and Section 10.1}, the maximal parabolic subgroup of $E_8$ with Levi subgroup of type $A_7$ gives rise to the exterior cube $L$-function of $\Pi$.
We expect Conjecture~\ref{conj:GL8-SL3-descent} to follow by a similar descent, taking the $E_6(a_1)$-Fourier coefficients of the Eisenstein series associated with $\Pi$ and this parabolic subgroup.

We now consider the examples in \cite{Gan2026-TrialityAdjointLiftingGL3}*{Section 11.6}.
With the notation of Case 5, let $\rho$ be a $3$-dimensional Heisenberg--Weil representation of $J(W)$.
We take the subgroups $Z_{\Sp(W)} \subset \Z/4\Z \subset Q_8 \subset \Sp(W)$ as in \cite{Gan2026-TrialityAdjointLiftingGL3}*{Section 11.1, (11.1)}.

\begin{theorem}[\cite{Gan2026-TrialityAdjointLiftingGL3}*{Theorem 11.2}, \cite{wang2026strongartinconjecturegeneralized}*{Theorem 1.1}]\label{thm:automorphy-tetrahedral}
  Let $F$ be a number field and let $M/F$ be a finite Galois extension with a fixed isomorphism $\Gal(M/F) \simeq H(W) \rtimes S$, where $S$ is one of the subgroups $Z_{\Sp(W)}, \Z/4\Z, Q_8, \Sp(W)$.
  We pull back the restriction of $\rho$ to $H(W) \rtimes S$ along the quotient map $\Gal(\overline F/F) \to \Gal(M/F)$.
  Then, the resulting Galois representation corresponds at almost every place to a cuspidal automorphic representation $\sigma'$ of $\GL_3(\A_F)$.
  When the subgroup $S$ is $Q_8$ or $\Sp(W)$, the weak adjoint lift $\Ad(\sigma')$ is cuspidal on $\GL_8(\A_F)$.
\end{theorem}

\begin{proof}
  When the subgroup $S$ is $Z_{\Sp(W)}$, $\Z/4\Z$ or $Q_8$, automorphy follows from \cite{Gan2026-TrialityAdjointLiftingGL3}*{Theorem 11.2}.
  When $S = Q_8$, the cuspidality of $\Ad(\sigma')$ follows from \cite{Gan2026-TrialityAdjointLiftingGL3}*{Section 11.5}.

  Suppose that $S = \Sp(W)$.
  Since the projective image of $\rho$ is $W \rtimes \Sp(W)$, automorphy follows from \cite{wang2026strongartinconjecturegeneralized}*{Theorem 1.1}.
  Let $K = M^{H(W) \rtimes Q_8}$.
  Then, $\Gal(K/F) \simeq \Sp(W)/Q_8 \simeq \Z/3\Z$.

  We compare the Satake parameters at almost every place of $K$.
  By Jacquet--Shalika's theorem \cite{JacquetShalika1981-EulerProductsII}*{Theorem 4.4}, the base change $\sigma'_K$ is the cuspidal representation attached to $\rho|_{H(W) \rtimes Q_8}$ and $\Ad(\sigma')_K = \Ad(\sigma'_K)$.
  By the case $S = Q_8$, the weak adjoint lift $\Ad(\sigma'_K)$ is cuspidal.
  Thus, $\Ad(\sigma')$ is also cuspidal.
\end{proof}

\section{Weak lifting from \texorpdfstring{$\SL_3$}{SL3} to \texorpdfstring{$\GL_8$}{GL8}}\label{sec:weak-lifting}

Let $F$ be a number field.
We use weak lifts in the sense of \cite{GanShinTakanashi2026-TwistedEndoscopyForTriality}*{Definition 3.1}, with compatibility of Satake parameters at almost all places and of infinitesimal characters at infinity.

\begin{theorem}[\cite{GanShinTakanashi2026-TwistedEndoscopyForTriality}*{Corollary 3.11 and its proof}]\label{theorem:weak-lift}
  Let $\sigma'$ be a unitary cuspidal representation of $\GL_3(\A_F)$.
  Then, $\sigma'$ has a weak adjoint lift $\Ad(\sigma')$ to $\GL_8(\A_F)$ which is an isobaric sum of unitary cuspidal representations.
  It is a common weak lift of the members of the global $L$-packet of $\SL_3$ determined by $\sigma'$, since they have the same Satake parameters at almost all places and the same infinitesimal character at infinity.
  Unless $\sigma'$ is automorphically induced from a Hecke character of a cyclic cubic extension of $F$, the summands are distinct and of orthogonal type by \cite{Gan2026-TrialityAdjointLiftingGL3}*{Theorem 1.3}.
\end{theorem}

We write $\widetilde{G}_z = G_z \rtimes \theta_z$ for the components of the global $K$-space of $\PGSO_8 \rtimes \theta$ \cite{Gan2026-TrialityAdjointLiftingGL3}*{Sections 4.1 and 7.1} and \cite{GanShinTakanashi2026-TwistedEndoscopyForTriality}*{Definition 1.2}.
Here, $\theta_z$ is the triality automorphism of $G_z = \PGSO(V_z, q_z)$ for the octonion norm form $(V_z, q_z)$.
In the following proposition, we compose the corresponding $L$-homomorphisms with $\Std_{\PGSO_8}$.

\begin{proposition}\label{prop:adjoint-primitive}
  Let $\Pi$ be a generic elliptic standard parameter containing no character as an isobaric summand, as in Cases 1--6 of Section~\ref{sec:explicit-global-parameters}.
  Then, $\Pi$ is not the standard weak lift of an automorphic representation of a proper Levi subgroup of $G_z$ or of a proper Levi subgroup or proper elliptic endoscopic group of $\rG_2$, $\SO_4$ or $\SL_3$.
\end{proposition}

\begin{proof}
  By \cite{GanShinTakanashi2026-TwistedEndoscopyForTriality}*{proof of Proposition 3.9}, the standard weak lift from a proper Levi subgroup of $G_z$ contains a cuspidal summand and its contragredient, counted with multiplicity.
  This contradicts the distinctness and self-duality of the summands of $\Pi$.

  By \cite{GanShinTakanashi2026-TwistedEndoscopyForTriality}*{Propositions 3.2, 3.3(a), 3.5 and 3.6}, the lifts from the proper Levi subgroups of $\rG_2$ and $\SL_3$, from $\PGL_3$ and from the endoscopic tori of $\SL_3$ factor through proper Levi subgroups of $\PGSO_8$.
  By \cite{GanShinTakanashi2026-TwistedEndoscopyForTriality}*{Section 3.1.3}, the lifts from the proper Levi subgroups of $\SO_4$ factor through proper Levi subgroups of $\rG_2$, and those from its endoscopic tori factor through $\SO_4$.

  For $\SO_4$, every discrete automorphic representation occurs in the restriction of a discrete automorphic representation of $\GSO_4$ by \cite{HiragaSaito2012-OnLpacketsInnerFormsSLn}*{Theorem 4.14 and Remark 4.23}.
  We write the latter as a pair $\tau_1, \tau_2$ of representations of $\GL_2(\A_F)$ with the same central character, ordered as in \cite{GanShinTakanashi2026-TwistedEndoscopyForTriality}*{Section 3.1.2}.
  If both are cuspidal, the standard lift of their packet is $\mathbf{1} \boxplus \Ad(\tau_2) \boxplus (\tau_1 \boxtimes \tau_2^\vee)$ by \cite{GelbartJacquet1978-RelationBetweenAutomorphicRepresentationsGL2GL3}*{Theorem 9.3 and Remark 9.9} and \cite{Ramakrishnan2000-ModularityRankinSelbergSeriesMultiplicityOne}*{Theorem M}.
  If either representation is not cuspidal, the lift factors through a proper Levi subgroup of $\rG_2$ by \cite{GanShinTakanashi2026-TwistedEndoscopyForTriality}*{proof of Proposition 3.3(b)}.
  Thus, Jacquet--Shalika's theorem \cite{JacquetShalika1981-EulerProductsII}*{Theorem 4.4} gives the assertion.
\end{proof}

\section{Local-global compatibility of the weak adjoint lift}\label{sec:adjoint-compatibility}

\begin{proposition}\label{prop:finite-image-local-compatibility}
  Let $F$ be a number field and let $\rho$ be a $3$-dimensional Heisenberg--Weil representation of $\Gal(\overline{F}/F)$ with finite image.
  Suppose that its projective image is $W \rtimes S$, where $W = \mathbf F_3^2$ and $S$ is $\Z/4\Z$, $Q_8$ or $\SL_2(\mathbf F_3)$.
  For each place $v$, we put $\rho_v = \rho|_{W_{F_v}}$.
  Let $\sigma'$ be a unitary cuspidal representation of $\GL_3(\A_F)$ such that $\phi_{\sigma'_v} \simeq \rho_v$ at almost every place $v$.
  Then, $\phi_{\sigma'_v} \simeq \rho_v$ at every place $v$.
\end{proposition}

\begin{proof}
  For each place $v$, let $\sigma'(\rho_v)$ be the representation of $\GL_3(F_v)$ with parameter $\rho_v$.
  We put $\sigma'(\rho) = \bigotimes'_v \sigma'(\rho_v)$.
  To prove that $\sigma'(\rho)$ is cuspidal automorphic, we apply \cite{JacquetPiatetskiShapiroShalika1979-AutomorphicFormsGL3II}*{Theorem 14.2} to the representation $\rho$ of the Weil group $W_F$.

  Since the lifts of $W$ act irreducibly and $\rho$ has finite image, $\rho$ is irreducible and unitary.
  It remains to show that the completed $L$-function $L(s, \rho \otimes \mu)$ is entire and bounded in vertical strips for every Hecke character $\mu$ of $F$.
  Since a twist by a power of the norm translates $s$, we may assume that $\mu$ is unitary.

  We fix a finite set $S_0$ containing the archimedean places and the finite places $v$ where $\rho$, $\sigma'$ or $\mu$ is ramified or $\phi_{\sigma'_v} \not\simeq \rho_v$.
  Since the local factors agree outside $S_0$, we have
  \begin{align*}
    L(s, \rho \otimes \mu)
    = L(s, \sigma' \otimes \mu)
    \prod_{v \in S_0} \frac{L(s, \rho_v \otimes \mu_v)}{L(s, \sigma'_v \otimes \mu_v)}.
  \end{align*}
  Since $\sigma' \otimes \mu$ is cuspidal, $L(s, \sigma' \otimes \mu)$ is entire and bounded in vertical strips by \cite{GodementJacquet1972-ZetaFunctionsSimpleAlgebras}*{Corollary 13.8 and Proposition 13.9(1)}.
  For each place $v \in S_0$, the local factor $L(s, \rho_v \otimes \mu_v)$ is holomorphic for $\Re(s) > 0$ since $\rho_v \otimes \mu_v$ is tempered.
  Moreover, $L(s, \sigma'_v \otimes \mu_v)^{-1}$ is entire.
  Thus, $L(s, \rho \otimes \mu)$ is holomorphic for $\Re(s) > 0$.
  Applying the same argument to $\rho^\vee$, $(\sigma')^\vee$ and $\mu^{-1}$, we see that $L(1 - s, \rho^\vee \otimes \mu^{-1})$ is holomorphic for $\Re(s) < 1$.
  Hence, $L(s, \rho \otimes \mu)$ is entire by the functional equation \cite{Tate1979-NumberTheoreticBackground}*{Theorem 3.5.3}.

  Let $b > 1$.
  In the strip $1/2 \leq \Re(s) \leq b$, each local ratio at a finite place is bounded by periodicity.
  At the archimedean places, the local ratios have at most polynomial growth by Stirling's formula, since the gamma factors have the same total degree.
  Thus, $L(s, \rho \otimes \mu)$ and $L(s, \rho^\vee \otimes \mu^{-1})$ have at most polynomial growth in this strip.

  Since the $\epsilon$-factor is bounded in vertical strips by \cite{Tate1979-NumberTheoreticBackground}*{(3.4.5) and (3.5.2)}, the functional equation gives the same estimate for $L(s, \rho \otimes \mu)$ in the strip $1 - b \leq \Re(s) \leq b$.
  On the line $\Re(s) = b$, boundedness follows from absolute convergence and Stirling's formula.
  The functional equation gives boundedness on the line $\Re(s) = 1 - b$.
  Thus, by the Phragm\'en--Lindel\"of principle, $L(s, \rho \otimes \mu)$ is bounded throughout the strip.

  At each finite place $v$, the tempered representation $\sigma'(\rho_v)$ is unitary with central character $\det \rho_v$.
  The local Langlands correspondence preserves the $L$- and $\epsilon$-factors of twists by characters.
  Thus, $\sigma'(\rho_v)$ is the unique representation in \cite{JacquetPiatetskiShapiroShalika1979-AutomorphicFormsGL3II}*{Theorem 14.2(1)}.
  At each archimedean place $v$, $\sigma'(\rho_v)$ is the representation defined in \cite{JacquetPiatetskiShapiroShalika1979-AutomorphicFormsGL3II}*{(10.3)}.

  By \cite{JacquetPiatetskiShapiroShalika1979-AutomorphicFormsGL3II}*{Theorem 14.2(2)}, the representation $\sigma'(\rho)$ is cuspidal automorphic.
  Since $\sigma'(\rho_v) \simeq \sigma'_v$ at almost every place $v$, we have $\sigma'(\rho) \simeq \sigma'$ by Jacquet--Shalika's theorem \cite{JacquetShalika1981-EulerProductsII}*{Theorem 4.4}.
\end{proof}

\begin{proposition}\label{prop:non-galois-adjoint-compatibility}
  Let $F$ be a number field and let $\sigma'$ be a unitary cuspidal representation of $\GL_3(\A_F)$ obtained by automorphic induction of a Hecke character $\chi$ of a non-Galois cubic extension $M/F$.
  Suppose that $\sigma'$ is as in Cases 1--3 of Section~\ref{sec:explicit-global-parameters} or that $\chi$ has finite order.
  Then, its weak adjoint lift is compatible with the local Langlands correspondence at every place.
\end{proposition}

\begin{proof}
  Let $L/F$ be the Galois closure of $M/F$ and let $E/F$ be its quadratic subextension.
  The induced representation $I_M^F(\chi)$ corresponds to $\sigma'$ at every place by \cite{JacquetPiatetskiShapiroShalika1979-AutomorphicFormsGL3II}*{Theorem 14.2, pp.~253--255}.
  We put $\chi_L = \chi \circ N_{L/M}$ and choose a generator $s$ of $\Gal(L/E)$.
  We also choose a nontrivial cubic character $\eta$ of $E$ associated to $L/E$.

  By \cite{Serre1977-LinearRepresentationsFiniteGroups}*{Section 7.3, Proposition 22} applied to $I_M^F(\chi)$ and Jacquet--Shalika's theorem \cite{JacquetShalika1981-EulerProductsII}*{Theorem 4.4}, the weak adjoint lift of $\sigma'$ is the isobaric sum of the two automorphic inductions
  \begin{align*}
    \mathrm{AI}_{E/F}(\eta)
    \quad
    \text{and}
    \quad
    \mathrm{AI}_{L/F}(\chi_L^s/\chi_L).
  \end{align*}
  We obtain both representations by successive automorphic inductions along cyclic extensions of prime degree.
  Therefore, automorphic induction and its local compatibility give the assertion \cite{ArthurClozel1989-SimpleAlgebrasBaseChangeAdvancedTheory}*{Chap. III, Theorem 6.2} and \cite{Henniart2012-InductionAutomorpheGlobale}*{Section 1.12, Theorem 5 and the remark in Section 3.7}.
\end{proof}

\begin{theorem}\label{theorem:explicit-adjoint-lifting}
  Let $F$ be a number field and let $\Pi = \Ad(\sigma')$ be the weak adjoint lift of a unitary cuspidal representation $\sigma'$ of $\GL_3(\A_F)$.
  \begin{enumerate}
    \item
    If $\sigma'$ is essentially self-dual as in Case 4, we have
    \begin{align*}
      \phi_{\Pi_v} \simeq \Ad \circ \phi_{\sigma'_v}
    \end{align*}
    at every place $v$ of $F$.
    \item
    Let $\rho$ be as in Proposition~\ref{prop:finite-image-local-compatibility} with $S = \Z/4\Z$ or $Q_8$.
    If $\phi_{\sigma'_v} \simeq \rho_v$ at almost every place $v$, the same equality as in (1) holds at every place.
  \end{enumerate}
\end{theorem}

\begin{proof}
  In Case 4, we have $\sigma' \simeq \Ad(\tau)$ up to Hecke twist for a cuspidal representation $\tau$ of $\GL_2(\A_F)$.
  Thus, we have
  \begin{align*}
    \Pi = \Sym^2\tau \otimes \omega_\tau^{-1}
    \boxplus \Sym^4\tau \otimes \omega_\tau^{-2}.
  \end{align*}
  The two symmetric powers are compatible with local Langlands parameters at every place by \cite{GelbartJacquet1978-RelationBetweenAutomorphicRepresentationsGL2GL3}*{Theorem 9.3(2)--(3)} and \cite{Kim2003-FunctorialityExteriorSquareGL4SymmetricFourth}*{Corollary 5.1.7 and Theorem B}.

  In the finite-image cases, Proposition~\ref{prop:finite-image-local-compatibility} gives $\phi_{\sigma'_v} \simeq \rho_v$ at every place $v$.
  The restriction of $\Ad \circ \rho$ to $W$ is the sum of its eight nontrivial characters, each with multiplicity one, by the character formula for the Heisenberg representation.
  The groups $\Z/4\Z$ and $Q_8$ act freely on these characters.
  Thus, each orbit gives the induction of one such character from $W$ to $W \rtimes S$.

  These inductions can be taken along a tower of subgroups of index $2$.
  At each step, the conjugates are inequivalent, as we can see on restriction to $W$.
  Cyclic automorphic induction gives a cuspidal representation of degree $|S|$ for each orbit, with the prescribed parameters at every place \cite{ArthurClozel1989-SimpleAlgebrasBaseChangeAdvancedTheory}*{Chap. III, Corollary 6.5} and \cite{Henniart2012-InductionAutomorpheGlobale}*{Section 1.12, Theorem 5 and the remark in Section 3.7}.
  By Jacquet--Shalika's theorem \cite{JacquetShalika1981-EulerProductsII}*{Theorem 4.4}, their isobaric sum is $\Pi$.
\end{proof}

\section{Kret--Shin parameters}\label{sec:kret-shin-parameters}

Let $F$ be a non-archimedean local field of characteristic $0$.
We use the notation of Section~\ref{subsec:adjoint-embedding-triality}.

Let $\phi$ be a tempered $L$-parameter of $\SO_8$ whose packet has trivial central character.
The coarse $L$-packet of \cite{Xu2018-LPacketsQuasisplitGSp2nGO2n}*{Section 4} consists of the orbits $[\pi]_\iota$ of irreducible tempered representations for which all constituents of $\pi|_{\SO_8(F)}$ belong to the packet of $\phi$ up to $\O_8(F)$-conjugacy.
We call the subsets in the decomposition of this coarse $L$-packet in \cite{Xu2018-LPacketsQuasisplitGSp2nGO2n}*{Theorem 4.6(1) and Remark 4.7} Xu packets.
We say that $\pi$ belongs to a Xu packet $\Pi^X$ if $[\pi]_\iota \in \Pi^X$.
These packets differ by twists by $\omega \circ \mu_1$, where $\omega$ is a character of $F^\times$ with $\omega^2 = 1$.

\begin{lemma}
  For a discrete series representation $\pi$ of $\PGSO_8(F)$, there exists a parameter $\phi_\pi^{KS} \colon L_F \to \Spin_8(\C)$ such that $\Std \circ a \circ \phi_\pi^{KS}$ is the standard parameter of $a\pi$ for every $a \in S_3$.
  For the representations in each Xu packet, we may choose the parameters to be conjugate under $\Spin_8(\C)$ up to composition with $\iota^{\PGSO_8}$.
\end{lemma}

\begin{proof}
  By Shin's automorphic Plancherel density theorem \cite{Shin2012-AutomorphicPlancherelDensityTheorem}*{Theorem 5.8}, we globalize $\pi$ over a totally real field.
  We prescribe a Steinberg component at a second finite place, a supercuspidal component at a third, and cohomological discrete series with infinitesimal characters regular for all three $8$-dimensional representations at the infinite places.
  Let $r$ be the Galois representation of the globalization for a coefficient prime different from the residue characteristics of the prescribed finite places.
  It takes values in $\Spin_8$ since the scalar character is trivial \cite{KretShin2024-GaloisRepresentationsGeneralOrthogonalGroups}*{Theorem A(A2)}.

  By \cite{KretShin2024-GaloisRepresentationsGeneralOrthogonalGroups}*{Theorem A(A1), (A6)}, the Galois representation of the globalization conjugated by $a$ is conjugate to $a \circ r$.
  We take $\phi_\pi^{KS}$ to be the Frobenius-semisimplified Weil--Deligne parameter of $r$ at the place of $\pi$.
  The asserted identities follow from \cite{KretShin2024-GaloisRepresentationsGeneralOrthogonalGroups}*{Theorem 6.5(SO-i)}.

  By \cite{KretShin2024-GaloisRepresentationsGeneralOrthogonalGroups}*{Proposition 6.1}, the Steinberg component forces the degree partition of the global standard parameter to be $(8)$ or $(7,1)$.
  In both cases the component group is trivial, since the only sign changes of determinant $1$ are scalar.
  Thus, Xu's multiplicity formula \cite{Xu2025-GlobalLPacketsQuasisplitGSp2nGO2n}*{Theorem 4.1(1)(a), (2)} allows us to replace $[\pi]_\iota$ by any orbit in the same local Xu packet, keeping the local $\iota$-orbits fixed elsewhere, as in \cite{takanashi2026endoscopicdescriptionlocallanglands}*{proof of Proposition 28.4}.
  The supercuspidal component ensures that the resulting automorphic representation is cuspidal.

  Let $r'$ be its Galois representation.
  At almost every place the Frobenius classes of $r$ and $r'$ agree up to $\iota^{\PGSO_8}$.
  By the Chebotarev density theorem \cite{NeukirchSchmidtWingberg2008-CohomologyNumberFields}*{Theorem 9.1.3}, their standard representations are equivalent, as are the sums of their two half-spin representations.
  After lifting an orthogonal intertwiner to $\Pin_8$ and conjugating $r'$, we have $r' = \chi r$ for a character $\chi$ with values in $\ker\Std$.
  Thus, twisting both half-spin representations of $r$ by $\chi$ preserves their sum.

  The Steinberg component gives a regular unipotent element in the image of $r$ \cite{KretShin2024-GaloisRepresentationsGeneralOrthogonalGroups}*{Corollary 6.8 and proof of Theorem 12.5}.
  By \cite{KretShin2024-GaloisRepresentationsGeneralOrthogonalGroups}*{Lemma 5.6(iii) and (5.7)}, $\chi r$ is conjugate to $r$ or to $\iota^{\PGSO_8} \circ r$.
  Restriction to the place of $\pi$ gives the last assertion.
\end{proof}

\begin{definition}
  We call a parameter $\phi_\pi^{KS}$ as above a Kret--Shin parameter for the representation $\pi$.
\end{definition}

\section{Local standard parameters and triality}\label{sec:local-triality-classification}

Let $F$ be a non-archimedean local field of characteristic $0$ and let $\pi$ be a triality-invariant discrete series representation of $\PGSO_8(F)$.
Let $\phi = \phi_\pi^{KS}$ be a Kret--Shin parameter for $\pi$ and let $\phi' = \Std \circ \phi$ be the standard parameter of $\pi$.
From the assumption, we have
\begin{align*}
  \phi' = \Spin_{\varpi_1} \circ \phi \simeq \Spin_{\varpi_3} \circ \phi \simeq \Spin_{\varpi_4} \circ \phi.
\end{align*}
Furthermore, we can write
\begin{align*}
  \phi' = \oplus_{i = 1}^r \phi_i, \quad n_i = \dim \phi_i, \quad n_1 \leq \dots \leq n_r,
\end{align*}
where the $\phi_i$ are mutually inequivalent orthogonal irreducible representations of $L_F = W_F \times \SL_2(\C)$.
As in Section~\ref{sec:global-classification-parameter}, we classify the parameters $\phi'$ according to the partition $(n_1, \dots, n_r)$ of $8$.
If $n_1 \geq 2$, the identity in the proof of Lemma~\ref{lem:triality-global-cube} gives
\begin{align}\label{eq:local-triality-invariants}
  \wedge^3 \phi' \oplus \phi' \simeq \phi' \otimes \phi',
  \qquad
  \dim (\wedge^3 \phi')^{L_F} = \dim \End_{L_F}(\phi') = r.
\end{align}

\subsection{The case of $n_1 = 1$}

\begin{lemma}\label{lem:local-quadratic-self-twist}
  Let $\omega$ be a quadratic character of $F^{\times}$ such that for each element $w \in L_F$ with $\omega(w) = -1$, $\phi'(w)$ has an eigenvalue $-1$.
  Then, we have $\phi' = \phi' \otimes \omega$.
\end{lemma}

\begin{lemma}
  If the standard parameter $\phi'$ contains a character, then it contains the trivial character.
  In this case, there is, up to conjugacy, a unique $L$-parameter $\phi^{\rG_2}$ for the group $\rG_2(F)$ such that $\phi \simeq \iota_{\rG_2}^{\PGSO_8} \circ \phi^{\rG_2}$.
\end{lemma}

\begin{proof}
  The first assertion follows from Lemma~\ref{lem:local-quadratic-self-twist} as in the proof of Corollary~\ref{corollary:trivial-contained}.
  By triality, the trivial representation occurs once in each of $\Spin_{\varpi_i} \circ \phi$ for $i = 1, 3, 4$.
  In each representation the fixed line is orthogonal to the other irreducible summands, so the quadratic form is non-degenerate on this line.

  We choose a fixed vector of nonzero norm in the standard representation.
  Its stabilizer in $\Spin_8(\C)$ is $\Spin_7(\C)$.
  Either half-spin representation restricts to the spin representation of this subgroup, in which the stabilizer of a fixed vector of nonzero norm is $\rG_2(\C)$.
  This gives the factorization.
  The $7$-dimensional standard parameter of $\rG_2$ is determined by $\phi' = \mathbf{1} \oplus (\Std_{\rG_2} \circ \phi^{\rG_2})$, and determines $\phi^{\rG_2}$ up to conjugacy by \cite{takanashi2026endoscopicdescriptionlocallanglands}*{Lemma 2.4}.
\end{proof}

For $n_1 \geq 2$, we apply the arguments of Sections~\ref{sec:global-classification-parameter} and~\ref{sec:explicit-global-parameters} to representations of $L_F$.
By \eqref{eq:local-triality-invariants}, we can compare multiplicities of the trivial representation in place of orders of poles.
In Cases 1--5, we replace base change and automorphic induction by restriction and induction of Weil group representations, leaving the action of the Deligne $\SL_2(\C)$ unchanged.

\subsection{Case 1: The partition $(2, 2, 2, 2)$}

We write $\phi' = \phi_1 \oplus \phi_2 \oplus \phi_3 \oplus \phi_4$ with $n_i = 2$.

\begin{lemma}\label{lem:2-2-2-2-local}
  There exists a Galois extension $L/F$ with Galois group $\Gal(L/F) \cong \F_3^2 \rtimes \Z/2\Z$ and the four representations $\phi_i$ are obtained from the four pairs of nontrivial characters of $\F_3^2$.
  Furthermore, there exists a non-Galois cubic extension $M/F$ and a character $\chi$ of $M^{\times}$ such that $\phi' \simeq \Ad \circ I_M^F(\chi)$.
\end{lemma}

\subsection{Case 2: The partition $(2, 3, 3)$}

We write $\phi' = \phi_1 \oplus \phi_2 \oplus \phi_3$ with $n_1 = 2$ and $n_2 = n_3 = 3$.
We set $\omega = \det \phi_1$.

\begin{lemma}\label{lem:2-3-3-local}
  There exists an $S_3$-extension $L/F$ such that $\phi_1 = \rho_L$ and $\phi_3 = \phi_2 \otimes \omega$.
  Furthermore, we may assume that $\det \phi_2 = 1$ and $\phi' \simeq \Ad \circ \phi_2$.
  Then, there exist a cubic subextension $M/F$ of $L/F$ and a character $\chi$ of $M^\times$ such that $\phi_2 = I_M^F(\chi)$.
\end{lemma}

\subsection{Case 3: The partition $(2, 6)$}

We write $\phi' = \phi_1 \oplus \phi_2$ with $n_1 = 2$ and $n_2 = 6$.

\begin{lemma}\label{lem:2-6-local}
  There exists an $S_3$-extension $L/F$ with the quadratic subextension $E/F$ such that $\phi_1 = \rho_L$.
  There exists a character $\chi$ of $L^{\times}$ trivial on $E^{\times}$ such that $\phi_2 = I_L^F(\chi)$.
  For the induced representation $\rho = I_L^E(\chi)$ and the nontrivial element $s \in \Gal(E/F)$, we have $\rho^s = \rho^{\vee}$ and $\det \rho = 1$.
  For some cubic subextension $M/F$ of $L/F$, there is a character $\chi'$ of $M^{\times}$ such that $\phi' \simeq \Ad \circ I_M^F(\chi')$.
\end{lemma}

\subsection{Case 4: The partition $(3, 5)$}

We write $\phi' = \phi_1 \oplus \phi_2$ with $n_1 = 3$ and $n_2 = 5$.

\begin{lemma}\label{lem:3-5-local}
  There exists a non-dihedral discrete series representation $\tau$ of $\GL_2(F)$ whose local Langlands parameter $\phi_\tau$ satisfies
  \begin{align*}
    \phi_1 \simeq \Ad \circ \phi_\tau, \quad \phi_2 = \Sym^4 \phi_\tau \otimes (\det \phi_\tau)^{-2}.
  \end{align*}
  In particular, we have
  \begin{align*}
    \phi' \simeq \Ad \circ \rho \quad \text{for} \quad \rho = \Ad \circ \phi_\tau.
  \end{align*}
\end{lemma}

If the Deligne $\SL_2$ acts trivially, then $\phi_2$ factors through the finite projective image of $\phi_\tau$, which is solvable by \cite{Serre1979-LocalFields}*{Chap. IV, Section 2, Corollary 5}.
By \cite{Klein1875-BinaereFormen}*{Sections 1--2, pp.~186--188}, such a subgroup of $\PGL_2(\C)$ is cyclic, dihedral, or isomorphic to the alternating group $A_4$ or the symmetric group $S_4$.
None of these groups has an irreducible $5$-dimensional complex representation \cite{Serre1977-LinearRepresentationsFiniteGroups}*{Sections 5.1, 5.3, 5.7 and 5.8}.
Since $\phi_2$ is irreducible of dimension $5$, the parameter $\phi_\tau$ is a twist of the Steinberg parameter.

\subsection{Case 5: The partition $(4, 4)$}

We write $\phi' = \phi_1 \oplus \phi_2$ with $n_1 = n_2 = 4$.

\begin{lemma}\label{lem:4-4-local}
  There exists a character $\chi$ of order $4$ of $F^{\times}$ such that
  \begin{align*}
    \wedge^2 \phi_1 = \phi_2 \oplus \chi \oplus \chi^{-1}, \quad \phi_1 = \phi_1 \otimes \chi, \quad \det \phi_1 = \chi^2.
  \end{align*}
  Moreover, $\phi_1$ is a summand of $\wedge^2 \phi_2$.
  There exists a Galois extension $K/F$ with $\Gal(K/F) \cong \F_3^2 \rtimes \Z/4\Z$ and a projective Heisenberg--Weil representation $\rho$ of $\Gal(K/F)$ of dimension $3$ such that $\phi' \simeq \Ad \circ \rho$.
\end{lemma}

\subsection{Case 6: The partition $(8)$}

We prove a local analogue of Conjecture~\ref{conj:GL8-SL3-descent}.

\begin{lemma}\label{lem:8-local}
  There exists an irreducible $3$-dimensional $L$-parameter $\rho = \phi^{\GL_3}$ such that $\phi' \simeq \Ad \circ \rho$.
\end{lemma}

\begin{proof}
  Let $(V, B)$ be the orthogonal space of $\phi'$.
  By \eqref{eq:local-triality-invariants}, we can take a nonzero $L_F$-invariant $3$-form $T$ on $V$.
  We define $[x, y]$ by $B([x, y], z) = T(x, y, z)$.
  As representations of $\Spin_8(\C)$, we have
  \begin{align*}
    \wedge^4 \Std \oplus \mathbf{1}^{\oplus 2} \simeq \Sym^2 \Spin_{\varpi_3} \oplus \Sym^2 \Spin_{\varpi_4}.
  \end{align*}
  By triality and Schur's lemma, $(\wedge^4 V)^{L_F} = 0$.
  The cyclic sum of $B([x, y], [z, w])$ in $x, y, z$ is an $L_F$-invariant $4$-form and hence vanishes.
  Since $B([x, y], [z, w]) = B([[x, y], z], w)$, this gives the Jacobi identity.

  The group $L_F$ acts by automorphisms of the Lie algebra $V$.
  By irreducibility, $[V, V] = V$ and the solvable radical is zero.
  If the rank is $\ell$, the $8 - \ell$ roots occur in opposite pairs and span a space of dimension $\ell$.
  Thus, $\ell = 2$ and the root system is of type $A_2$, so $V \simeq \sl_3$ \cite{OnishchikVinberg1990-LieGroupsAlgebraicGroups}*{Chap. 4, Section 3, Theorem 1}.

  The outer automorphism $X \mapsto -X^t$ has determinant $-1$ on $\sl_3$ since its $(-1)$-eigenspace is the $5$-dimensional space of symmetric matrices of trace zero.
  Since $\det\phi' = 1$, the image of $\phi'$ consists of inner automorphisms \cite{OnishchikVinberg1990-LieGroupsAlgebraicGroups}*{Chap. 4, Section 4, Theorem 1}.
  The resulting parameter in $\PGL_3(\C)$ lifts to a $3$-dimensional parameter $\rho$ by \cite{Labesse1985-CohomologieLGroupes}*{Th\'eor\`eme 8.1}.
  Then, $\phi' \simeq \Ad \circ \rho$, and $\rho$ is irreducible since $\phi'$ is irreducible.
\end{proof}

Let $\rho$ be as in Lemma~\ref{lem:8-local} and let $P$ be its projective image in $\PGL_3(\C)$.
If the Deligne $\SL_2$ acts nontrivially, then $\rho$ restricts to $\Sym^2(\C^2)$ on this group by irreducibility.
Thus, $\phi' \simeq \Sym^2(\C^2) \oplus \Sym^4(\C^2)$, contrary to the irreducibility of $\phi'$.
Hence, $\rho$ factors through $W_F$.

Let $I_F$ be the inertia subgroup of $W_F$ and let $w$ be a Frobenius element.
Since $\rho(I_F)$ is finite, some power of $\rho(w)$ centralizes $\rho(I_F)$.
As $I_F$ and $w$ generate $W_F$, this power is scalar by irreducibility.
Thus, $P$ is a finite quotient of $\Gal(\overline{F}/F)$ and is solvable by \cite{Serre1979-LocalFields}*{Chap. IV, Section 2, Corollary 5}.

\begin{lemma}\label{lem:projective-image-adjoint}
  With the notation of Case 5 in Section~\ref{sec:explicit-global-parameters}, we have $P = W \rtimes S$ up to conjugacy, where $W = \F_3^2$ and $S = Q_8$ or $\SL_2(\F_3)$.
  Every nontrivial normal subgroup of $P$ contains $W$.
\end{lemma}

\begin{proof}
  We take a minimal nontrivial normal subgroup $N$ of $P$.
  Since $P$ is solvable, $N$ is an elementary abelian $\ell$-group for some prime $\ell$.
  For each element of $N$, we choose a lift to $\SL_3(\C)$.
  The commutators of these lifts define a $P$-invariant alternating form on $N$ with values in $\mu_3$.

  The span of these lifts contains the scalars and is stable under $P$.
  Since $\phi' \simeq \Ad \circ \rho$ is irreducible and $N$ is nontrivial, the lifts span $\operatorname{End}(\C^3)$.
  Thus, any lift of an element of the radical is scalar, so the form is non-degenerate and $\ell = 3$.
  Under conjugation by $N$, lifts of distinct elements of $N$ have distinct characters.
  Hence, they form a basis of $\operatorname{End}(\C^3)$ and $|N| = 9$.

  We put $W = N$.
  Each lift of a nonidentity element of $W$ is conjugate to its multiples by $\mu_3$ and has determinant $1$, so it has order $3$.
  Thus, the inverse image of $W$ in $\SL_3(\C)$ is the Heisenberg group $H(W)$.

  Each lift of an element centralizing $W$ is an eigenvector for conjugation by $W$, hence a scalar multiple of one of the chosen lifts.
  Thus, the centralizer of $W$ in $\PGL_3(\C)$ is $W$.
  Any normal subgroup of $P$ meeting $W$ trivially centralizes $W$, so the last assertion follows by minimality of $W$.

  The normalizer of $W$ preserves the alternating form, and the Weil representation identifies this normalizer with $W \rtimes \Sp(W)$ \cite{Gan2026-TrialityAdjointLiftingGL3}*{Sections 11.1--11.2}.
  We write $P = W \rtimes S$ with $S \subset \Sp(W) = \SL_2(\F_3)$.
  By irreducibility of $\phi'$, the group $S$ acts transitively on the eight nontrivial characters of $W$.
  Thus, $8$ divides $|S|$, so $S = Q_8$ or $\SL_2(\F_3)$.
  The corresponding groups $P$ are the projective images of Jordan's groups of orders $216$ and $648$, respectively \cite{Jordan1878-EquationsDifferentielles}*{nos.~201--202, pp.~208--209}.
\end{proof}

\begin{lemma}\label{lem:local-projective-image-adjoint}
  The residue characteristic of $F$ is $3$ and the projective image of $\rho$ is $W \rtimes Q_8$.
\end{lemma}

\begin{proof}
  By Lemma~\ref{lem:projective-image-adjoint}, the group $P$ has no nontrivial cyclic normal subgroup.
  If the wild inertia subgroup had trivial image in $P$, the image of $I_F$ would be cyclic and hence trivial.
  Then, $P$ would be generated by the image of $w$, a contradiction.
  Thus, the image of the wild inertia subgroup is a nontrivial normal $p$-subgroup of $P$, where $p$ is the residue characteristic of $F$ \cite{Serre1979-LocalFields}*{Chap. IV, Section 2, Corollaries 1 and 3, pp.~67--68}.
  It contains $W$ by Lemma~\ref{lem:projective-image-adjoint}, so $p = 3$.
  Neither candidate for $S$ has a nontrivial normal $3$-subgroup, so the image of the wild inertia subgroup is $W$.

  Let $I$ be the image of $I_F$ in $S = P/W$.
  Then, $I$ is cyclic and $S/I$ is generated by the image of $w$.
  Thus, the commutator subgroup of $S$ is contained in $I$ and is cyclic.
  In $\SL_2(\F_3) = Q_8 \rtimes \Z/3\Z$, a generator of $\Z/3\Z$ permutes the three subgroups of order $4$ of $Q_8$ cyclically, so the commutator subgroup is $Q_8$.
  Hence, $S = Q_8$.
\end{proof}

\section{Local Xu packets containing a triality-invariant representation}\label{sec:Xu-packets-triality-stable}

For a discrete series Xu packet $\Pi^X$, let $P$ be the set of isomorphism classes of representations $\pi$ such that $[\pi]_\iota \in \Pi^X$.
In Cases 2 and 4, each $\iota$-orbit in $P$ has size $1$, and in the other cases each has size $2$.

\begin{proposition}\label{prop:packet-triality-stable}
  If the set $P$ contains a triality-invariant representation, then we have $\theta P = P$.
\end{proposition}

\begin{proof}
  Let $\pi \in P$ be a triality-invariant representation.
  By Section~\ref{sec:kret-shin-parameters}, the orbit $[\pi']_\iota$ of each $\pi' \in P \cup \theta P \cup \theta^2 P$ belongs to the coarse $L$-packet for $\Std \circ \phi_\pi^{KS}$.
  We put
  \begin{align*}
    S_P = \sum_{\pi \in P} \tr \pi, \qquad
    S = \frac{1}{3}(S_P + \theta S_P + \theta^2 S_P).
  \end{align*}
  By \cite{Xu2018-LPacketsQuasisplitGSp2nGO2n}*{Corollary 4.2 and Theorem 4.6(2)}, $S_P$ is a multiple of Xu's stable character.
  Since $S$ is $\iota$-invariant and the $\iota$-orbits in $P$ have the same size, \cite{Xu2018-LPacketsQuasisplitGSp2nGO2n}*{Corollary 4.8} shows that the coefficients of the characters $\tr \pi'$ in $S$ are constant for $\pi' \in P$.
  The coefficient of $\tr \pi$ is $1$, so every member of $P$ belongs to $\theta P$.
  Since $P$ and $\theta P$ have the same size, we obtain $\theta P = P$.
\end{proof}

\begin{lemma}\label{lem:generic-triality-stable}
  Assume that the set $P$ contains a triality-invariant representation $\pi$.
  Then, every generic representation in $P$ is triality-invariant.
  In Case $1$, either the triality automorphism fixes all representations in $P$ or the non-generic representations in $P$ form a single orbit under $S_3 = \Out(\PGSO_8)(F)$.
\end{lemma}

\begin{proof}
  By Proposition \ref{prop:packet-triality-stable}, we have $\theta P = P$.
  By \cite{Varma2017-DescentGenericPacketConjecture}*{Corollary 6.16}, the tempered packet for $\Std \circ \phi_{\pi}^{KS}$ has one generic orbit under $\O_8(F)$ for a fixed Whittaker datum.
  This and \cite{Xu2018-LPacketsQuasisplitGSp2nGO2n}*{Proposition 4.4 and Theorem 4.6} imply that the generic representations in each Xu packet form a single orbit under $\iota^{\PGSO_8}$.
  Since triality fixes the representative of $\fw_G$ in Section~\ref{subsec:whittaker-data}, it preserves this orbit.
  Since it has at most two elements and $\theta$ has order $3$, triality fixes each of its members.

  In Case 1, there are six non-generic representations in $P$, in three $\iota$-orbits of size $2$.
  The number fixed by $\theta$ is divisible by $3$ and is even since $\iota$ preserves the set of fixed points.
  Thus, either all six are fixed or they form two $\theta$-orbits of size $3$.
  In the latter case $\iota$ interchanges the two orbits, so they form one $S_3$-orbit.
\end{proof}

We study Case $1$ in more detail.
For the extension $L/F$ of Lemma \ref{lem:2-2-2-2-local}, let $W$ be the normal subgroup $\F_3^2$ of $\Gal(L/F)$.
We write $E = L^W$ and $\omega = \omega_{E/F}$.
The four summands of $\phi'$ are obtained from the four pairs of nontrivial cubic characters $\chi_i$ of $W$, namely $\phi_i = I_E^F(\chi_i)$.

\begin{proposition}\label{prop:case1-nongeneric-triality-non-stable}
  In Case $1$, suppose that the set $P$ contains a triality-invariant representation $\pi$.
  Then, the six non-generic representations in $P$ are not triality-invariant.
  They form a single orbit under the action of $S_3 = \Out(\PGSO_8)(F)$.
\end{proposition}

\begin{proof}
  By Lemma \ref{lem:generic-triality-stable}, it suffices to find a linear combination of characters of members of $P$ which is not fixed by $\theta$.
  We take $s$ to act by $-1$ on the summand $\phi_1 \otimes \phi_2$ and by $1$ on $\phi_3 \otimes \phi_4$.
  This gives an elliptic endoscopic group $H = (\SO_4 \times \SO_4)/\mu_2$ of $\PGSO_8$.
  Since $\det(\phi_1 \otimes \phi_2) = 1$, the class $x$ of $s$ lies in the component group of the lifted parameter $\phi$.
  By \cite{Xu2018-LPacketsQuasisplitGSp2nGO2n}*{Theorem 4.6 and (4.4)}, the transfer of the corresponding stable character of $H$, evaluated on $\frac{1}{2}(f + f^{\iota})$, is
  \begin{align*}
    I^{\PGSO_8}_{\phi,s}(f) = \frac{1}{2} \sum_{[\pi]_{\iota} \in \Pi^X} \langle x, \pi\rangle (\tr \pi + \tr(\iota\pi))(f).
  \end{align*}
  Here, we apply the local Langlands correspondence for the group $\SO_4$ in \cite{takanashi2026endoscopicdescriptionlocallanglands}*{Theorem A.7 and Remark A.11}.

  By \cite{ChenevierGan2025-TrialityFunctoriality}*{Lemma 6.10}, triality gives the other two pairings
  \begin{align*}
    \phi_1 \otimes \phi_3, \phi_2 \otimes \phi_4
    \quad \text{and} \quad
    \phi_1 \otimes \phi_4, \phi_2 \otimes \phi_3.
  \end{align*}
  On restriction to the subgroup $W$, the weights of $\phi_i \otimes \phi_j$ are the two inverse pairs other than those of $\phi_i$ and $\phi_j$.
  Thus, the three unordered pairs of $4$-dimensional summands are distinct.
  Both $\iota$ and the automorphisms of the endoscopic datum preserve the original pairing.
  Since cuspidal transfer is onto the invariant subspace of $\mathcal{SI}_{\cusp}(H)$ by \cite{MoeglinWaldspurger2016-StabilisationFormuleTracesTordue1}*{I.4.11, Proposition (i)}, we obtain $\theta I^{\PGSO_8}_{\phi,s} \neq I^{\PGSO_8}_{\phi,s}$.
\end{proof}

\begin{proposition}\label{proposition:triality-stable-generic}
  In Cases 1--6, suppose that $P$ contains a triality-invariant representation.
  Then, the triality-invariant representations in $P$ form a single $\iota$-orbit and are generic.
\end{proposition}

\begin{proof}
  In Case 1, the assertion follows from Lemma~\ref{lem:generic-triality-stable} and Proposition~\ref{prop:case1-nongeneric-triality-non-stable}.
  In Cases 2--6, we show that $P$ consists of a single $\iota$-orbit.
  For a triality-invariant representation $\pi \in P$, we put $\phi' = \Std \circ \phi_\pi^{KS}$.
  By \cite{Xu2018-LPacketsQuasisplitGSp2nGO2n}*{Proposition 4.4, Theorem 4.6(1) and Lemma 6.6}, the number of $\iota$-orbits in $P$ is the order of the kernel of Xu's homomorphism $\alpha$.
  We identify the component group with the sign changes of determinant $1$ on the summands of $\phi'$ modulo scalars.
  Then, $\alpha$ assigns to each class the product of the determinants of the summands with sign $-1$, composed with the similitude character.
  In Cases 4 and 6, every sign change of determinant $1$ is scalar.
  In Cases 2, 3 and 5, the only nontrivial class is represented by the change of sign on $\phi_1$ alone.
  Since $\det \phi_1 \neq 1$, this class does not contribute.
  The assertion now follows from Lemma~\ref{lem:generic-triality-stable}.
\end{proof}

\begin{lemma}\label{lem:triality-similitude-twist}
  Let $F$ be any local field of characteristic $0$ and let $\pi$ be an irreducible representation of $\PGSO_8(F)$.
  Among the twists $\pi \otimes (\omega \circ \mu_1)$ with $\omega$ a character of $F^\times$ of order dividing $2$, there is at most one triality-invariant isomorphism class.
\end{lemma}

\begin{proof}
  We may assume that $\pi$ is triality-invariant.
  If $\pi \otimes (\omega \circ \mu_1)$ is also triality-invariant, then
  \begin{align*}
    \pi \otimes (\omega \circ \mu_1) \simeq \pi \otimes (\omega \circ \mu_3).
  \end{align*}
  Since $\mu_1 \mu_3 = \mu_4$, we have $\pi \simeq \pi \otimes (\omega \circ \mu_4)$.
  Applying triality, we obtain $\pi \simeq \pi \otimes (\omega \circ \mu_1)$.
\end{proof}

\section{Normalization of transfer factors}\label{sec:normalization-transfer-factor}

Let $F$ be a local field of characteristic $0$ and let $\psi_F$ be a nontrivial unitary additive character of $F$.
We take $G = \PGSO_8$ and the triality automorphism $\theta$ over $F$.
Let $\fe = (H, s, {}^L H, \xi_{{}^L H})$ be the twisted endoscopic datum with $H = \rG_2$ or $H = \SL_3$.
We take the Whittaker datum $\fw_G$ of Section~\ref{subsec:whittaker-data} and put $a = \theta$ and $b = a^{-1}$.

We use Kaletha's action on the dual group.
On the dual maximal torus we have
\begin{align*}
  a \widehat{t} (\lambda) = \widehat{t} (a_*^{-1} \lambda), \quad \lambda \in X_*(T_G).
\end{align*}
We denote by $\widehat{\theta}_{KS}$ the automorphism of $\widehat{G}$ preserving the pinning that corresponds to $\theta$ in the convention of Kottwitz--Shelstad.
Then, $a$ acts on $\widehat{G}$ by $\widehat{\theta}_{KS}^{-1}$, see \cite{Kaletha2026-LocalLanglandsDisconnectedGroups}*{Section 4.5}.
Thus, our endoscopic element $s \widehat{\theta}_{KS}$ is represented by $s \rtimes b$ with the same $s$.
Let $\widehat{\theta}$ denote $\widehat{\theta}_{KS}$.

We use the trivial $z$-pair $\fz_G$.
On corresponding strongly regular pairs $(\gamma, \delta) \in H(F) \times G(F)\theta$, we set
\begin{align*}
  \Delta_{\mathrm{Kal}, \widetilde{G}, \fe}(\gamma, \delta)
  &= \Delta_{\mathrm{KS}}[\fw_G, \fe, \fz_G](\gamma, \delta) \\
  &= \epsilon_L(V_G, \psi_F) (\Delta_I^{\mathrm{new}})^{-1} \Delta_{II} (\Delta_{III}^{\mathrm{new}})^{-1} \Delta_{IV},
\end{align*}
as in \cite{Kaletha2026-LocalLanglandsDisconnectedGroups}*{Equation (4.9.2)}.
Here, we have $V_G = 0$ as a virtual representation of $W_F$ and $\epsilon_L(V_G, \psi_F) = 1$.

\section{Archimedean spectral transfer}

Let $G$ be split $\PGSO_8$ over an archimedean local field $F$ and let $\theta$ be an $F$-automorphism of $G$ preserving the pinning.
By \cite{takanashi2026endoscopicdescriptionlocallanglands}*{Section 6}, for any $\Out(\PGSO_8)(F)$-stable standard Langlands datum $(P = MN, \sigma)$, we have the canonical extension of $I_{P}(\sigma)$ to $G(F) \rtimes \langle \theta \rangle$.
This follows from $\End_{G}(I_{P}(\sigma)) \cong \mathbb{C}$.

\subsection{Spectral transfer over the real field}\label{sec:transfer-real-field}

We classified the elliptic triplets for the twisted space $\PGSO_8(\R) \rtimes \theta$ and the corresponding standard parameters in \cite{takanashi2026endoscopicdescriptionlocallanglands}*{Sections 5 and 10}.
Let $\tau = (M, \sigma, \widetilde{r})$ be an elliptic triplet for the twisted space $\PGSO_8(\R) \rtimes \theta$ in the sense of \cite{MoeglinWaldspurger2018-FormuleTracesLocaleTordue}*{Sections 2.9 and 2.11}.

If $M = G$, then $\sigma$ is a triality-invariant discrete series representation of $G(\R)$.
By considering the Langlands parameter $\phi$ of $\sigma$ with dominant infinitesimal character, it is easy to see that the parameter $\phi$ factors through $\rG_2(\C) = \Spin_8(\C)^{\theta}$.
Conversely, if $\phi$ is a discrete series parameter of $\PGSO_8(\R)$ which factors through $\rG_2(\C)$, then the corresponding discrete series representation of $\PGSO_8(\R)$ is triality-invariant by \cite{takanashi2026endoscopicdescriptionlocallanglands}*{Lemmas 5.1 and 5.2}.
In this case, the endoscopic character identity for the twisted space $\PGSO_8(\R) \rtimes \theta$ and $H = \rG_2$ follows from \cite{KalethaMezo2026-RefinedLocalLanglandsConjectureDiscreteLParameters}*{Theorem 6.1.1}.

If $M$ is a proper Levi subgroup of $G$, then $\sigma$ is a $\theta$-invariant discrete series representation of $M(\R)$ and $\widetilde{r}$ is represented by $w_0^G w_0^M \rtimes \theta$.
See \cite{takanashi2026endoscopicdescriptionlocallanglands}*{Lemmas 10.16, 10.17} for explicit descriptions.
The endoscopic character identities for the twisted space $\PGSO_8(\R) \rtimes \theta$ and $H = \rG_2$ or $H = \SL_3$ follow from the compatibility of transfer and parabolic induction, see \cite{GanShinTakanashi2026-TwistedEndoscopyForTriality}*{Lemma 1.8} and \cite{takanashi2026endoscopicdescriptionlocallanglands}*{Lemma 12.1}.

In both cases, the character of the canonical extension to $\PGSO_8(\R) \rtimes \langle \theta \rangle$ is invariant under $\Out(\PGSO_8)(\R)$.
For generic representations, this extension coincides with the Whittaker extension, see \cite{takanashi2026endoscopicdescriptionlocallanglands}*{Corollary 6.5}.
The same compatibility with parabolic induction gives the character identities for triality-invariant standard modules.

\subsection{Spectral transfer over the complex field}\label{sec:transfer-complex-field}

Let $F = \C$.
Every complex $L$-parameter factors through a maximal torus of the dual group.
For either endoscopic group $H$, we have an isomorphism $T_H \cong (T_G)_{\theta}$ which is induced from the embedding of dual maximal tori $\widehat{T_H} \hookrightarrow \widehat{T_G}$.
This gives the endoscopic character identity for the twisted space $\PGSO_8(\C) \rtimes \theta$ and $H = \rG_2$ or $H = \SL_3$.

\section{Elliptic spectral transfer from \texorpdfstring{$p$}{p}-adic \texorpdfstring{$\SL_3$}{SL3}}\label{sec:elliptic-transfer-sl3}

Let $F$ be a non-archimedean local field of characteristic $0$.
Let $\widetilde{G} = \PGSO_8 \rtimes \theta$.
We call a discrete $L$-parameter $\phi^{\SL_3}$ of $\SL_3(F)$ stable if it does not factor through the $L$-embedding of a proper elliptic endoscopic group of $\SL_3$.
We note that the proper elliptic endoscopic groups of $\SL_3$ are the tori $\Ker(\mathrm{Nm}_{E/F} \colon \Res_{E/F} \GL_1 \to \GL_1)$ as $E$ ranges over the cyclic cubic extensions of $F$ \cite{LanglandsShelstad1989-OrbitalIntegralsSL3II}*{Corollary 3.2, p.~485}.

\begin{lemma}\label{lemma:SL3-span-stable-elliptic-without-trivial}
  Let $\phi^{\SL_3}$ be a discrete $L$-parameter of $\SL_3(F)$ and let $I^{\widetilde{G}}_{\phi^{\SL_3}}$ be the transfer of its stable packet character $S^{\SL_3}_{\phi^{\SL_3}}$ to $\widetilde{G}(F)$.
  Let $\tau = (M, \sigma, \widetilde{r})$ be an elliptic triplet for $\widetilde{G}(F)$ in the sense of \cite{MoeglinWaldspurger2018-FormuleTracesLocaleTordue}*{Sections 2.9 and 2.11}.
  We write $I^{\widetilde{G}}_\tau$ for its intertwining character and $\Phi_\tau = \Std \circ \iota_M^{\PGSO_8} \circ \phi^M_\sigma$ for its standard parameter, where $\iota_M^{\PGSO_8}$ is the $L$-embedding of the Levi subgroup $M$, see \cite{takanashi2026endoscopicdescriptionlocallanglands}*{Section 10}.

  If $\Phi_\tau$ contains the trivial representation of $L_F$, then $I^{\widetilde{G}}_\tau$ is orthogonal to $I^{\widetilde{G}}_{\phi^{\SL_3}}$ for the elliptic inner product.
  Conversely, any elliptic tempered virtual character on $\widetilde{G}(F)$ orthogonal to all such $I^{\widetilde{G}}_\tau$ is the transfer of a virtual stable discrete series character of $\SL_3(F)$.
\end{lemma}

\begin{proof}
  By \cite{MoeglinWaldspurger2016-StabilisationFormuleTracesTordue2}*{XI.4, Th\'eor\`eme and XI.4.4}, the transfers of stable elliptic characters of $\SL_3(F)$ are orthogonal to those of $\rG_2(F)$ and $\SO_4(F)$.
  Moreover, the former span the orthogonal complement of the latter in the space of elliptic tempered virtual characters of $\widetilde{G}(F)$.
  By \cite{takanashi2026endoscopicdescriptionlocallanglands}*{Theorems 5.5 and 0.1(2)}, the transfers from $\rG_2(F)$ and $\SO_4(F)$ span the same space as the characters $I^{\widetilde{G}}_\tau$ for which $\mathbf{1} \subset \Phi_\tau$.
  This proves the lemma.
\end{proof}

\section{Stable virtual characters on \texorpdfstring{$\rG_2$}{G2} and \texorpdfstring{$\SL_3$}{SL3}}\label{sec:stable-characters}

\subsection{The Paley--Wiener theorem for general connected reductive groups}

Let $G$ be a connected reductive group over a local field $F$ of characteristic $0$.
We fix Haar measures and a maximal compact subgroup $K$ in good position with respect to a minimal Levi subgroup, special when $F$ is non-archimedean.
Let $\cI(G(F))$ be the quotient of $C_c^\infty(G(F))$ by the common kernel of the regular semisimple orbital integrals, using $K$-finite functions on both sides at infinity.
We write $\cI_{\mathrm{cusp}}(G(F))$ for the subspace whose orbital integrals vanish on nonelliptic regular semisimple elements.

Let $\cL_G$ represent the $G(F)$-conjugacy classes of Levi subgroups, using $K \cap M(F)$ for a standard representative $M$.
We put $W(G, M) = N_{G(F)}(M)/M(F)$.
By the invariant Paley--Wiener theorem \cite{MoeglinWaldspurger2018-FormuleTracesLocaleTordue}*{Ch. 1, Sections 6.2 and 7.1},
\begin{align*}
  \cI(G(F)) \simeq
  \bigoplus_{M \in \cL_G}\cI_{\mathrm{cusp}}(M(F))^{W(G, M)}.
\end{align*}
For an elliptic tempered virtual character $D$ of $M(F)$, the $M$-coordinate $f_M^{\mathrm{ell}}$ satisfies $D(f_M^{\mathrm{ell}}) = (I_P^G D)(f)$, where $I_P^G$ is normalized induction from a parabolic subgroup $P = MN$ with Levi component $M$.
We also write $I_M^G D$ for this induced character, which is independent of the choice of $P$.

For a finite sum $D$ of irreducible tempered characters of a reductive group $G(F)$, we write its elliptic decomposition as
\begin{align*}
  D = \sum_{M \in \cL_G} I_M^G(D_M).
\end{align*}
Here $D_M$ is the unique $W(G, M)$-invariant elliptic tempered distribution on $M(F)$ given by the dual decomposition.
If the distribution $D$ is stable, then each distribution $D_M$ is stable by \cite{MoeglinWaldspurger2016-StabilisationFormuleTracesTordue2}*{XI.3.1, Corollaire}.

\subsection{The case of $\rG_2$ and $\SL_3$}\label{sec:generic-G2-SL3}

Suppose that the group $G$ is $\rG_2$ or $\SL_3$.
On a proper Levi subgroup, which is a torus or $\GL_2$, the elliptic tempered characters are the discrete-series characters modulo the split center, and their normalized inductions give the stable characters of the tempered packets.
On the group $G(F)$, the stable elliptic tempered characters have basis $S^G_\varphi$, indexed by the discrete parameters $\varphi$.
For the group $\rG_2$, the stable character of the $L$-packet $\Pi_\varphi$ of a discrete parameter $\varphi$ is $S^{\rG_2}_\varphi = \sum_{\sigma \in \Pi_\varphi} \dim(\rho_\sigma) \tr \sigma$, where $\rho_\sigma$ is the representation of the component group attached to $\sigma$ \cite{takanashi2026endoscopicdescriptionlocallanglands}*{Corollary 15.2 and Theorem 31.1(1)}.
For the group $\SL_3(F)$, see \cite{HiragaSaito2012-OnLpacketsInnerFormsSLn}*{Chap. 12, p.~65}, and for real groups, see \cite{Shelstad2008-TemperedEndoscopyRealGroupsIII}*{Sections 9--10}.

For a tempered $L$-parameter $\psi$ of the group $G$, let $S^G_\psi$ be the stable character of its $L$-packet.
For a non-tempered $L$-parameter $\psi$, let $P = MN$ be the standard parabolic subgroup in its Langlands datum.
Up to conjugacy, $\psi$ is the image in the $L$-group of $G$ of a tempered parameter $\varphi_M$ twisted by the parameter of a real unramified character $\chi_\nu$ of $M(F)$, with $\nu$ in the open positive chamber for the parabolic subgroup $P$.
In this paper, we put
\begin{align}\label{eq:stable-standard-character}
  S^G_\psi = I_P^G\bigl(S^M_{\varphi_M} \otimes \chi_\nu\bigr).
\end{align}
Since the Levi subgroup $M$ is a torus or $\GL_2$, the packet of $\varphi_M$ is a singleton and \eqref{eq:stable-standard-character} is the character of the full standard module.
The Langlands classification and the tempered decomposition above show that the characters $S^G_\psi$ form a basis of the space of the stable virtual characters.

\begin{lemma}\label{lem:irreducibility-standard-module}
  Let $G$ be a split connected reductive group over $F$ with a fixed Whittaker datum.
  Let $P = MN$ be a standard parabolic subgroup, $T \subset M$ the fixed split maximal torus, and $\sigma$ an irreducible tempered representation of $M(F)$ which is generic for the induced datum.
  If $\nu \in \mathfrak a_M^*$ satisfies
  \begin{align*}
    0 < \langle\nu, \alpha^\vee\rangle < 1
    \qquad\text{for every root $\alpha$ of $T$ in $\Lie N$,}
  \end{align*}
  then the parabolic induction $I_P^G(\sigma \otimes \chi_\nu)$ is irreducible and generic.
\end{lemma}

\begin{proof}
  For each root $\alpha$ of $T$ in $\Lie N$, we put $u = \langle\nu, \alpha^\vee\rangle$.
  The tempered $L$-factors at the points $u$ and $1 - u$ in the product for the local coefficient are finite and nonzero, by temperedness of the Artin parameters at archimedean places and by \cite{HeiermannOpdam2013-TemperedLfunctionsConjecture}*{Theorem 1.1} at finite places.
  Thus, by the standard module conjecture, the Langlands quotient is generic if and only if the standard module is irreducible \cite{CasselmanShahidi1998-StandardModules}*{p. 583}, \cite{HeiermannOpdam2013-TemperedLfunctionsConjecture}*{Corollary 1.2}.
  The local coefficient criterion of \cite{CasselmanShahidi1998-StandardModules}*{Propositions 5.3--5.4} now gives the assertion.
\end{proof}

\section{Descent of transfer factors for triality}\label{sec:descent-transfer-factor-triality}

Let $F$ be a non-archimedean local field of characteristic $0$.
We use the notation and the normalization of transfer factors in Section~\ref{sec:normalization-transfer-factor}.
Let $T = T_G$ be the maximal torus in the pinning of $G = \PGSO_8$.
We put $J = G^\theta = \rG_2$ and $T_\theta = T / (1 - \theta) T$.

By \cite{Varma2017-DescentGenericPacketConjecture}*{Section 3.3.1}, the descent of $\fe$ at $1 \rtimes \theta$ gives the endoscopic datum $\overline{\fe} = (\overline{H}, \overline{s}, \overline{\cH}, \xi_{\overline{\cH}})$ for the group $J$.
Here $\overline{s}$ is the image of $s$ under the map $\widehat{T} \to \widehat{T^\theta}$ dual to $T^\theta \hookrightarrow T$.
If $H = \rG_2$, we take $s = 1$, so that $\overline{H} = J$.

Suppose that $H = \SL_3$.
Let $\alpha_2$ be the central root in the Dynkin diagram of $G$ and let $\alpha$ and $\beta$ be the short and long simple roots of $J$, respectively.
We take $s = \alpha_2(\omega)$ for a primitive cubic root of unity $\omega$, where we regard $\alpha_2$ as a cocharacter of $\widehat{T}$.
Then, $\alpha^\vee(\overline{s}) = 1$ and $\beta^\vee(\overline{s}) = \omega^2$, so that $\overline{H} = \PGL_3$.

In both cases, the quotient map $T \to T_\theta$ restricts to an isogeny $j \colon T_{\overline{H}} = T_J = T^\theta \to T_H = T_\theta$.
For a regular semisimple element $Y \in \Lie(H)_F$, let $\overline{Y} \in \Lie(\overline{H})_F$ represent the stable conjugacy class corresponding to that of $Y$ under $(dj)^{-1}$ \cite{Waldspurger2008-EndoscopieTordueNEstPasSi}*{Sections 1.8 and 3.6}.
If $H = \SL_3$, the natural quotient $p \colon H \to \overline{H}$ satisfies $p_* = 3 j_*^{-1}$ on rational cocharacters.
Thus, we may take $\overline{Y} = \frac{1}{3} dp(Y)$ in this case.

\begin{lemma}\label{lem:transfer-factor-descent-normalize}
  Let $H = \SL_3$ or $\rG_2$ and let $X \in \Lie(J)_F$ and $Y \in \Lie(H)_F$ be sufficiently small strongly regular elements such that $\exp Y$ and $(\exp X) \theta$ match.
  Then, we have
  \begin{align*}
    \Delta_{\mathrm{Kal}, \widetilde{G}, \fe}(\exp Y, (\exp X) \theta)
    = \Delta_{\mathrm{Kal}, J, \overline{\fe}, \Lie}(\overline{Y}, X).
  \end{align*}
  If $H = \rG_2$, the Lie algebra transfer factor on the right hand side is $1$.
\end{lemma}

\begin{proof}
  By \cite{Varma2017-DescentGenericPacketConjecture}*{Lemma 3.20(b)}, the elements $\overline{Y}$ and $X$ match.
  By the descent of relative transfer factors \cite{Waldspurger2008-EndoscopieTordueNEstPasSi}*{Section 3.9, Th\'eor\`eme}, it suffices to compare the two sides for one matching pair.
  We take $X \in \Lie(T^\theta)_F$, $Y = dj(X)$ and $\overline{Y} = X$.
  We take trivial $\chi$-data on these split tori, so that only the factors $\Delta_{IV}$ contribute.

  By \cite{Varma2017-DescentGenericPacketConjecture}*{Notation 2.1(b), Lemma 3.7(c), (3.6) and (ii) in the proof of Lemma 6.7}, the ratio of the two sides is
  \begin{align*}
    \left(\frac{D_{\widetilde{G}}(\theta)}{D_T(\theta)}
      \frac{D_{\overline{H}}(\overline{Y})}{D_H(Y)}\right)^{1/2}.
  \end{align*}
  The automorphism $\theta$ permutes six triples of root spaces cyclically and fixes the remaining six root spaces pointwise.
  Thus, $D_{\widetilde{G}}(\theta) / D_T(\theta) = \abs{3}_F^6$.

  If $H = \SL_3$, we have $\overline{Y} = \frac{1}{3} dp(Y)$ and the group $H$ has six roots.
  If $H = \rG_2$, the map $j^*$ sends the short roots of $H$ to the long roots of $J$ and the six long roots of $H$ to $3$ times the short roots of $J$ \cite{Waldspurger2008-EndoscopieTordueNEstPasSi}*{Section 16.1, pp.~191--192}.
  Thus, in either case, $D_{\overline{H}}(\overline{Y}) = \abs{3}_F^{-6} D_H(Y)$ and the ratio is $1$.
\end{proof}

\section{Whittaker functionals and transfer}\label{sec:whittaker-transfer}

Let $F$ be a $p$-adic field as in Section~\ref{sec:descent-transfer-factor-triality}.
For a nilpotent orbit $\cO$, let $\widehat{\mu}_{\cO}$ be the Fourier transform of its orbital integral with the normalizations of \cite{Varma2017-DescentGenericPacketConjecture}*{Remarks 5.33, 6.2 and 6.4}.
Let $\cO_{\reg}$ be the regular nilpotent orbit in $\Lie(J)_F$.

\begin{theorem}[\cite{Varma2017-DescentGenericPacketConjecture}*{(5.17), Theorem 5.30 and Corollary 5.32}]\label{thm:Whittaker-twisted-normalization}
  Let $\pi$ be a triality-invariant irreducible generic representation of $G(F)$.
  We take the extension $\widetilde{\pi}$ to $G(F) \rtimes \langle \theta \rangle$ for which $\widetilde{\pi}(\theta)$ fixes a nonzero Whittaker functional for the datum $\fw_G$.
  Then, the coefficient of $\widehat{\mu}_{\cO_{\reg}}$ in the local character expansion of $\tr \widetilde{\pi}$ at $1 \rtimes \theta$ is $D_{\widetilde{G}}(\theta)^{-1/2} D_T(\theta)^{1/2}$.
\end{theorem}

Let $F$ now be any local field of characteristic $0$.

\begin{definition}
  We use the pair $(U,\psi)$ of Section~\ref{subsec:whittaker-data}.
  For an extension $\widetilde{\pi}$ of a triality-invariant irreducible representation $\pi$ of $G(F)$ to $G(F) \rtimes \langle\theta\rangle$, we put
  \begin{align*}
    w^{\theta}_{G}(\tr\widetilde{\pi})
    = \tr\bigl(\ell \mapsto \ell \circ \widetilde{\pi}(\theta)
      \mid \Hom_{U(F)}(\pi, \psi)\bigr).
  \end{align*}
  For an irreducible representation $\sigma$ of $H(F)$, let $w_H(\tr\sigma)$ be the dimension of its Whittaker space for $\fw_H$.
  We extend both functionals by linearity to finite character sums.
\end{definition}

\begin{proposition}\label{prop:Whittaker-transfer}
  Let $H = \SL_3$ or $\rG_2$ and let $\phi^H$ be an $L$-parameter of $H$ whose packet contains a generic representation for $\fw_H$.
  We write $I^{\widetilde{G}}_{\phi^H} = \Trans_H^{\widetilde{G}, *} S^H_{\phi^H}$ for the transfer of the stable character $S^H_{\phi^H}$ of Section~\ref{sec:generic-G2-SL3} to the twisted space $\PGSO_8(F) \rtimes \theta$.
  Then, we have
  \begin{align*}
    w^\theta_G(I^{\widetilde{G}}_{\phi^H}) = w_H(S^H_{\phi^H}) = 1.
  \end{align*}
  If $H = \rG_2$, the same equality holds for the stable characters in \eqref{eq:stable-standard-character}.
\end{proposition}

\begin{proof}
  Under the hypothesis on $\phi^H$, the unique generic member for $\fw_H$ occurs with coefficient $1$ in $S^H_{\phi^H}$.
  In \eqref{eq:stable-standard-character}, we have $w_H(S^H_{\phi^H}) = 1$ by induction from the generic representation of the Levi subgroup $M(F)$.
  If $F$ is archimedean, the assertion follows from Sections~\ref{sec:transfer-real-field} and~\ref{sec:transfer-complex-field} and the exactness of the Whittaker functor \cite{CasselmanHechtMilicic2000-BruhatFiltrationsWhittakerVectors}*{Theorem 8.2(iii)}.

  Suppose that $F$ is non-archimedean.
  By elliptic spectral transfer and normalized induction, the distribution $I^{\widetilde{G}}_{\phi^H}$ is a finite linear combination of twisted characters \cite{MoeglinWaldspurger2016-StabilisationFormuleTracesTordue2}*{XI.4, Th\'eor\`eme}, \cite{takanashi2026endoscopicdescriptionlocallanglands}*{Lemma 12.1}.
  We compute the coefficient of $\widehat{\mu}_{\cO_{\reg}}$ in its expansion at $1 \rtimes \theta$.

  Each element of $\cO_{\reg}$ is regular nilpotent in $\Lie(G)_F$ by \cite{Varma2017-DescentGenericPacketConjecture}*{proof of Lemma 5.28(c)}.
  For a non-generic representation, the spaces $W_n$ attached to such an element vanish for large $n$ by \cite{Varma2017-DescentGenericPacketConjecture}*{Section 5.1.6, (5.7), Theorem 5.10 and Lemma 5.14}.
  Hence, its contribution is zero by \cite{Varma2017-DescentGenericPacketConjecture}*{Lemma 5.29}.
  By Theorem~\ref{thm:Whittaker-twisted-normalization} and linearity, the coefficient for $I^{\widetilde{G}}_{\phi^H}$ is $D_{\widetilde{G}}(\theta)^{-1/2} D_T(\theta)^{1/2} w_G^\theta(I^{\widetilde{G}}_{\phi^H})$.

  By stability and \cite{Varma2017-DescentGenericPacketConjecture}*{Theorem 5.10}, the coefficient of $\widehat{\mu}_{\cO}$ in the expansion of $S^H_{\phi^H}$ at the identity is $w_H(S^H_{\phi^H}) = 1$ for every regular nilpotent orbit $\cO$ in $\Lie(H)_F$.
  Only these orbits contribute to the coefficient of $\widehat{\mu}_{\cO_{\reg}}$ by \cite{Varma2017-DescentGenericPacketConjecture}*{Remark 6.10}.
  By \cite{Varma2017-DescentGenericPacketConjecture}*{Proposition 6.11, second equality}, the dual of nonstandard transfer takes the sum of these Fourier transforms to the corresponding sum for $\Lie(\overline{H})_F$.

  In \cite{Varma2017-DescentGenericPacketConjecture}*{Notation 3.1}, the factors $\Delta_{IV}$ are included in the normalization of orbital integrals.
  Thus, $c_{\mathrm{trans}} = 1$ in \cite{Varma2017-DescentGenericPacketConjecture}*{(3.22)} by the proof of Lemma~\ref{lem:transfer-factor-descent-normalize}.
  We apply \cite{Varma2017-DescentGenericPacketConjecture}*{Proposition 6.8} and cancel the common factor $D_{\widetilde{G}}(\theta)^{-1/2} D_T(\theta)^{1/2}$.
  Thus, $w_G^\theta(I^{\widetilde{G}}_{\phi^H})$ is the coefficient of $\widehat{\mu}_{\cO_{\reg}}$ in the transfer of the latter sum from $\Lie(\overline{H})_F$ to $\Lie(J)_F$ for the datum $\overline{\fe}$.
  If $H = \rG_2$, we obtain $1$ since the transfer is the identity.

  Suppose that $H = \SL_3$.
  By \cite{Varma2017-DescentGenericPacketConjecture}*{Proposition 6.13(c)}, the coefficient is independent of the parameter $\phi^H$.
  We choose a unitary unramified character of the common torus $T_\theta(F)$ with trivial stabilizer in the Weyl group of $\rG_2$.
  By \cite{GanShinTakanashi2026-TwistedEndoscopyForTriality}*{Lemma 1.8} and \cite{Gan2026-TrialityAdjointLiftingGL3}*{Proposition 4.6(ii) and (5.5)}, the corresponding principal series characters have the same transfer since the normalized constant terms agree on this torus.
  Hence, the coefficient is $1$ by the case of $\rG_2$.
\end{proof}

\section{Semilocal expansion of the twisted trace formula}\label{sec:global-comparison}

Let $F$ be a number field and let $\widetilde{G} = \PGSO_8 \rtimes \theta$.
Let $S$ be a finite set of places of $F$ containing the archimedean places and the places where the data are ramified.
We put $F_S = \prod_{v \in S} F_v$.
We write $c(\pi) = (c(\pi_v))_v$ for the Hecke--Satake family of an automorphic representation $\pi$, identifying families that agree at almost every place.
We fix a triality-invariant Hecke--Satake family $c$ of $\PGSO_8$ and a triality-invariant infinitesimal character $\zeta$ at infinity.
We put $c' = \Std(c)$.

For a decomposable test function $f^{\widetilde{G}}$ on the global $K$-space, we write $f^{\widetilde{G}_z}$ for its component on $\widetilde{G}_z$ and $f^{\widetilde{G}}_H$ for its transfer to the endoscopic group $H$.
We use the notation for $G_z$ and $\widetilde{G}_z$ in Section~\ref{sec:weak-lifting}.
We apply the stabilization of the twisted trace formula \cite{MoeglinWaldspurger2016-StabilisationFormuleTracesTordue2}*{X.8.1, Theorem (2)} at $\zeta$ and sum over the triality-invariant quasi-automorphic characters of the spherical Hecke algebra outside $S$ representing $c$.
By \cite{MoeglinWaldspurger2016-StabilisationFormuleTracesTordue2}*{X.4.1 and X.5.3(iii)--(iv)}, this includes successive elliptic endoscopic transfers and the sum is finite for each Hecke type.
We give the hyperspecial subgroups volume $1$ and take the spherical units outside $S$.
Then, we obtain
\begin{align*}
  \sum_z I^{\widetilde{G}_z}_{\disc, \zeta, c}(f^{\widetilde{G}_z})
    = S^{\rG_2}_{\disc, \zeta, c}(f^{\widetilde{G}}_{\rG_2})
    + \tfrac{1}{2} S^{\SO_4}_{\disc, \zeta, c}(f^{\widetilde{G}}_{\SO_4})
    + S^{\SL_3}_{\disc, \zeta, c}(f^{\widetilde{G}}_{\SL_3})
\end{align*}
as in \cite{Gan2026-TrialityAdjointLiftingGL3}*{(7.1)} and \cite{GanShinTakanashi2026-TwistedEndoscopyForTriality}*{(3.10)}.
For each endoscopic group $H$, the subscript $(\zeta, c)$ means that we sum over all pairs on $H$ with image $(\zeta, c)$ under the endoscopic embedding.

We denote by $S^H_{\disc, c'}$ the sum of $S^H_{\disc, \zeta, c}$ over all $\zeta$ and all $c$ satisfying $\Std(c) = c'$.
Suppose that $c' = c(\Pi)$ for a generic elliptic standard parameter $\Pi$ containing no character as an isobaric summand.

We apply the recursion in \cite{MoeglinWaldspurger2016-StabilisationFormuleTracesTordue2}*{X.5.1 and X.5.8, Proposition (2)} as in \cite{GanShinTakanashi2026-TwistedEndoscopyForTriality}*{proof of Theorem 3.8}.
By Proposition~\ref{prop:adjoint-primitive}, the proper Levi and proper elliptic endoscopic terms vanish at $c'$.
This also excludes the $\SO_4$ term since its embedding factors through the dual group of $\rG_2$.
On the twisted side, each proper Levi term has the Satake parameters of the induced representation and hence vanishes as well.
Residual representations have cuspidal support in proper Levi subgroups.
Thus, the remaining stable distributions are the ordinary cuspidal traces.

We sum over the families $c$ with $\Std(c) = c'$ and denote the resulting twisted discrete trace by $I^{\widetilde{G}}_{\zeta, c', S}$.
Let $S^H_{\zeta, c', S}$ denote the corresponding stable cuspidal trace on $H(F_S)$.
Then, we obtain
\begin{align}
  I^{\widetilde{G}}_{\zeta, c', S}(f^{\widetilde{G}}_S) = S^{\rG_2}_{\zeta, c', S}(f^{\widetilde{G}}_{\rG_2, S})
  + S^{\SL_3}_{\zeta, c', S}(f^{\widetilde{G}}_{\SL_3, S}). \label{eq:semilocal-separation}
\end{align}
For each of the endoscopic groups $H = \rG_2$ and $H = \SL_3$, we can write the cuspidal trace as
\begin{align*}
  S^H_{\zeta, c', S}(f^H_S)
    = \sum_{\sigma_S}
    \left(\sum_{\sigma^{H}_S \simeq \sigma_S} m_{\cusp}(\sigma^{H})\right)
    \tr \sigma_S(f^H_S),
\end{align*}
where $\sigma_S$ runs over isomorphism classes of irreducible representations of $H(F_S)$ and $\sigma^{H}$ runs over cuspidal representations of $H(\A_F)$ contributing at the pair $(\zeta, c')$ and spherical outside $S$.
At fixed $\zeta$, the sum is finite on each Hecke type \cite{MoeglinWaldspurger2016-StabilisationFormuleTracesTordue2}*{X.5.3(iii)--(iv)}.

For a triality-invariant automorphic representation $\pi^{G_z}$ in the localized discrete spectrum, we put
\begin{align*}
  \cM_{\pi^{G_z}} = \operatorname{Hom}_{G_z(\A_F)}(\pi^{G_z}, L^2_{\disc}(G_z(F) \backslash G_z(\A_F))).
\end{align*}
We choose local triality intertwining operators $J_{\theta_z, v}$ acting as the identity on the spherical lines outside $S$.
On the $\pi^{G_z}$-isotypic summand $\cM_{\pi^{G_z}} \otimes \pi^{G_z}$, triality acts by $M_{\theta_z} \otimes \bigotimes_v J_{\theta_z, v}$.
The isotypic summands permuted nontrivially by triality have twisted trace $0$.
Let $\tr \widetilde{\pi}^{G_z}_S$ be the twisted character defined by $\bigotimes_{v \in S} J_{\theta_z, v}$.
Then,
\begin{align}
  I^{\widetilde{G}}_{\zeta, c', S}(f^{\widetilde{G}}_S)
    = \sum_{z, \pi^{G_z}} \tr(M_{\theta_z})\,
    \tr \widetilde{\pi}^{G_z}_S(f^{\widetilde{G}_z}_S), \label{eq:semilocal-triality-coefficient}
\end{align}
where $\pi^{G_z}$ is spherical outside $S$.

\begin{lemma}\label{lem:semilocal-finite-support}
  If $I^{\widetilde{G}}_{\zeta, c', S}$ has a finite expansion in twisted characters, then each $S^H_{\zeta, c', S}$ is a finite sum of characters.
\end{lemma}

\begin{proof}
  We group the cuspidal terms by the tuples $(s(x_v, \sigma^H_v))_{v \in S}$, where $x_v$ is the local endoscopic datum with group $H$ and $s$ is as in \cite{GanShinTakanashi2026-TwistedEndoscopyForTriality}*{Definition 2.13}.
  At infinity, $s(x_v, \sigma^H_v) = \zeta_v$.
  By finiteness on each Hecke type and \cite{GanShinTakanashi2026-TwistedEndoscopyForTriality}*{proof of Lemma 2.14(1)}, the sum for each tuple is finite.

  At each finite place in $S$, we write the twisted characters as finite linear combinations of inductions of transfers of stable elliptic characters, allowing unramified twists \cite{MoeglinWaldspurger2016-StabilisationFormuleTracesTordue2}*{XI.4, Th\'eor\`eme and XI.4.4}.
  We apply the multipliers of \cite{GanShinTakanashi2026-TwistedEndoscopyForTriality}*{proof of Lemma 2.14(3)} to the compatible families of invariant classes in \cite{GanShinTakanashi2026-TwistedEndoscopyForTriality}*{Definition 2.11} to select a fixed tuple.

  By \cite{GanShinTakanashi2026-TwistedEndoscopyForTriality}*{Proposition 2.1 and Lemma 2.12}, we choose test functions whose parabolic descents transfer to the stable images of the resulting families.
  Since the multipliers commute with constant terms, the twisted side of \eqref{eq:semilocal-separation} vanishes for all but finitely many tuples.
  Whenever the twisted side vanishes identically after projection, the cuspidal sum for the selected tuple vanishes on all compatible families.
  Since its coefficients are nonnegative, they vanish by the argument for fixed $S$ in \cite{GanShinTakanashi2026-TwistedEndoscopyForTriality}*{proof of Theorem~2.17}.
\end{proof}

\section{Certain multiplicity bounds for triality}\label{sec:triality-multiplicity-bounds}

\subsection{Twisted traces and restriction of automorphic representations}\label{sec:twisted-traces-restriction}

\begin{lemma}\label{lem:real-adjoint-packet}
  Let $G = \PGSO_8$ be split.
  The generic representations in an archimedean Xu packet of $G$ form at most one $\iota$-orbit.
  Let $\Pi = \Ad(\sigma')$ be the weak adjoint lift of a cuspidal representation $\sigma'$ of $\GL_3(\A_F)$ over a number field $F$.
  If a representation $\pi^{G_z}$ contributing on the twisted space $\widetilde{G}_z$ of the global $K$-space satisfies $\Std(c(\pi^{G_z})) = c(\Pi)$, then $G_z$ is split.
\end{lemma}

\begin{proof}
  Up to the action of $\iota$, the archimedean Xu packet is the Langlands packet \cite{Xu2018-LPacketsQuasisplitGSp2nGO2n}*{Remark 4.7(3)--(4)}.
  By \cite{Kaletha2016-RigidInnerFormsRealPadicGroups}*{Section 5.6}, a tempered packet has a unique generic member for $\fw_G$.
  A Whittaker functional on a Langlands quotient pulls back to its standard module.
  The Jacquet integral identifies its Whittaker space with that of the inducing representation \cite{Wallach2024-WhittakerPlancherelTheorem}*{Theorem 40}.
  Thus, only the generic member of the inducing packet can give a generic quotient.

  Suppose that the representation $\pi^{G_z}$ contributes on $\widetilde{G}_z$ and that $\Std(c(\pi^{G_z}_v)) = c(\Pi_v)$ at almost every place $v$.
  By Jacquet--Shalika's theorem \cite{JacquetShalika1981-EulerProductsII}*{Theorem 4.4}, the standard weak lift satisfies $\operatorname{Lift}_{G_z}^{\GL_8}(\pi^{G_z}) \simeq \Pi$.
  The standard and adjoint lifts preserve infinitesimal characters under their respective dual group maps by \cite{GanShinTakanashi2026-TwistedEndoscopyForTriality}*{Definition 3.1, Proposition 3.9 and Corollary 3.11}.
  Twisting $\sigma'$ by a power of $|\det|$ does not change its adjoint parameter, so we may assume that $\sigma'$ is unitary.
  At a real place $v$, let $\{\lambda_1, \lambda_2, \lambda_3\}$ be the infinitesimal character of $\sigma'_v$.
  Then, in the standard coordinates, the infinitesimal character of $\pi^{G_z}_v$ is, up to the Weyl group and $\iota$,
  \begin{align*}
    (\lambda_1 - \lambda_2,\ \lambda_2 - \lambda_3,\ \lambda_1 - \lambda_3,\ 0).
  \end{align*}
  By unitarity, the multiset of the $\lambda_i$ is invariant under $\lambda \mapsto - \bar{\lambda}$.

  If the differences are real, the $\lambda_i$ have the same imaginary part and their real parts are $a, 0, -a$ after reordering.
  Thus, the first two coordinates agree and the infinitesimal character is singular.
  If $G_z$ is not split, the norm form $q_z$ is anisotropic at some real place $v$ by \cite{GanShinTakanashi2026-TwistedEndoscopyForTriality}*{Lemma 2.15 and Section 3}.
  Since $G_z(F_v)$ is then compact, the infinitesimal character of $\pi^{G_z}_v$ is real and regular, a contradiction.
\end{proof}

\begin{proposition}\label{prop:triality-uniqueness}
  Let $\Pi = \Ad(\sigma')$ be the weak adjoint lift of a cuspidal representation $\sigma'$ of $\GL_3(\A_F)$.
  Suppose that $\Pi$ is a generic elliptic standard parameter containing no character as an isobaric summand.
  Let $S$ be a finite set of places containing the archimedean places.
  At each place $v \in S$, the triality-invariant representations of $\PGSO_8(F_v)$ with standard parameter $\phi_{\Pi_v}$ which are generic for $\fw_{G,v}$ form at most one $\iota_v$-orbit.
  Only finitely many representations with standard parameter $\Pi$ contribute to \eqref{eq:semilocal-triality-coefficient}.
  Among them, the representations generic at every place in $S$ form at most one rational $\iota$-orbit $[\pi]_\iota$.
\end{proposition}

\begin{proof}
  At a finite place $v \in S$, there is at most one generic $\iota_v$-orbit in each Xu packet by \cite{Atobe2017-UniquenessGenericRepresentationsLPackets}*{Theorem 3.1} and \cite{Xu2018-LPacketsQuasisplitGSp2nGO2n}*{Proposition 4.4, Theorem 4.6 and Remark 4.7}, as in the proof of Lemma~\ref{lem:generic-triality-stable}.
  At the archimedean places we use Lemma~\ref{lem:real-adjoint-packet}.
  At each place $v \in S$, the Xu packets over $\phi_{\Pi_v}$ differ by quadratic similitude twists up to $\iota_v$ by \cite{Xu2018-LPacketsQuasisplitGSp2nGO2n}*{Theorem 4.6(1) and Remark 4.7(4)}.
  Hence, if $\pi_v$ and $\pi'_v$ are two such generic triality-invariant representations, then $\pi'_v \simeq \iota_v^\epsilon \pi_v \otimes d$ for some $\epsilon \in \{0,1\}$ and some character $d = \omega_v \circ \mu_1$ with $\omega_v^2 = 1$.
  Since $\theta\iota_v = \iota_v\theta^{-1}$, the representation $\iota_v^\epsilon\pi_v$ is triality-invariant.
  Thus, $\pi'_v \simeq \iota_v^\epsilon\pi_v$ by Lemma~\ref{lem:triality-similitude-twist}.

  By Lemma~\ref{lem:real-adjoint-packet}, only the split group contributes.
  We apply Xu's multiplicity formula \cite{Xu2025-GlobalLPacketsQuasisplitGSp2nGO2n}*{Theorem 4.1(1)--(2)} to $\PGSO_8$ as in Section~\ref{subsec:adjoint-embedding-triality}.
  At each place in $S$, there are only finitely many quadratic similitude twists and each packet is finite.
  Outside $S$, triality determines both half-spin traces from the standard trace, so the standard parameter determines the spherical class by Theorem~\ref{theorem:steinberg}.
  This proves finiteness.

  Let $\pi$ and $\pi'$ be two contributing representations generic at the places in $S$.
  By the local assertion at the places in $S$ and the uniqueness of the spherical class elsewhere, $\pi$ and $\pi'$ agree on the Hecke algebra invariant under the local involutions $\iota_v$.
  Since the constituents of their restrictions to $\SO_8(\A_F)$ belong to the packet of $\Pi$ up to these involutions, \cite{Xu2018-LPacketsQuasisplitGSp2nGO2n}*{Corollary 5.9} gives
  \begin{align*}
    \pi' \simeq \iota^\epsilon \pi \otimes (\omega \circ \mu_1)
  \end{align*}
  for some $\epsilon \in \{0,1\}$ and a Hecke character $\omega$ with $\omega^2 = 1$.
  Applying Lemma~\ref{lem:triality-similitude-twist} at every place, we obtain $\pi' \simeq \iota^\epsilon\pi$.
\end{proof}

\begin{proposition}\label{prop:triality-bound}
  Let $\Pi$ and $S$ be as in Proposition~\ref{prop:triality-uniqueness}.
  Let $\pi$ be a contributing representation generic at every place in $S$.
  Then, we have
  \begin{align*}
    |[\pi]_\iota|\,|\tr M_\theta| \leq m_\Pi \leq 2,
  \end{align*}
  where we normalize the intertwining operators in \eqref{eq:semilocal-triality-coefficient} by Whittaker functionals for $\fw_{G,v}$ at the places in $S$ and by the spherical vectors elsewhere.
  In particular, the sum of $|\tr M_\theta|$ over all such $\pi$ is at most $m_\Pi$.
\end{proposition}

\begin{proof}
  Let $Y$ be the group of characters $\omega \circ \mu_1$ such that $\omega$ is a Hecke character of $F$, $\omega^2 = 1$ and $\pi \otimes (\omega \circ \mu_1) \simeq \pi$.
  It is finite by \cite{HiragaSaito2012-OnLpacketsInnerFormsSLn}*{Lemma 4.11}.
  Let $D = \langle Y, \theta Y, \theta^2Y\rangle$ be the group generated by the triality conjugates of $Y$.
  Since $\pi$ is triality-invariant, every character $d \in D$ fixes $\pi$ under twisting.
  By Section~\ref{subsec:adjoint-embedding-triality}, we have $d^2 = d\,\theta(d)\,\theta^2(d) = 1$.

  For a character $d \in D$, we write multiplication by $d$ on automorphic forms in $\cM_\pi \otimes \pi$ as $C_d = M_d \otimes J_d$, with both operators unitary.
  For each place $v \in S$, we realize $\pi_v$ in its Whittaker model.
  For a character $d \in D$, the multiplication by $d_v$ preserves this model by uniqueness, since $d_v$ is trivial on the maximal unipotent subgroup and $\pi_v \otimes d_v \simeq \pi_v$.
  We take $J_{d, v}W(h) = d_v(h)W(h)$, which preserves the Whittaker functional $W \mapsto W(1)$.
  Triality acts by $W(h) \mapsto W(\theta^{-1}h)$ since it fixes the character $\psi_v$ of $U(F_v)$.
  For each place $v \notin S$, any self-twist $d_v$ is unramified, since it preserves the unramified cuspidal support of $\pi_v$.
  We normalize $J_{d, v}$ and the triality intertwining operator to fix the spherical vector there.
  In both cases, we have $J_{d, v}J_{e, v} = J_{de, v}$ and triality takes $J_{d, v}$ to $J_{\theta(d), v}$ by conjugation.
  Taking restricted tensor products gives $M_d M_e = M_{de}$ and $M_\theta M_d M_\theta^{-1} = M_{\theta(d)}$.

  We choose a constituent $\sigma = \bigotimes'_v\sigma_v$ of $\pi|_{\SO_8(\A_F)}$ as follows.
  We take the generic constituent at each place $v \in S$ and the spherical constituent elsewhere.
  Each occurs with multiplicity $1$ by uniqueness of the Whittaker functional and \cite{HiragaSaito2012-OnLpacketsInnerFormsSLn}*{proof of Lemma 4.9, p.~23}, respectively.
  By our normalization, $J_{y, v}$ acts trivially on $\sigma_v$ for every $y \in Y$.
  Thus, $Y$ acts trivially on $W_\sigma = \operatorname{Hom}_{\SO_8(\A_F)}(\sigma,\pi)$.
  Let $m_{\disc,\SO_8}(\sigma)$ be the multiplicity of $\sigma$ in the discrete spectrum of $\SO_8$.
  By \cite{HiragaSaito2012-OnLpacketsInnerFormsSLn}*{Propositions 4.21--4.22 and Remark 4.23}, the contribution of $\pi$ to $m_{\disc,\SO_8}(\sigma)$ is $\dim(\cM_\pi \otimes W_\sigma)^Y = \dim \cM_\pi^Y$.

  We write $\cM_\pi[\chi]$ for the subspace on which $D$ acts by $\chi$.
  Then,
  \begin{align*}
    \cM_\pi = \bigoplus_{\chi \in \widehat D} \cM_\pi[\chi], \qquad
    M_\theta \cM_\pi[\chi] = \cM_\pi[\chi \circ \theta^{-1}].
  \end{align*}
  Since $d^2 = d\,\theta(d)\,\theta^2(d) = 1$ for every $d \in D$, only the trivial character is fixed by $\theta$.
  Thus,
  \begin{align*}
    |\tr M_\theta| = \bigl|\tr(M_\theta|_{\cM_\pi^D})\bigr|
    \leq \dim \cM_\pi^D \leq \dim \cM_\pi^Y \leq m_{\disc,\SO_8}(\sigma).
  \end{align*}

  For $\iota\pi$, we may take $\iota\sigma$ since $\iota$ preserves the Whittaker characters at the places in $S$ and the spherical lines elsewhere.
  If $\iota\sigma \simeq \sigma$, then $\pi_v$ and $\iota\pi_v$ have a common constituent on $\SO_8(F_v)$ at every place $v$.
  The nonzero space of intertwining operators on $\SO_8(F_v)$ between them admits an action by conjugation of the finite abelian group $\PGSO_8(F_v)/\ker \mu_1 \simeq F_v^\times/F_v^{\times 2}$.
  An eigenvector gives a quadratic similitude twist relating $\pi_v$ and $\iota\pi_v$.
  By Lemma~\ref{lem:triality-similitude-twist}, we have $\iota\pi_v \simeq \pi_v$.
  Thus, distinct classes give distinct constituents in one product of local $\iota_v$-orbits.

  At almost every place $v$, the image of $c(\pi_v)$ under $\Spin_8(\C) \to \SO_8(\C)$ is $c(\sigma_v)$ by \cite{HiragaSaito2012-OnLpacketsInnerFormsSLn}*{proof of Lemma 4.9, p.~23}.
  Thus, $\Std_{\SO_8}(c(\sigma_v)) = c(\Pi_v)$, where $\Std_{\SO_8}$ is the vector representation of $\SO_8(\C)$.
  Arthur's multiplicity formula bounds the sum of multiplicities over the class of $\sigma$ on the Hecke algebra invariant under the local involutions $\iota_v$ by $m_\Pi$ \cite{Xu2018-LPacketsQuasisplitGSp2nGO2n}*{(5.9)}.
  If $\pi \simeq \iota\pi$, we use only the term for $\sigma$.
  Otherwise, $\sigma$ and $\iota\sigma$ are distinct and have the same multiplicity.
  Thus, $|[\pi]_\iota|\,m_{\disc,\SO_8}(\sigma) \leq m_\Pi$.
  By \cite{Xu2025-GlobalLPacketsQuasisplitGSp2nGO2n}*{Lemma 2.2(4)}, the integer $m_\Pi$ is $2$ if every summand of $\Pi$ has even degree, and it is $1$ otherwise.
\end{proof}

\subsection{$L$-packets for $\SL_3$}\label{subsec:sl3-packets}

For a cuspidal representation $\sigma'$ of $\GL_3(\A_F)$, let $[\sigma']$ be its class modulo Hecke twists.
We use the same notation locally with characters of $F_v^\times$.
Let $\Pi = \Ad(\sigma')$ be its weak adjoint lift and let $\omega$ be a unitary Hecke character.
By \cite{Gan2026-TrialityAdjointLiftingGL3}*{Theorem 8.2}, we have
\begin{align}
  \omega \prec \Pi\quad \Longleftrightarrow \quad
    \omega \neq \mathbf{1}\ \text{ and }\ \sigma' \otimes \omega \simeq \sigma'. \label{eq:adjoint-character-self-twist}
\end{align}

Suppose now that $\Pi$ is a generic elliptic standard parameter with no character as an isobaric summand.
We put $c' = c(\Pi)$.

\begin{lemma}\label{lem:stable-packet-summands}
  Let $\sigma'$ be a cuspidal representation of $\GL_3(\A_F)$ whose weak adjoint lift is $\Pi$.
  Then, the members of the global $L$-packet of $\sigma'$ on $\SL_3$ are conjugate under $\GL_3(F)$.
  Furthermore, the contribution of the twist class $[\sigma']$ to the cuspidal trace is the multiplicity-free stable sum of the characters of all members of the packet.
\end{lemma}

\begin{proof}
  Since $\Pi$ has no character as an isobaric summand, $\sigma'$ has no nontrivial global self-twist by \eqref{eq:adjoint-character-self-twist}.
  Let $\sigma$ be a member of this packet.
  At each place $v$, $F_v^\times$ acts transitively on the constituents by conjugation through $\operatorname{diag}(a_v, 1, 1)$.
  The stabilizer $J_v$ of $\sigma_v$ is the intersection of the kernels of the character self-twists of $\sigma'_v$ \cite{HiragaSaito2012-OnLpacketsInnerFormsSLn}*{Lemma 2.4, Corollary 2.8 and Lemma 3.1}.

  We put $J = \{a \in \A_F^\times : a_v \in J_v\ \text{for every }v\}$.
  At each unramified place $v$, $J_v$ contains the units, so $J$ is open.
  Every character of $\A_F^\times /F^\times J$ gives a global self-twist by Jacquet--Shalika's theorem \cite{JacquetShalika1981-EulerProductsII}*{Theorem 4.4}.
  Thus, we have $\A_F^\times = F^\times J$.
  Every restricted product of local choices is an adelic conjugate of $\sigma$, hence a rational conjugate.
  The restriction formula of \cite{HiragaSaito2012-OnLpacketsInnerFormsSLn}*{Propositions 4.21--4.22 and Theorem 14.1} and the multiplicity one theorem for the group $\GL_3$ \cite{HiragaSaito2012-OnLpacketsInnerFormsSLn}*{Chap. 14, p.~71} give coefficient $1$ for each member of the packet for this twist class.
  The local character sum is stable since stably conjugate strongly regular elements of $\SL_3$ are $\GL_3$-conjugate.
\end{proof}

\section{Vanishing of the \texorpdfstring{$\rG_2$}{G2} contribution for adjoint lifts}\label{sec:adjoint-family-vanishing}

Let $\Pi$ be a generic elliptic standard parameter containing no character as an isobaric summand.
Suppose that $c' = c(\Pi) = \Std(c)$ for a triality-invariant Hecke--Satake family $c$ of $\PGSO_8$, as in Section \ref{sec:global-comparison}.

\begin{theorem}\label{thm:adjoint-family-exhaustion}
  If $\Pi$ is the weak adjoint lift of a cuspidal representation $\sigma'$ of $\GL_3(\A_F)$ as in Theorem~\ref{theorem:weak-lift}, then $S^{\rG_2}_{\disc, c'} = 0$.
\end{theorem}

We describe the local terms of \eqref{eq:semilocal-separation} at a place $v$.
For a triality-invariant Langlands datum, we extend its standard module to $\PGSO_8(F_v) \rtimes \langle\theta\rangle$.
The resulting twisted standard character contains the twisted character of the Langlands quotient with coefficient $1$.
The other constituents have smaller exponents, so the twisted standard characters form a basis.

\begin{proposition}\label{prop:local-basic-transfer}
  Let $v$ be a place of $F$ and $\phi_v^{\rG_2}$ an $L$-parameter for the group $\rG_2(F_v)$.
  The restriction of $\Trans_{\rG_2}^{\widetilde{G}, *}S^{\rG_2}_{\phi_v^{\rG_2}}$ from the local $K$-space to the twisted space $\widetilde{G}(F_v)$ is nonzero.
  Every twisted standard character in its expansion has standard parameter
  \begin{align}
    \mathbf{1} \oplus (\Std_{\rG_2} \circ \phi_v^{\rG_2}), \label{eq:basic-standard-label}
  \end{align}
  which determines $\phi_v^{\rG_2}$.
  The twisted character of each triality-invariant representation in a Xu packet over $\phi_{\Pi_v}$ is a twisted standard character with parameter $\phi_{\Pi_v}$.
  If $\mathbf{1} \oplus (\Std_{\rG_2} \circ \phi_v^{\rG_2}) \simeq \phi_{\Pi_v}$ and $\phi_v^{\rG_2}$ is non-tempered, then $S^{\rG_2}_{\phi_v^{\rG_2}}$ is the character of an irreducible generic representation.
\end{proposition}

\begin{proof}
  Every tempered packet of $\rG_2(F_v)$ contains a generic member \cite{GanSavin2023-LocalLanglandsConjectureG2}*{Main Theorem (vii)}, \cite{Kaletha2016-RigidInnerFormsRealPadicGroups}*{Section 5.6}.
  Thus, the tempered case follows from \cite{takanashi2026endoscopicdescriptionlocallanglands}*{Theorem 31.1(2)}.
  For a non-tempered parameter, \eqref{eq:stable-standard-character} and \cite{takanashi2026endoscopicdescriptionlocallanglands}*{Lemma 12.1} give the twisted standard character on $\widetilde{G}(F_v)$ induced from the corresponding Levi subgroup.
  Its standard parameter is \eqref{eq:basic-standard-label}, which determines $\phi_v^{\rG_2}$ by \cite{takanashi2026endoscopicdescriptionlocallanglands}*{Lemma 2.4}.

  The real exponents $t_i$ of the tempered blocks of $\Pi_v$ satisfy $|t_i| < 1/2$ \cite{BadulescuRenard2010-UnitaryDual}*{Section 15, p. 1155}.
  The values of the roots of type $D_4$ are of the form $\pm t_i \pm t_j$, and the roots of $\widehat{\rG_2}$ occur among the restrictions of these roots.
  Thus, every positive root value for $\phi_{\Pi_v}$, or for a parameter $\phi_v^{\rG_2}$ mapping to it, is less than $1$.
  Since the tempered inducing representations on the proper Levi subgroups are generic \cite{takanashi2026endoscopicdescriptionlocallanglands}*{Remark 10.3}, Lemma \ref{lem:irreducibility-standard-module} gives the remaining assertions.
\end{proof}

We also use Lemma \ref{lemma:SL3-span-stable-elliptic-without-trivial} for the stable packet character of an arbitrary discrete parameter of $\SL_3$.
Indeed, the orthogonality in its proof holds for the whole stable elliptic space by \cite{MoeglinWaldspurger2016-StabilisationFormuleTracesTordue2}*{XI.4 and XI.4.4}.
The elliptic intertwining characters are an orthogonal basis by \cite{MoeglinWaldspurger2018-FormuleTracesLocaleTordue}*{Section 7.3, Th\'eor\`eme}.

\begin{proposition}\label{prop:local-transfers-adjoint-family}
  Let $\sigma$ be a cuspidal representation of $\SL_3(\A_F)$ in a global $L$-packet with weak lift $\Pi$ as in Theorem~\ref{theorem:weak-lift}.
  Let $\sigma'_v$ be an irreducible representation of $\GL_3(F_v)$ whose restriction contains $\sigma_v$.
  We put $\phi^{\GL_3} = \phi_{\sigma'_v}$ and write $\phi^{\SL_3}$ for its projection to $\PGL_3(\C)$.

  \begin{enumerate}
    \item
    Suppose that $\phi^{\GL_3}$ is reducible.
    We take the inducing data of $\sigma'_v$ corresponding to the irreducible summands of $\phi^{\GL_3}$.
    For inducing data $\Pi_v^{\GL_2} \boxtimes \chi$ of type $(2, 1)$, let $Q_v$ be the standard parabolic subgroup of $\rG_2$ with long-root Levi subgroup $\GL_{2, l}$.
    We put $\tau_v = \Pi_v^{\GL_2} \otimes (\chi^{-1} \circ \det)$ on this Levi subgroup.
    For inducing data $\chi_1 \boxtimes \chi_2 \boxtimes \chi_3$ of type $(1, 1, 1)$, let $Q_v$ be the standard Borel subgroup of $\rG_2$ with maximal torus $T_\theta$, identified with the diagonal torus of $\SL_3$ as in \cite{Gan2026-TrialityAdjointLiftingGL3}*{Section 3.3}.
    We put $\tau_v = (\chi_1 \boxtimes \chi_2 \boxtimes \chi_3)|_{T_\theta(F_v)}$ on this torus.
    Then, the distributions $S^{\SL_3}_{\phi^{\SL_3}}$ and $\tr I_{Q_v}^{\rG_2}(\tau_v)$ have the same transfer.

    \item 
    If $\phi^{\GL_3}$ is irreducible, the standard parameter of each twisted standard character in the transfer of $S^{\SL_3}_{\phi^{\SL_3}}$ does not contain $\mathbf{1}$.
  \end{enumerate}
\end{proposition}

\begin{proof}
  Suppose first that $\phi^{\GL_3}$ is reducible.
  Since $\sigma'_v$ is generic, its standard module is irreducible by the standard module conjecture recalled in Section \ref{sec:stable-characters}.
  Decomposing the tempered inducing data gives the full normalized induction of an essentially discrete-series representation of a Levi subgroup $M$, see \cite{Zelevinsky1980-InducedRepresentationsReductivePadicGroupsIrreducible}*{Theorem 9.7}, \cite{CasselmanShahidi1998-StandardModules}*{Section 6, p. 584}.
  Let $P = MN$ be the corresponding parabolic subgroup.
  Since $\GL_3 = P \cdot \SL_3$ and $P$ and $P \cap \SL_3$ have the same unipotent radical, restriction gives normalized induction from $P \cap \SL_3$.
  For the Levi subgroup of type $(2, 1)$, the Levi embedding is $g \mapsto \diag(g, \det(g)^{-1})$.
  Thus, in either case, the inducing representation restricts to $\tau_v$.
  The normalized constant terms of matching test functions on $\SL_3$ and $\rG_2$ agree on the common Levi subgroup \cite{GanShinTakanashi2026-TwistedEndoscopyForTriality}*{Lemma 1.8} and \cite{Gan2026-TrialityAdjointLiftingGL3}*{Proposition 4.6(ii)}.
  This proves the equality of transfers, and the induced character is stable by normalized induction.

  If $\phi^{\GL_3}$ is irreducible, by Lemma \ref{lemma:SL3-span-stable-elliptic-without-trivial}, the standard parameter of each twisted standard character in this transfer does not contain $\mathbf{1}$.
\end{proof}

Let $\sigma'$ be a cuspidal representation of $\GL_3(\A_F)$ such that $\Ad(\sigma') = \Pi$.
If $m_\Pi = 2$, all summands of $\Pi$ have even degree, so $[\sigma'] \neq [(\sigma')^\vee]$ by Lemma~\ref{lem:3-5-essentially-self-dual}.
The infinitesimal characters of the twisted terms and the transfers from $\SL_3$ map under $\Std$ to that of $\Pi$ by \cite{GanShinTakanashi2026-TwistedEndoscopyForTriality}*{Definition 3.1, Proposition 3.9 and Corollary 3.11}.
Since the zero weight of $\Ad$ has multiplicity $2$, one of the four standard coordinates is zero.
Thus, we may take the number of sign changes to be even, so these infinitesimal characters give one Weyl orbit $\zeta$.

We take $S$ containing the archimedean places and all places where $\sigma'$ or the endoscopic data are ramified.
By Proposition~\ref{prop:triality-uniqueness}, \eqref{eq:semilocal-triality-coefficient} is finite and Lemma~\ref{lem:semilocal-finite-support} applies.

Let $r_S$ be the number of classes $[\sigma'_0]$ contributing to $S^{\SL_3}_{\zeta, c', S}$.
We write $w_{H, S} = \bigotimes_{v \in S} w_{H, v}$ for the product of the Whittaker functionals for $\fw_{H,v}$, and $w^\theta_{G, S}$ for the corresponding twisted functional.
Each class contributes $1$ to $w_{\SL_3, S}(S^{\SL_3}_{\zeta, c', S})$ by Lemma \ref{lem:stable-packet-summands}.

By Section~\ref{sec:generic-G2-SL3}, we can write $S^{\rG_2}_{\zeta, c', S}$ as a finite linear combination of tensor products of the stable characters $S^{\rG_2}_{\phi_v^{\rG_2}}$.
We apply $w^\theta_{G, S}$ to \eqref{eq:semilocal-separation}.
By Propositions~\ref{prop:Whittaker-transfer} and~\ref{prop:triality-bound}, we obtain
\begin{align*}
  m_\Pi \leq r_S
  &\leq r_S + w_{\rG_2, S}(S^{\rG_2}_{\zeta, c', S})
  = w_{G, S}^\theta(I^{\widetilde{G}}_{\zeta, c', S}) \\
  &= \sum_\pi \tr(M_\theta|_{\cM_\pi})
  \leq \sum_\pi |\tr(M_\theta|_{\cM_\pi})| \leq m_\Pi,
\end{align*}
where the sums run over the contributing representations $\pi$ generic at every place in $S$.
Thus, we have
\begin{align}
  r_S = m_\Pi, \qquad w_{\rG_2, S}(S^{\rG_2}_{\zeta, c', S}) = 0. \label{eq:source-whittaker-count}
\end{align}

\begin{corollary}\label{prop:adjoint-fiber}
  Let $\sigma'$ and $\Pi$ be as in Proposition~\ref{prop:triality-uniqueness}.
  Then, the fiber of the weak adjoint lift over $\Pi$ is $\{[\sigma'], [(\sigma')^\vee]\}$.
  Its cardinality is $m_\Pi$.
\end{corollary}

\begin{proof}
  The classes $[\sigma']$ and $[(\sigma')^\vee]$ both contribute and are distinct if $m_\Pi = 2$.
  By \eqref{eq:source-whittaker-count}, they exhaust the contributing classes.
  Since we may enlarge $S$ to contain the ramified places of any given class in the fiber, the assertion follows.
\end{proof}

\begin{proof}[Proof of Theorem \ref{thm:adjoint-family-exhaustion}]
  By Corollary~\ref{prop:adjoint-fiber}, for each contributing class $[\sigma'_0]$ and each place $v$, the local Langlands parameter $\phi_{\sigma'_{0,v}}$ is a twist of $\phi_{\sigma'_v}$ or its dual.
  Suppose that $\phi_{\sigma'_v}$ is irreducible at some place $v \in S$.
  By Proposition~\ref{prop:local-transfers-adjoint-family}(2), none of the standard parameters in the transfer from $\SL_3$ contains $\mathbf{1}$ at the place $v$.
  This transfer is nonzero since its value under $w^\theta_{G,S}$ is $m_\Pi$.
  Every standard parameter in the transfer from $\rG_2$ contains $\mathbf{1}$ at the place $v$, whereas the twisted side of \eqref{eq:semilocal-separation} has only the standard parameter $\phi_{\Pi_v}$ there.
  Thus, by linear independence, $\phi_{\Pi_v}$ does not contain $\mathbf{1}$ and the transfer from $\rG_2$ vanishes.
  By Proposition~\ref{prop:local-basic-transfer}, we obtain $S^{\rG_2}_{\zeta, c', S} = 0$.

  Suppose now that $\phi_{\sigma'_v}$ is reducible at every place $v \in S$.
  For each twist class $[\sigma'_0]$ and each place $v \in S$, let $Q_{0, v}$ and $\tau_{0, v}$ be the parabolic subgroup and inducing representation of Proposition \ref{prop:local-transfers-adjoint-family} for $\sigma'_{0, v}$.
  By that proposition and \eqref{eq:semilocal-separation}, the transfer of the left hand side below is $I^{\widetilde{G}}_{\zeta, c', S}$.
  By Proposition \ref{prop:local-basic-transfer}, distinct tensor products of the characters $S^{\rG_2}_{\phi_v^{\rG_2}}$ have nonzero transfers with disjoint standard parameters.
  Hence, for some $a_S \in \C$, we have
  \begin{align*}
    S^{\rG_2}_{\zeta, c', S}
      + \sum_{[\sigma'_0]} \bigotimes_{v \in S} \tr I_{Q_{0, v}}^{\rG_2}(\tau_{0, v})
      = a_S \bigotimes_{v \in S} S^{\rG_2}_{\phi_v^{\rG_2}},
  \end{align*}
  where $\mathbf{1} \oplus (\Std_{\rG_2} \circ \phi_v^{\rG_2}) \simeq \phi_{\Pi_v}$ for each place $v \in S$.

  We apply $w_{\rG_2, S}$ to this equality.
  By Proposition~\ref{prop:Whittaker-transfer} and \eqref{eq:source-whittaker-count}, we obtain $a_S = m_\Pi$.
  The induced characters have nonnegative coefficients by Proposition~\ref{prop:local-transfers-adjoint-family}.
  Thus, every constituent of the cuspidal trace $S^{\rG_2}_{\zeta, c', S}$ occurs in $\bigotimes_{v \in S} S^{\rG_2}_{\phi_v^{\rG_2}}$.
  We compare coefficients in the basis of standard characters.
  The tempered packets are disjoint, and each non-tempered factor of this tensor product is already the character of an irreducible standard module by Proposition~\ref{prop:local-basic-transfer}.
  Thus, in the stable basis of Section~\ref{sec:generic-G2-SL3}, only this tensor product can occur in $S^{\rG_2}_{\zeta, c', S}$.
  Since $w_{\rG_2, S}$ takes the value $1$ on this tensor product and vanishes on $S^{\rG_2}_{\zeta, c', S}$ by \eqref{eq:source-whittaker-count}, it follows that $S^{\rG_2}_{\zeta, c', S} = 0$.

  For every other infinitesimal character $\zeta'$, both $I^{\widetilde{G}}_{\zeta', c', S}$ and $S^{\SL_3}_{\zeta', c', S}$ vanish.
  By \eqref{eq:semilocal-separation} and the injectivity of transfer on the span of the stable characters in Proposition~\ref{prop:local-basic-transfer}, we obtain $S^{\rG_2}_{\zeta', c', S} = 0$.
  Since we may enlarge $S$, this proves the theorem.
\end{proof}

\begin{corollary}\label{cor:global-adjoint-character-sum}
  Let $\sigma'$ and $\Pi$ be as in Corollary~\ref{prop:adjoint-fiber}.
  Let $I^{\widetilde{G}}_{\disc, \Pi}$ be the sum of the twisted discrete traces on the twisted space $\widetilde{G}(\A_F)$ over all infinitesimal characters $\zeta$ and all Hecke--Satake families $c$ satisfying $\Std(c) = c(\Pi)$.
  Then, we have
  \begin{align*}
    I^{\widetilde{G}}_{\disc, \Pi} = \sum_{[\sigma'_0] \in \{[\sigma'], [(\sigma')^\vee]\}}
      \Trans_{\SL_3}^{\widetilde{G}, *}
      \biggl(\sum_{\sigma \subset \sigma'_0|_{\SL_3(\A_F)}} \tr \sigma \biggr).
  \end{align*}
\end{corollary}

\begin{proof}
  The $\rG_2$ term in \eqref{eq:semilocal-separation} vanishes by Theorem \ref{thm:adjoint-family-exhaustion}.
  By Corollary~\ref{prop:adjoint-fiber} and Lemma~\ref{lem:stable-packet-summands}, each distinct class in the fiber $\{[\sigma'], [(\sigma')^\vee]\}$ contributes its packet sum with coefficient $1$ for all sufficiently large $S$.
\end{proof}

\section{Local character identities for the adjoint lift}\label{sec:local-adjoint-identities}

Let $F$ be a finite extension of $\mathbf{Q}_p$ and let $\widetilde{G} = \PGSO_8 \rtimes \theta$.
Let $\tau = (M, \sigma, \widetilde{r})$ be a Whittaker-normalized elliptic triplet for $\widetilde{G}(F)$ with $M$ a proper Levi subgroup of $\PGSO_8$.
We use the notation $I^{\widetilde{G}}_\tau$ and $\Phi_\tau$ of Section~\ref{sec:elliptic-transfer-sl3} for its intertwining character and standard parameter.
We assume that $\mathbf{1} \not\subset \Phi_\tau$.
By \cite{takanashi2026endoscopicdescriptionlocallanglands}*{Proposition 11.2}, the triplet comes from $\SL_3$.
More precisely, these are the data in \cite{takanashi2026endoscopicdescriptionlocallanglands}*{Lemma 10.19} with $\chi_1 \neq 1$ and those in \cite{takanashi2026endoscopicdescriptionlocallanglands}*{Lemma 10.22}.

\begin{lemma}\label{lemma:Galois-cubic-lift-uniqueness}
  Let $\phi_1^{\SL_3}, \phi_2^{\SL_3}$ be discrete parameters for the group $\SL_3(F)$.
  Suppose that $\Ad \circ \phi_1^{\SL_3}$ contains a character $\omega$ of order $3$.
  If $\Ad' \circ \phi_1^{\SL_3}$ and $\Ad' \circ \phi_2^{\SL_3}$ are $\Spin_8(\mathbf{C})$-conjugate, then $\phi_1^{\SL_3}$ and $\phi_2^{\SL_3}$ are $\PGL_3(\mathbf{C})$-conjugate.
\end{lemma}

\begin{proof}
  Let $E/F$ be the cyclic cubic extension corresponding to the character $\omega$.
  We fix a generator $s$ of $\Gal(E/F)$.
  The irreducible $3$-dimensional lifts $\phi_i^{\GL_3}$ of $\phi_i^{\SL_3}$ given by \cite{Labesse1985-CohomologieLGroupes}*{Th\'eor\`eme 8.1} are fixed by twisting by $\omega$, since it occurs in both adjoints.
  Hence, we obtain $\phi_i^{\GL_3} = I_E^F(\chi_i)$.
  For the characters $\eta_i = \chi_i/\chi_i^s$, we have
  \begin{align}
    \Ad \circ \phi_i^{\GL_3} \simeq \omega \oplus \omega^{-1} \oplus I_E^F(\eta_i) \oplus I_E^F(\eta_i^{-1}). \label{eq:cyclic-adjoint}
  \end{align}

  By the character calculation as in \cite{Lapid1999-SomeResultsMultiplicitiesSLn}*{Section 5.1(3), (4) and (6)} applied to $E^\times$, the equality of adjoints gives $\eta_2 = (\eta_1^{s^j})^\epsilon$ for some $j$ and $\epsilon = \pm 1$.
  Thus, the parameter $\phi_2^{\SL_3}$ is conjugate to $\phi_1^{\SL_3}$ or its dual.

  If $\phi_1^{\SL_3}$ is not conjugate to its dual, then $\eta_1^2 \neq 1$, since otherwise $\chi_1^2$ would extend to $W_F$.
  The $s$-orbits of $\eta_1$ and $\eta_1^{-1}$ are then disjoint since $s$ has odd order.
  Thus, the summands in \eqref{eq:cyclic-adjoint} occur in inequivalent dual pairs, so their orthogonal centralizer has determinant $1$.
  The outer automorphism $X \mapsto -X^t$ for the dual parameter has determinant $-1$ on $\mathfrak{sl}_3$.
  Hence, the dual is excluded by the given $\Spin_8(\C)$-conjugacy, which projects to $\SO_8(\C)$.
\end{proof}

The triplet $\tau$ determines an endoscopic discrete parameter $\phi^{\SL_3}$ with $\Ad' \circ \phi^{\SL_3} = \iota_M^{\PGSO_8} \circ \phi^M_\sigma$.
It is unique up to $\PGL_3(\C)$-conjugacy by Lemma \ref{lemma:Galois-cubic-lift-uniqueness}.

\begin{theorem}\label{theorem:weak-intertwining-relation}
  For some parameter $\phi_0^{\SL_3} \in \{\phi^{\SL_3}, (\phi^{\SL_3})^\vee\}$ and all matching test functions, we have
  \begin{align*}
    I^{\widetilde{G}}_\tau(f^{\widetilde{G}})
      = S^{\SL_3}_{\phi_0^{\SL_3}}(f^{\widetilde{G}}_{\SL_3}).
  \end{align*}
\end{theorem}

\subsection{Proof of the weak intertwining relation}\label{sec:global-weak-lir}

\begin{lemma}\label{prop:cyclic-cubic-adjoint-fiber}
  Let $F$ be a number field.
  Let $\sigma'_1, \sigma'_2$ be unitary cuspidal representations of $\GL_3(\A_F)$ with the same weak adjoint lift $\Pi$.
  If $\Pi$ has a character as an isobaric summand, then $\sigma'_2$ is a Hecke twist of $\sigma'_1$ or $(\sigma'_1)^\vee$.
\end{lemma}

\begin{proof}
  We choose a character $\omega$ occurring as an isobaric summand of $\Pi$.
  By \eqref{eq:adjoint-character-self-twist}, $\omega$ has order $3$ and fixes both $\sigma'_i$.
  For the cyclic cubic extension $L/F$ defined by $\omega$, we may write $\sigma'_i = \mathrm{AI}_{L/F}(\chi_i)$ by \cite{Henniart2012-InductionAutomorpheGlobale}*{Section 2.7, Proposition}.

  We fix a generator $s$ of $\Gal(L/F)$ and put $\eta_i = \chi_i/\chi_i^s$.
  We apply \eqref{eq:cyclic-adjoint} at the unramified places and take base change to $L$.
  By Jacquet--Shalika's theorem \cite{JacquetShalika1981-EulerProductsII}*{Theorem 4.4}, we have $\eta_2 = (\eta_1^{s^j})^\epsilon$ for some $j$ and $\epsilon = \pm 1$.
  Thus, the character $\chi_2/(\chi_1^{s^j})^\epsilon$ is invariant and descends to $F$ \cite{ArthurClozel1989-SimpleAlgebrasBaseChangeAdvancedTheory}*{Chap. III, Theorem 4.2(d)}.
  Taking automorphic induction gives the assertion.
\end{proof}

We return to the local field $F$, the elliptic triplet $\tau$ and the parameter $\phi^{\SL_3}$ of Theorem \ref{theorem:weak-intertwining-relation}.
As in the proof of Lemma~\ref{lemma:Galois-cubic-lift-uniqueness}, we choose a cyclic cubic extension $E/F$ and a unitary character $\chi$ of $E^\times$ such that $I_E^F(\chi)$ is a lift of $\phi^{\SL_3}$.
Let $k$ be a totally imaginary number field with completions $F$ at the places $v_1$ and $v_2$ and $\mathbf{Q}_2$ at the place $u$, all three places distinct.
To construct $k$, we choose separable polynomials of the same even degree with the prescribed factors at each relevant rational prime.
By weak approximation, we can also require the global polynomial to have no real roots and to be Eisenstein at a further prime.
Krasner's lemma \cite{Serre1979-LocalFields}*{Chap. II, Section 2, Exercises 1--2} gives the prescribed completions.

By the Grunwald--Wang theorem \cite{NeukirchSchmidtWingberg2008-CohomologyNumberFields}*{Theorem 9.2.8 and its proof}, we choose a cubic Hecke character $\omega$ of $k$ restricting to the same character defining $E/F$ at the places $v_1$ and $v_2$ and to an unramified cubic character at the place $u$.
Let $K/k$ be the cyclic cubic extension corresponding to this character.
We choose a generator $s$ of $\Gal(K/k)$.

By \cite{Takanashi2025-NoteSauvageotDensityPrinciple}*{Corollary 8.3}, there is a unitary Hecke character $\xi$ of $K$ restricting on the units above the places $v_1$ and $v_2$ to $\chi$ and above the place $u$ to the inflation of a character of order $7$ of $\mathbf{F}_8^\times$.
We may take $\xi$ unramified at the other finite places.
For $i = 1, 2$, let $w_i$ be the place of $K$ above $v_i$.
Under the identification $K_{w_i} = E$, the character $\xi_{w_i} / \chi$ is unramified.
Thus, it is the pullback by the norm of an unramified character of $F^\times$.

Let $\sigma' = \mathrm{AI}_{K/k}(\xi)$ and $\sigma'_0 = \mathrm{AI}_{K/k}(\xi / \xi^s)$.
Let $\phi_v^{\SL_3}$ be the projection of $\phi_{\sigma'_v}$ to $\PGL_3(\C)$.
By \cite{Henniart2012-InductionAutomorpheGlobale}*{Section 1.12 and Theorem 5}, $\phi_{v_i}^{\SL_3}$ is conjugate to $\phi^{\SL_3}$ for $i = 1, 2$, with the same action of $s$ on $E$.
We use the global additive character obtained by trace from $\mathbf{Q}$.
The restrictions of $\sigma'_v$ and $(\sigma'_v)^\vee$ to $\SL_3(k_v)$ have stable packet characters $S^{\SL_3}_{\phi_v^{\SL_3}}$ and $S^{\SL_3}_{(\phi_v^{\SL_3})^\vee}$, respectively.

\begin{proposition}\label{prop:cyclic-stable-contribution}
  The representations $\sigma'$ and $\sigma'_0$ are cuspidal.
  The weak adjoint lift of $\sigma'$ is
  \begin{align*}
    \Pi = \omega \boxplus \omega^{-1} \boxplus \sigma'_0 \boxplus (\sigma'_0)^\vee.
  \end{align*}
  The stable $\SL_3$ contribution at the standard parameter $\Pi$ is
  \begin{align}
    \frac{1}{3}\left(\bigotimes'_v S^{\SL_3}_{\phi_v^{\SL_3}}
      + \bigotimes'_v S^{\SL_3}_{(\phi_v^{\SL_3})^\vee}\right). \label{eq:SL3-cubic-comparison}
  \end{align}
\end{proposition}

\begin{proof}
  Let $w$ be the place of $K$ above $u$.
  We choose a generator of the character group of $\mathbf{F}_8^\times$ so that the restrictions of $\xi_w$ and its conjugates to the inertia subgroup of $W_{K_w}$ have exponents $1, 2, 4$ modulo $7$.
  Their inverses have exponents $6, 5, 3$.
  Since $1 - s$ acts invertibly on this character group, the two orbits for $\xi_w / \xi_w^s$ and its inverse are also distinct.
  Thus, both inductions are cuspidal, $\sigma'_{0, u} \not\simeq (\sigma'_{0, u})^\vee$, and $\sigma'_u$ is not a twist of its dual.
  This is case (a) of \cite{Gan2026-TrialityAdjointLiftingGL3}*{Theorem 8.2}.

  Lemma \ref{prop:cyclic-cubic-adjoint-fiber} gives the two distinct classes $[\sigma']$ and $[(\sigma')^\vee]$.
  For each class, the global multiplicity of the corresponding $L$-packet is $1$ by Lapid's theorem \cite{Lapid1999-SomeResultsMultiplicitiesSLn}*{Theorem 5}.
  By \cite{KottwitzShelstad1999-FoundationsTwistedEndoscopy}*{Theorem 5.1.D(1)} and \cite{HiragaSaito2012-OnLpacketsInnerFormsSLn}*{Theorem 14.1}, each product of stable packet characters occurs with coefficient $1/3$, proving \eqref{eq:SL3-cubic-comparison}.
\end{proof}

\begin{proof}[Proof of Theorem \ref{theorem:weak-intertwining-relation}]
  Let $P$ be the standard parabolic subgroup with Levi component $M$ in the triplet $\tau = (M, \sigma, \widetilde r)$.
  We write $\widetilde{\PGSO_8} = \widetilde G$.
  As in \cite{takanashi2026endoscopicdescriptionlocallanglands}*{proof of Theorem 27.1}, we put
  \begin{align*}
    I^{\widetilde{G}}_\tau(f)
    = I^{\widetilde{\PGSO_8}}_{P, \widetilde r}(\sigma)(f)
    = \tr\bigl(R_P(\widetilde r, \sigma, \psi_F)I_P(\sigma)(f)\bigr),
  \end{align*}
  where $R_P(\widetilde r, \sigma, \psi_F)$ is the Whittaker-normalized intertwining operator.

  We use the comparison in \cite{takanashi2026endoscopicdescriptionlocallanglands}*{proof of Theorem 27.1, (27.1)} at the places $v_1$ and $v_2$.
  For the Hecke--Satake family $c(\Pi)$, the only contributing Levi subgroup is $(\GL_3 \times \GL_1^2)/\GL_1$.
  Each of the two Weyl orbits of inducing data has Weyl coefficient $1/3$ \cite{takanashi2026endoscopicdescriptionlocallanglands}*{Lemmas 10.11 and 10.19, Remark 10.18}.

  The local data agree at the places $v_1$ and $v_2$.
  One orbit gives $\tau$ at both places by \eqref{eq:cyclic-adjoint} and \cite{takanashi2026endoscopicdescriptionlocallanglands}*{Lemma 10.19, Remark 10.20 and Lemmas 10.21--10.22}.
  In the toral case, dualizing $\sigma'_{0, v_i}$ inverts three coordinates and exchanges the two orbits of the eight distinct weights under even signed permutations.

  At the place $u$, the two orbits give inequivalent triplets since $\sigma'_{0, u} \not\simeq (\sigma'_{0, u})^\vee$ and $\omega_u \ne \omega_u^{-1}$.
  By elliptic orthogonality, Lemma \ref{lemma:SL3-span-stable-elliptic-without-trivial} and simultaneous cuspidal transfer \cite{MoeglinWaldspurger2016-StabilisationFormuleTracesTordue1}*{I.4.11 and I.4.17}, we choose a cuspidal test function $f_u$ separating the two local intertwining characters, with vanishing transfers to $\rG_2$ and $\SO_4$.
  On the test function $f_u$, the character of the orbit giving $\tau$ at the places $v_1$ and $v_2$ takes the value $1$, and the other takes the value $0$.

  At the remaining places, we choose test functions on which the intertwining characters for this orbit are nonzero, taking spherical units almost everywhere.
  Its global intertwining operator is unitary, so its coefficient is nonzero.
  Thus, by \eqref{eq:SL3-cubic-comparison}, there exist $a, b \in \C$ such that
  \begin{align*}
    (I^{\widetilde G}_\tau)^{\otimes 2}
    = a (I^{\widetilde G}_{\phi^{\SL_3}})^{\otimes 2}
    + b (I^{\widetilde G}_{(\phi^{\SL_3})^\vee})^{\otimes 2}.
  \end{align*}

  By the Whittaker normalization of $R_P(\widetilde r, \sigma, \psi_F)$ and Proposition~\ref{prop:Whittaker-transfer}, the value of $w_G^\theta$ on each of the three local distributions is $1$.
  We apply $w_G^\theta$ at both places $v_1$ and $v_2$ to obtain $a + b = 1$.
  If the two transfers are linearly independent, then the tensor on the right has rank $1$ only if $ab = 0$.
  If they are dependent, their Whittaker values show that they are equal, and we may take $(a, b) = (1, 0)$.
  Applying $w_G^\theta$ at the place $v_2$ gives the assertion.
\end{proof}

\subsection{Discrete series character identities}

By \cite{takanashi2026endoscopicdescriptionlocallanglands}*{Proposition 11.2}, the elliptic triplets $\tau$ from proper Levi subgroups with $\mathbf{1} \not\subset \Phi_\tau$ come from endoscopic discrete parameters of $\SL_3$.
For a stable discrete parameter $\phi^{\SL_3}$ as in Section~\ref{sec:elliptic-transfer-sl3}, the transfer $I^{\widetilde{G}}_{\phi^{\SL_3}}$ is orthogonal to these $I^{\widetilde{G}}_\tau$ by Theorem~\ref{theorem:weak-intertwining-relation}.
Thus, it is a linear combination of twisted discrete series characters by Lemma~\ref{lemma:SL3-span-stable-elliptic-without-trivial}.

\begin{theorem}\label{theorem:weak-ECR-discrete}
  Let $\phi^{\SL_3}$ be a stable discrete $L$-parameter of $\SL_3(F)$.
  Suppose that $\Ad \circ \phi^{\SL_3}$ is as in one of Cases 1--6 of Section~\ref{sec:local-triality-classification}.
  Then, there exists a triality-invariant generic discrete series representation $\pi$ of $\PGSO_8(F)$ with $\Std_{\PGSO_8} \circ \phi_\pi^{KS} \simeq \Ad \circ \phi^{\SL_3}$.
  For matching test functions, its Whittaker-normalized extension $\widetilde{\pi}$ satisfies
  \begin{align*}
    \tr \widetilde{\pi}(f^{\PGSO_8 \rtimes \theta})
      = S^{\SL_3}_{\phi^{\SL_3}}(f^{\PGSO_8 \rtimes \theta}_{\SL_3}).
  \end{align*}
  Every triality-invariant representation with standard parameter $\Ad \circ \phi^{\SL_3}$ is obtained in this way from $\phi^{\SL_3}$ or $(\phi^{\SL_3})^\vee$.
\end{theorem}

We first globalize the local Galois extension.

\begin{proposition}\label{prop:marked-Galois-globalization}
  Let $L/k$ be a finite Galois extension of $p$-adic fields.
  Let $G$ be a finite group with a fixed embedding $\Gal(L/k) \hookrightarrow G$.
  Then, for every integer $r \geq 1$, there exist a totally imaginary number field $F$, a Galois extension $M/F$ with $\Gal(M/F) \simeq G$, and distinct places $v_1, \ldots, v_r$ of $F$ with the following property.
  For each $i$, there is a place $w_i$ of $M$ above $v_i$ such that $M_{w_i}/F_{v_i} \simeq L/k$ with the prescribed inclusion of the decomposition group.
  If the local image lies in a normal subgroup $H$ of $G$, each place $v_i$ splits completely in $M^H/F$.
\end{proposition}

\begin{proof}
  By weak approximation and Krasner's lemma \cite{Serre1979-LocalFields}*{Chap. II, Section 2, Exercises 1--2}, we can choose a totally imaginary number field $E$ with $r$ completions isomorphic to $k$.
  We apply \cite{Calegari2012-EvenGaloisII}*{Proposition 3.2} with the given inclusion at these places.
  They split completely in $F/E$, and their decomposition groups have trivial image in $G/H$ in the last assertion.
\end{proof}

\begin{proposition}\label{prop:marked-adjoint-source}
  Let $\phi^{\SL_3}$ be as in Theorem \ref{theorem:weak-ECR-discrete} over a $p$-adic field $k$.
  There are a totally imaginary number field $F$, three distinct places $v_i$ with $F_{v_i} \simeq k$, and a cuspidal representation $\sigma'$ of $\GL_3(\A_F)$ whose weak adjoint lift $\Pi$ is a generic elliptic standard parameter containing no character as an isobaric summand.
  At each of the three places $v_i$, the projection of $\phi_{\sigma'_{v_i}}$ to $\PGL_3(\C)$ is conjugate to $\phi^{\SL_3}$, and $\phi_{\Pi_{v_i}} \simeq \Ad \circ \phi^{\SL_3}$.
\end{proposition}

We prove Proposition~\ref{prop:marked-adjoint-source} in the following three lemmas according to the cases of Section~\ref{sec:local-triality-classification}.

\begin{lemma}\label{lem:marked-steinberg}
  Proposition~\ref{prop:marked-adjoint-source} holds in Case 4.
\end{lemma}

\begin{proof}
  We globalize the Steinberg representation of $\PGL_2(k)$ over a totally real field by \cite{Shin2012-AutomorphicPlancherelDensityTheorem}*{Theorem 5.8} and take its base change $\Pi^{\GL_2}$ to a totally imaginary biquadratic extension split at the prescribed place.
  The four components above this place are Steinberg by \cite{ArthurClozel1989-SimpleAlgebrasBaseChangeAdvancedTheory}*{Chap. III, Theorem 5.1}.
  We take $\sigma' = \Ad(\Pi^{\GL_2})$ and choose three of these places.
  The local identities follow from Theorem~\ref{theorem:explicit-adjoint-lifting}(1).
\end{proof}

For the remaining cases, we choose a $3$-dimensional lift $\phi^{\GL_3}$ of $\phi^{\SL_3}$.
When the Deligne $\SL_2$ acts trivially, an unramified twist makes $\phi^{\GL_3}$ finite, since the inertia subgroup has finite image and some power of a Frobenius element acts by a scalar.

\begin{lemma}\label{lem:marked-non-galois}
  Proposition~\ref{prop:marked-adjoint-source} holds in Cases 2 and 3.
\end{lemma}

\begin{proof}
  By Lemmas~\ref{lem:2-3-3-local} and~\ref{lem:2-6-local}, the degree-$2$ summand $\phi_1$ of $\Ad \circ \phi^{\GL_3}$ has image isomorphic to $S_3$.
  The Deligne $\SL_2$ acts trivially.
  After the unramified twist above, let $L/k$ be the finite Galois extension defined by $\phi^{\GL_3}$ and let $G = \phi^{\GL_3}(W_k)$.
  We take $G_0 = \ker(\det \phi_1)$ in $G$.
  Then, $\phi_1|_{G_0} \simeq \chi \oplus \chi^{-1}$ for a character $\chi$ of order $3$, and $\phi^{\GL_3}|_{G_0}$ is irreducible by Clifford theory \cite{Serre1977-LinearRepresentationsFiniteGroups}*{Section 8.1, Proposition 24}.

  Since $\chi$ occurs in $(\Ad \circ \phi^{\GL_3})|_{G_0}$, we choose a nonzero endomorphism $A$ such that
  \begin{align*}
    \phi^{\GL_3}(g) A \phi^{\GL_3}(g)^{-1} = \chi(g) A \qquad (g \in G_0).
  \end{align*}
  By irreducibility, $A$ is invertible and $A^3$ is scalar.
  Thus, $A$ has three distinct eigenvalues and $G_0$ permutes the eigenlines cyclically.
  Each element of $G \setminus G_0$ interchanges $\chi$ and $\chi^{-1}$ and hence takes $A$ to a scalar multiple of $A^{-1}$ by Schur's lemma.
  It therefore acts on the three eigenlines by a transposition.
  Thus, the stabilizer $H$ of one eigenline is a nonnormal subgroup of index $3$ in $G$.
  For the character $\lambda$ of $H$ on this line, the representation of $G$ induced from $\lambda$ is isomorphic to $\phi^{\GL_3}$.

  We apply Proposition \ref{prop:marked-Galois-globalization} to the isomorphism $\Gal(L/k) \simeq G$ induced by $\phi^{\GL_3}$.
  Then, we obtain a Galois extension $M/F$ with $\Gal(M/F) \simeq G$ and $\Gal(M_{w_i}/F_{v_i}) = G$ under this identification for $1 \leq i \leq 3$.
  Let $E = M^H$, so that $E/F$ is a non-Galois cubic extension.
  By class field theory \cite{NeukirchSchmidtWingberg2008-CohomologyNumberFields}*{Theorem 8.1.23}, $\lambda$ gives a Hecke character of $E$ through $\Gal(M/E) = H$.
  Since the decomposition group at each place $w_i$ is $G$, the restriction of $I_E^F(\lambda)$ to $W_{F_{v_i}}$ is isomorphic to $\phi^{\GL_3}$.
  Thus, $\sigma' = \mathrm{AI}_{E/F}(\lambda)$ is cuspidal by \cite{JacquetPiatetskiShapiroShalika1979-AutomorphicFormsGL3II}*{Theorem 14.2, pp.~253--255}, and Proposition~\ref{prop:non-galois-adjoint-compatibility} gives the assertion.
\end{proof}

\begin{lemma}\label{lem:marked-heisenberg-weil}
  Proposition~\ref{prop:marked-adjoint-source} holds in Cases 1, 5 and 6.
\end{lemma}

\begin{proof}
  In Cases 1, 5 and 6, the projective image is $W \rtimes (\Z/2\Z)$, $W \rtimes (\Z/4\Z)$ or $W \rtimes Q_8$, respectively, where $W = \F_3^2$ and the three complements lie in the normal quaternion subgroup of $\SL_2(\mathbf{F}_3)$.
  The restriction of $\Ad \circ \phi^{\GL_3}$ to $W$ is the sum of its eight nontrivial characters.
  Hence, the endomorphisms commuting with the lifts of $W$ in $\phi^{\GL_3}$ are scalar, and these lifts act irreducibly.

  By the Stone--von Neumann theorem and the description of the normalizer in the proof of Lemma~\ref{lem:projective-image-adjoint}, the image is contained in $\mu_m \cdot \omega(H(W) \rtimes Q_8)$ for some integer $m \in \Z_{\geq 1}$.
  Here $\omega$ is the Heisenberg--Weil representation for the given central character.
  We apply Proposition~\ref{prop:marked-Galois-globalization} at three places with global group $\mu_m \cdot \omega(H(W) \rtimes \SL_2(\mathbf{F}_3))$ and write $\rho$ for its defining representation.
  By \cite{wang2026strongartinconjecturegeneralized}*{Theorem 1.1}, the representation $\rho$ corresponds almost everywhere to a cuspidal representation $\sigma'$ of $\GL_3(\A_F)$.

  The three places $v_i$ split in the cubic subextension $K/F$ corresponding to $\SL_2(\mathbf{F}_3)/Q_8$.
  A nontrivial character of $\Gal(K/F)$ cannot fix $\rho$, since $\rho|_{W_K}$ is irreducible and any intertwining operator would be scalar.
  By the Chebotarev density theorem \cite{NeukirchSchmidtWingberg2008-CohomologyNumberFields}*{Theorem 9.1.3}, it cannot fix $\sigma'$ either, so the base change $\sigma'_K$ is cuspidal by \cite{ArthurClozel1989-SimpleAlgebrasBaseChangeAdvancedTheory}*{Chap. III, Theorem 4.2}.

  By the unramified identities and Jacquet--Shalika's theorem \cite{JacquetShalika1981-EulerProductsII}*{Theorem 4.4}, $\Pi_K$ is the weak adjoint lift of $\sigma'_K$.
  By Proposition~\ref{prop:finite-image-local-compatibility} and the proof of Theorem~\ref{theorem:explicit-adjoint-lifting}(2) over $K$, we obtain the two local identities and the cuspidality of $\Pi_K$, hence of $\Pi$.
  Since the three places split in $K/F$, the identities hold over $F$ by \cite{ArthurClozel1989-SimpleAlgebrasBaseChangeAdvancedTheory}*{Chap. III, Theorem 5.1}.
\end{proof}

\begin{proposition}\label{prop:three-place-character-separation}
  Let $\sigma'$ and $\Pi$ be as in Corollary~\ref{prop:adjoint-fiber}.
  Suppose that $\sigma'$ has the same projective parameter $\phi^{\SL_3}$ at three finite places $v_1, v_2, v_3$ with completions isomorphic to a fixed $p$-adic field $k$, and that $\Pi$ has parameter $\Ad \circ \phi^{\SL_3}$ there.
  Suppose that $\Ad \circ \phi^{\SL_3}$ is tempered and that all triality-invariant representations with this standard parameter are generic.
  For each class $[\sigma'_0]$ in the fiber over $\Pi$, let $\eta$ be its projective parameter at these places.
  The transfer of $S^{\SL_3}_\eta$ is the Whittaker-normalized twisted character of a single triality-invariant representation with standard parameter $\Ad \circ \phi^{\SL_3}$.
  Every such representation occurs in this way.
\end{proposition}

\begin{proof}
  We use the additive character obtained by trace from $\mathbf{Q}$, so the three local Whittaker normalizations agree.
  We take a sufficiently large finite set $S$ containing the archimedean places and the three places $v_1, v_2, v_3$.
  We apply Corollary~\ref{cor:global-adjoint-character-sum} with spherical units outside $S$ and take the Whittaker functionals at the places in $S \setminus \{v_1, v_2, v_3\}$.
  Each class in the fiber contributes $(I^{\widetilde{G}}_\eta)^{\otimes 3}$, where $\eta = \phi^{\SL_3}$ or $(\phi^{\SL_3})^\vee$.
  Each representation contributing on the twisted side is generic at the three prescribed places by assumption.

  By Proposition~\ref{prop:triality-uniqueness}, the sum on the twisted side runs over at most one rational $\iota$-orbit.
  By the local assertion of the same proposition, the generic triality-invariant representations with the prescribed standard parameter form at most one local $\iota$-orbit.

  Thus, at the three places, we have
  \begin{align*}
    \sum_{[\sigma'_0]} (I^{\widetilde{G}}_{\eta_{\sigma'_0}})^{\otimes 3}
      = \sum_{\pi^{\PGSO_8}} \tr(M_\theta|_{\cM_{\pi^{\PGSO_8}}})\,
      \bigotimes_{i = 1}^3 \tr \widetilde{\pi}^{\PGSO_8}_{v_i},
  \end{align*}
  where $\eta_{\sigma'_0}$ is the projective parameter of $\sigma'_0$ at the prescribed places and $\widetilde{\pi}^{\PGSO_8}_{v_i}$ denotes the Whittaker-normalized extension of $\pi^{\PGSO_8}_{v_i}$.

  We fix $\eta$ among the contributing parameters.
  There are at most two distributions $I^{\widetilde{G}}_{\eta_{\sigma'_0}}$ on the left.
  By Proposition~\ref{prop:Whittaker-transfer}, the value of $w_G^\theta$ on each of these distributions is $1$.
  Hence, if two of them are proportional, they are equal.
  At the place $v_3$, we choose a linear functional on the space of distributions that takes value $1$ on $I^{\widetilde{G}}_\eta$ and that vanishes on the other transfer if it is linearly independent.

  The resulting identity expresses a nonzero multiple of $(I^{\widetilde{G}}_\eta)^{\otimes 2}$ as a linear combination of at most two products of twisted characters.
  By applying the Whittaker functional at the place $v_2$ on both sides, we see that $I^{\widetilde{G}}_\eta$ lies in the span of the local twisted characters.
  If at least two of its coefficients were nonzero, its tensor square would have at least four nonzero coefficients in the basis of character products.
  Thus, $I^{\widetilde{G}}_\eta$ is a multiple of one twisted character, and applying $w_G^\theta$ gives coefficient $1$.
  We apply the Whittaker functionals at the places $v_2$ and $v_3$ to the original identity.
  We apply the Whittaker functional also at the place $v_1$ and obtain $m_\Pi$ as the sum of the coefficients on the right.
  If the local orbit at the place $v_1$ has two members, then $\pi_{v_1} \not\simeq \iota\pi_{v_1}$ for each contributing $\pi$, so $|[\pi]_\iota| = 2$.
  By Proposition~\ref{prop:triality-bound}, each class then contributes at most $m_\Pi/2$ in absolute value.
  Thus, in this case both classes occur and their components at the place $v_1$ exhaust the local orbit.
  The assertion follows by linear independence of twisted characters.
\end{proof}

\begin{proof}[Proof of Theorem \ref{theorem:weak-ECR-discrete}]
  Let $\sigma'$ be the cuspidal representation constructed in Proposition \ref{prop:marked-adjoint-source}, and let $\Pi = \Ad(\sigma')$.
  All triality-invariant representations with standard parameter $\Ad \circ \phi^{\SL_3}$ are generic by Proposition~\ref{proposition:triality-stable-generic}.
  By Corollary~\ref{prop:adjoint-fiber}, the projective parameters at the three places are $\phi^{\SL_3}$ or $(\phi^{\SL_3})^\vee$.
  Thus, Proposition~\ref{prop:three-place-character-separation} gives both assertions.
\end{proof}

\subsection{Local parameters of the weak adjoint lift}

\begin{lemma}\label{lem:local-adjoint-standard-parameter}
  Let $\phi^{\GL_3}$ be the parameter of a unitary generic representation of $\GL_3(k)$ over a local field $k$ of characteristic $0$, and let $\phi^{\SL_3}$ be its projection to $\PGL_3(\C)$.
  Every twisted standard character in the transfer of $S^{\SL_3}_{\phi^{\SL_3}}$ to the twisted space $\widetilde{G}(k)$ has standard parameter $\Ad \circ \phi^{\GL_3}$.
\end{lemma}

\begin{proof}
  The compatibility with normalized induction and Proposition \ref{prop:local-basic-transfer} prove the assertion for a reducible parameter $\phi^{\GL_3}$ and hence at every archimedean place.

  Suppose that $\phi^{\GL_3}$ is irreducible.
  Then, $k$ is non-archimedean and $\phi^{\SL_3}$ is discrete and tempered.
  By Lemma \ref{lemma:SL3-span-stable-elliptic-without-trivial}, the transfer is a sum of elliptic intertwining characters $I^{\widetilde{G}}_\tau$ whose standard parameters $\Phi_\tau$ do not contain $\mathbf{1}$.
  For a proper Levi subgroup, Theorem \ref{theorem:weak-intertwining-relation} identifies $I^{\widetilde{G}}_\tau$ with the transfer of $S^{\SL_3}_\eta$ for a parameter $\eta$ with $\Ad \circ \eta = \Phi_\tau$, since $\Ad \circ \eta^\vee \simeq \Ad \circ \eta$.

  For a discrete series parameter, the classification in Section \ref{sec:local-triality-classification} gives $\Phi_\tau = \Ad \circ \eta$ in Cases 1--6.
  The projective centralizer of $\eta$ is trivial, since any nontrivial element gives a nontrivial self-twist of a $3$-dimensional lift.
  Thus, $\eta$ is stable, and the last assertion of Theorem \ref{theorem:weak-ECR-discrete} identifies this term, up to scalar, with the transfer from $\eta$ or $\eta^\vee$.
  The stable packet characters of distinct discrete parameters of $\SL_3(k)$ are orthogonal for the elliptic inner product, which transfer preserves \cite{takanashi2026endoscopicdescriptionlocallanglands}*{Proposition 15.1}.
  Thus, if $I^{\widetilde{G}}_\tau$ has nonzero coefficient, $\phi^{\SL_3}$ is conjugate to $\eta$ or $\eta^\vee$.
  In either case, we have $\Phi_\tau \simeq \Ad \circ \phi^{\GL_3}$.
\end{proof}

\begin{corollary}\label{cor:local-global-adjoint}
  Let $F$ be a number field and let $\Pi$ be the weak adjoint lift of a unitary cuspidal representation $\sigma'$ of $\GL_3(\A_F)$.
  At every place $v$ of $F$ we have
  \begin{align*}
    \phi_{\Pi_v} \simeq \Ad \circ \phi_{\sigma'_v}.
  \end{align*}
\end{corollary}

\begin{proof}
  If $\Pi$ has a character as an isobaric summand, \eqref{eq:adjoint-character-self-twist} and cyclic automorphic induction \cite{ArthurClozel1989-SimpleAlgebrasBaseChangeAdvancedTheory}*{Chap. III, Theorem 4.2(b), (e) and Section 6} give $\sigma' = \mathrm{AI}_{E/F}(\chi)$ for a cyclic cubic extension $E/F$.
  Formula \eqref{eq:cyclic-adjoint} at unramified places determines $\Pi$ by Jacquet--Shalika's theorem \cite{JacquetShalika1981-EulerProductsII}*{Theorem 4.4}.
  The same formula holds at every place by local compatibility of cyclic automorphic induction \cite{Henniart2012-InductionAutomorpheGlobale}*{Section 1.12, Theorem 5 and the remark in Section 3.7}.

  Otherwise, $\Pi$ is a generic elliptic standard parameter by \eqref{eq:adjoint-character-self-twist} and Theorem~\ref{theorem:weak-lift}.
  We take $S$ containing the place $v$ and all ramified and archimedean places.
  We apply the Whittaker functionals at the places in $S \setminus \{v\}$ to the identity in Corollary~\ref{cor:global-adjoint-character-sum} with spherical units outside $S$.
  By Proposition~\ref{prop:Whittaker-transfer} and Lemma~\ref{lem:stable-packet-summands}, each distinct class contributes the transfer of its stable packet character at the place $v$ with coefficient $1$.
  Since $\Ad \circ \phi_{\sigma'_v} \simeq \Ad \circ \phi_{(\sigma'_v)^\vee}$, all these transfers have standard parameter $\Ad \circ \phi_{\sigma'_v}$ by Lemma~\ref{lem:local-adjoint-standard-parameter}.
  Their sum is nonzero since its value under $w_G^\theta$ is the number of classes.
  By Proposition~\ref{prop:local-basic-transfer}, all terms on the twisted side have standard parameter $\phi_{\Pi_v}$, so $\phi_{\Pi_v} \simeq \Ad \circ \phi_{\sigma'_v}$.
\end{proof}

\section{Fibers of adjoint lifting for \texorpdfstring{$\GL_3$}{GL3}}\label{sec:adjoint-fibers-multiplicities}

\begin{corollary}\label{cor:global-adjoint-fibers-multiplicity}
  Let $F$ be a number field and let $\sigma'$ be a unitary cuspidal representation of $\GL_3(\A_F)$.
  The fiber of the weak adjoint lift over $\Pi = \Ad(\sigma')$ is $\{[\sigma'], [(\sigma')^\vee]\}$.
\end{corollary}

\begin{proof}
  By the unramified identity, a representation, its twists and its contragredient have the same weak adjoint lift.
  If $\Pi$ has a character as an isobaric summand, Lemma \ref{prop:cyclic-cubic-adjoint-fiber} gives the converse.

  Suppose that $\Pi$ has no character as an isobaric summand.
  Then, $\Pi$ is a generic elliptic standard parameter by \cite{Gan2026-TrialityAdjointLiftingGL3}*{Theorem 1.3}.
  Thus, Corollary~\ref{prop:adjoint-fiber} gives the assertion.
\end{proof}

\begin{corollary}\label{cor:stable-multiplicity-bound}
  Let $\sigma'$ be as in Corollary \ref{cor:global-adjoint-fibers-multiplicity}.
  Let $\sigma$ be a member of the global $L$-packet of $\sigma'$ occurring in the cuspidal spectrum.
  We have
  \begin{align*}
    1 \leq m_{\cusp}(\sigma) \leq \cM(\sigma') \leq 2,
  \end{align*}
  where $\cM(\sigma')$ is Lapid's global multiplicity of the $L$-packet of $\sigma'$.
  Both multiplicities are $1$ if $\sigma'$ is essentially self-dual.
  Otherwise, $m_{\cusp}(\sigma) = 2$ precisely when $\sigma'_v$ is essentially self-dual at every place $v$, and $\cM(\sigma') = 2$ precisely when this holds at almost every place $v$.
\end{corollary}

\begin{proof}
  By \cite{Lapid1999-SomeResultsMultiplicitiesSLn}*{Section 2.1(8)--(9)}, $m_{\cusp}(\sigma)$ counts the global twist classes in the set of representations locally twist equivalent to $\sigma'$ everywhere, and $\cM(\sigma')$ counts those locally twist equivalent to $\sigma'$ almost everywhere.
  All these classes have weak adjoint lift $\Pi$ by Jacquet--Shalika's theorem \cite{JacquetShalika1981-EulerProductsII}*{Theorem 4.4}.
  The assertion follows from Corollary \ref{cor:global-adjoint-fibers-multiplicity}.
\end{proof}

\section{Examples}\label{sec:multiplicity-examples}

\subsection{Cuspidal multiplicities for \texorpdfstring{$\SL_3$}{SL3}}

We use the notation of Corollary~\ref{cor:stable-multiplicity-bound}.
If $\sigma'$ has a nontrivial self-twist, it is automorphically induced from a Hecke character of a cyclic cubic extension by \cite{ArthurClozel1989-SimpleAlgebrasBaseChangeAdvancedTheory}*{Chap. III, Theorem 4.2(b), (e) and Section 6}.
In this case, $\cM(\sigma')$ is the order of a subgroup of $(\Z/3\Z)^\times$ by \cite{Lapid1999-SomeResultsMultiplicitiesSLn}*{Theorem 5}.
Thus, by \eqref{eq:adjoint-character-self-twist}, it suffices to prove the bound $\cM(\sigma') \leq 2$ when $\Ad(\sigma')$ has no character as an isobaric summand.

If $\sigma'$ is essentially self-dual, both multiplicities are $1$ by Corollary~\ref{cor:stable-multiplicity-bound}.
For instance, we may take a cuspidal adjoint lift from $\GL_2$ as in the proof of Lemma~\ref{lem:3-5-essentially-self-dual}.
For the other two pairs, let $W = \F_3^2$ and let $M/F$ be a Galois extension of number fields with $\Gal(M/F) \simeq H(W) \rtimes Q_8$.
We take the cuspidal representation $\sigma'$ attached to the Heisenberg--Weil representation $\rho$ in Theorem~\ref{thm:automorphy-tetrahedral}.
For each place $v$ of $F$, let $D_v \subset W \rtimes Q_8$ be the image of a decomposition group above $v$ under the quotient map $H(W) \rtimes Q_8 \to W \rtimes Q_8$.

\begin{proposition}\label{prop:sl3-multiplicity-examples}
  The weak adjoint lift $\Ad(\sigma')$ is cuspidal and $\cM(\sigma') = 2$.
  For every member $\sigma$ of the global $L$-packet of $\sigma'$ occurring in the cuspidal spectrum, we have
  \begin{align*}
    m_{\cusp}(\sigma) =
    \begin{cases}
      1 & \text{if } W \subseteq D_v \text{ for some place } v, \\
      2 & \text{otherwise}.
    \end{cases}
  \end{align*}
\end{proposition}

\begin{proof}
  By Theorem~\ref{thm:automorphy-tetrahedral}, $\Ad(\sigma')$ is cuspidal, so $\sigma'$ is not essentially self-dual by Lemma~\ref{lem:3-5-essentially-self-dual}.
  By Proposition~\ref{prop:finite-image-local-compatibility}, we have $\phi_{\sigma'_v} \simeq \rho_v$ at every place $v$.
  If $W \subseteq D_v$, the commutator subgroup of the decomposition group contains $Z(H(W))$ by the nondegeneracy of the commutator pairing on $W$.
  The center $Z(H(W))$ acts in $\rho$ by a character of order $3$.
  Twisting preserves this character and passage to the dual inverts it.
  Thus, $\sigma'_v$ is not essentially self-dual.

  Suppose that $U = D_v \cap W$ is a proper subgroup of $W$.
  After conjugation by an element of $W$, we may assume that a Sylow $2$-subgroup $S$ of $D_v$ lies in $Q_8$.
  Then, $D_v = U \rtimes S$.
  If $U = 0$, the projective action of $D_v$ lifts to $\rho|_S$, which is self-dual since every element of $Q_8$ is conjugate to its inverse in $Q_8$.
  If $U$ is a line, then $S \subseteq \{1,-1\}$ since every element of order $4$ in $Q_8$ has irreducible characteristic polynomial $X^2 + 1$ over $\F_3$.
  In the usual coordinates $(w,t) \in W \times \F_3$ on $H(W)$, the subgroup $U \times \{0\}$ is inverted by $-1$.
  Thus, the projective action of $D_v$ lifts to the restriction of $\rho$ to a subgroup of $(U \times \{0\}) \rtimes \{1,-1\} \simeq S_3$.
  This lift is self-dual since every representation of $S_3$ is self-dual.
  In either case, the pullback of this self-dual lift to $W_{F_v}$ differs from $\rho_v$ by a character, so $\sigma'_v$ is essentially self-dual.
  Since $D_v$ is cyclic at almost every place $v$, the assertion follows from Corollary~\ref{cor:stable-multiplicity-bound}.
\end{proof}

For $m_{\cusp}(\sigma) = 1$, we take the unramified cubic extension $k/\Q_3$.
The quotient $k^\times / \bigl(3^\Z \mu_{26}(1 + 9\cO_k)\bigr) \simeq (\F_{27},+)$ defines an extension $L/k$ Galois over $\Q_3$ by local class field theory \cite{Serre1979-LocalFields}*{Chap. XIII, Section 4, Proposition 11 and Chap. XIV, Section 6, Theorem 1}.
A lift $s$ of the arithmetic Frobenius element acts by $x \mapsto x^3$, so $s^3$ lies in the fixed subgroup $\F_3$.
Let $E$ be the fixed field of $\F_3 \subset \Gal(L/k)$.
Since $s$ acts on $\F_{27}/\F_3$ by a single unipotent Jordan block of size $2$, we have $\Gal(E/\Q_3) \simeq H(W)$.
By Proposition~\ref{prop:marked-Galois-globalization} applied to $E/\Q_3$, we may therefore take $D_v = W$ at a place $v$ above $3$.

For $m_{\cusp}(\sigma) = 2$, we replace $M/F$ by $MF'/F'$, where $F'/F$ has degree $[M:F]$, satisfies $F' \otimes_F F_v \simeq M \otimes_F F_v$ at each finite place ramified in $M$ and is totally ramified at a further finite place.
We choose $F'$ by weak approximation and Krasner's lemma \cite{Serre1979-LocalFields}*{Chap. II, Section 2, Exercises 1--2}.
The total ramification gives $F' \cap M = F$, and the prescribed completions ensure that each place above a ramified place of $M/F$ splits completely in $MF'/F'$.
Thus, $MF'/F'$ has the same Galois group and all its decomposition groups are cyclic.

\subsection{Lapid's example for \texorpdfstring{$\GL_4$}{GL4}}\label{subsec:lapid-construction}

Let $K = \Q(\sqrt{13},\sqrt{17},\sqrt{-43},\sqrt{53})$ and $W = \Gal(K/\Q) \simeq \F_2^4$.
By \cite{Lapid1999-SomeResultsMultiplicitiesSLn}*{Theorem 2 and Section 4, Example 1, pp.~171--172}, the global twist classes of cuspidal representations of $\GL_4(\A_\Q)$ in Lapid's construction are indexed by the non-degenerate alternating forms on $W$.
Their number is $[\GL_4(\F_2) : \Sp_4(\F_2)] = 28$.
At each place, two such representations are twist equivalent if the forms agree on the decomposition group.
The four radicands are congruent to $1$ modulo $4$, so $2$ is unramified.
At each of the primes $13$, $17$, $43$ and $53$, the other three radicands are squares modulo that prime.
Thus, every decomposition group is cyclic and all the forms restrict to zero.
Hence, the $28$ global twist classes are locally twist equivalent at every place.

\bibliographystyle{plain}
\bibliography{bibliography}

\end{document}